\documentclass[a4paper,11pt]{amsart}
\usepackage{amssymb,latexsym,amsmath,amscd,amsthm}
\usepackage{comment}
\usepackage{epsfig}
\usepackage[normalem]{ulem}
\usepackage{color}
\usepackage[all]{xy}
\usepackage{pgf}
\usepackage{xspace}
\usepackage{hyperref}
\usepackage{lineno}
\hypersetup{
    colorlinks=true,
    linkcolor=magenta,
    filecolor=magenta,      
    urlcolor=blue,
    citecolor = blue,
    pdftitle={Phylogenetic networks evolving under equivariant models},
    pdfpagemode=FullScreen,
    }
\usepackage{url}

\newtheorem{thm}{Theorem}[section]
\newtheorem{lemma}[thm]{Lemma}
\newtheorem{corollary}[thm]{Corollary}
\newtheorem{prop}[thm]{Proposition}
\newtheorem{ex}[thm]{Example}
\newtheorem{notation}[thm]{Notation}

\newtheorem{lemma*}[thm]{Lemma*}
\newtheorem{ques}[thm]{Question}
\newtheorem{thm*}[thm]{Theorem*}

\theoremstyle{definition}
\newtheorem{defi}[thm]{Definition}
\newtheorem{rmk}[thm]{Remark}

\newcommand{\MM}{\mathbb{M}}

\newcommand{\ZZ}{\mathbb{Z}}
\newcommand{\CC}{\mathbb{C}}

\newcommand{\one}{\mathbf{1}}
\newcommand{\Jac}{\mathbf{J}}
\newcommand{\p}{\mathrm{p}}
\newcommand{\cyc}[1]{\mathrm{c}_{#1}}
\newcommand{\mic}[2]{\varepsilon_{#1}(#2)}
\newcommand{\TB}[1]{\mathcal{B}(#1)}
\newcommand{\B}{\mathcal{B}}

\renewcommand{\a}{\texttt{A}}
\renewcommand{\c}{\texttt{C}}
\newcommand{\g}{\texttt{G}}
\renewcommand{\t}{\texttt{T}}
\newcommand{\T}{\mathcal{T}}
\newcommand{\E}{\mathcal{E}}
\newcommand{\EE}{\mathbb{E}}
\newcommand{\V}{V}
\newcommand{\N}{\mathcal{N}}
\newcommand{\M}{\mathcal{M}}
\newcommand{\LL}{\mathbb{L}}
\newcommand{\R}{\mathcal{R}}
\newcommand{\W}{\mathbb{W}}
\newcommand{\cC}{\mathcal{C}}

\newcommand{\cB}{\mathcal{B}}

\newcommand{\JC}{\ensuremath{\mathrm{JC}}\xspace}
\newcommand{\SSM}{\ensuremath{\mathrm{SS}}\xspace}
\newcommand{\CFN}{\ensuremath{\mathrm{CFN}}\xspace}
\newcommand{\KP}[1]{\ensuremath{\mathrm{K{#1}P}}\xspace}
\newcommand{\GM}[1]{\ensuremath{\mathrm{GM(#1)}}\xspace}

\DeclareMathOperator{\Hom}{Hom}

\newcommand{\edim}{\mathrm{edim}\,}
\newcommand{\codim}{\mathrm{codim}\,}
\newcommand{\rk}{\mathbf{rk}\,}
\newcommand{\rank}{\mathrm{rank}\,}
\newcommand{\Tf}{Tf}

\renewcommand{\Im}{\mathrm{Im}\,}
\newcommand{\lra}{\longrightarrow}

\newcommand{\flatt}{\mathrm{flat}}
\renewcommand{\SS}{\mathcal{S}}

\title{Phylogenetic networks evolving under equivariant models}

\author[Casanellas]{Marta Casanellas}\address{Marta Casanellas. Universitat Polit\`ecnica de Catalunya and Centre de Recerca Matem\`atica}
\author[Fern\'andez-S\'anchez]{Jes\'{u}s Fern\'andez-S\'anchez}\address{Jes\'{u}s Fern\'andez-S\'anchez. Universitat Polit\`ecnica de Catalunya}
\author[Gross]{Elizabeth Gross}\address{Elizabeth Gross. University of Hawai`i at M\={a}noa}
\author[Hollering]{Benjamin Hollering}\address{Benjamin Hollering. Max Planck Institute for Mathematics in the Sciences}
\author[Sullivant]{Seth Sullivant}\address{Seth Sullivant. North Carolina State University}

\begin{document}

\begin{abstract}
 The inference of phylogenetic network models is increasingly important in modern
 evolutionary biology.  We study the identifiability problem for phylogenetic network-based 
 Markov models on level-1 networks, where substitution probabilities are determined by
{an equivariant} model.  We show that ranks of flattenings can identify many features
 of a level-1 phylogenetic network, and can be used to completely determine the structure
 of the network in the case that all cycles have length $6$ or larger.  For cycles of
 shorter length, we develop computational results that prove identifiability of the
 network in the case of the commonly used {equivariant} models (\CFN, \JC, \KP{2}, \KP{3}, \SSM, and the general Markov models on 2 and 4 states).
 Part of our results in this area involves proving dimension formulas for these equivariant
 models for level-1 networks, and using phylogenetic invariants and matroids to
 distinguish between small network models.  
\end{abstract}

\keywords{phylogenetics, level-1 networks, identifiability, equivariant models, group-based models}

\subjclass{62R01, 92D15, 13P25, 14Q15}

\maketitle

\section{Introduction}
 
Phylogenetic networks extend the traditional notion of phylogenetic trees to accommodate reticulate evolutionary processes such as hybridization and horizontal gene transfer. Among the simplest and most studied classes of such networks are level-1 networks, in which each reticulation cycle is disjoint from all others. These networks retain much of the structure of trees while allowing limited non-treelike behavior, making them a natural starting point for both theoretical and practical investigations into network inference.

A fundamental problem in the study of phylogenetic models is \emph{identifiability}: the question of whether the underlying network topology can be recovered, at least in principle, from the given data, which in our setting is the distribution of observed character tuples at the leaves. Identifiability is a prerequisite for consistent statistical inference and plays a crucial role in understanding the theoretical limits of model-based methods in phylogenetics. Identifiability of level-1  networks for network-based Markov models with group-based constraints on the transition matrices has been studied in \cite{grosslong, HolleringSullivant, Grossetal}. Furthermore, identifiability of level-1 networks under the network multi-species coalescent model using gene tree data has been studied in \cite{SLA2016, banos2019identifying, tiley2023extracting, allman2024identifiability}.

In this work, we investigate the identifiability of level-1 networks under 
{equivariant} models. These models form a broad and natural class of Markov models on trees and networks, characterized by the action of a permutation group 
$G$ on the state space and the requirement that transition matrices and root distributions be invariant under this group action. Many commonly used models in phylogenetics   are 
equivariant models,  including the Jukes--Cantor model, the Kimura 2- and 3-parameter models, the strand symmetric model, and general Markov models.

To this end, for a network $\mathcal N$ and a group $G$, we consider the algebraic variety
$V^G_{\mathcal N}$ defined as the Zariski closure of the image of the corresponding
$G$-equivariant parametrization. We first introduce a new
reparametrization of $V^G_{\mathcal N}$ that reduces the number of free
parameters while preserving the image. This reparametrization allows us to give an (often strict) upper bound for the dimension and aids in the algebraic computations needed when considering specific commonly used equivariant models. In fact, building on this reparametrization along with a dimension formula that relates the dimension of $V^G_{\mathcal N}$ to the
dimensions of smaller subnetworks  (Theorem~\ref{thm:dimensionadd}), we derive formulas for the
dimension of $V^G_{\mathcal N}$ in terms of the combinatorial structure of
the network and the dimensions of spaces of one-way and two-way $G$-invariant tensors (Theorem~\ref{conj:dimensions}). 

After considering dimensions, we move on to the central contribution of this work, which is a systematic treatment of
\emph{generic identifiability} for classes of {equivariant} network models. For this analysis, we extend
the standard notion of generic identifiability to include the weaker notions of
\emph{weak generic identifiability} and \emph{nestedness}, which capture cases in which one
network model is contained in another. Within this framework, we prove
identifiability and distinguishability results using ideal-theoretic tools by showing that, for specific classes of models and networks, if the semi-directed networks $\mathcal N_1$ and $\mathcal N_2$ are distinct then
$V^G_{\mathcal N_1}$ and $V^G_{\mathcal N_2}$ differ, that is, there is at least one polynomial that vanishes on one but not the other. For {equivariant} models, these
separating polynomials (or \emph{invariants}, as they are referred to in the phylogenetics literature) arise naturally from rank conditions on flattenings and
their block-decomposed analogues, thin flattenings, extending the
results for trees \cite{Allman2008, Draisma_equiv, CF11} to networks. For networks, we give these rank conditions on flattenings explicitly in Theorem~\ref{thm_flat}, which is one of the main results of this work. Using only rank conditions on flattenings, we are able to establish the following identifiability theorem (see Theorem~\ref{thm:largecycles}). 
\begin{thm}\label{thm:1.1}
Consider the class of $n$-leaf binary level-1 networks with cycles of length $\geq 6$. Then, for any equivariant model with any number of states, the network parameter is weakly generically identifiable. 
\end{thm}
\noindent We also show that, for a fixed equivariant model, establishing weak generic identifiability for all level-1 networks (including those with 3-cycles) only requires verifying a finite set of conditions (Theorem~\ref{thm:k-to-infinity}).

Having a full understanding of identifiability issues for a given model from a geometric standpoint necessitates understanding nestedness and distinguishability of small sunlets. Thus, in Section~\ref{sec:nesting} and Section~\ref{sec:smallcycles}, we give a detailed treatment of these two features for the standard models on 2 states, \CFN and the general Markov model on 2 states (\GM{2}), and the standard models on 4 states, \JC, \KP{2}, \KP{3}, the strand symmetric model (\SSM), and the general Markov model on 4 states (\GM{4}). For the models with a large number of parameters, in particular, \SSM and \GM{4}, some of the results are probabilistic. In these cases, we denote the corresponding theorems with the $*$ symbol. Combining these results with the previous work  of \cite{Grossetal, Englander2025} for completeness, we obtain the following theorem which summarizes our main results for the standard 4-state models.

\begin{thm}\label{thm:intro}
 Consider the class of binary level-1 phylogenetic networks with $n$ leaves. 
 Then, for the standard 4-state models \JC, \KP{2}, \KP{3}, \SSM, and $\mathrm{GM(4)}^\ast$, the network parameter is weakly generically identifiable up to the placement of reticulation nodes in 3-cycles.
\end{thm}

Weak generic identifiability establishes whether every pair of models in the class is distinct. In addition to these results, we are also able to prove stronger results that establish exactly when two phylogenetic varieties are nested, for a particular
equivariant structure.  For example, we obtain the following  generalization of Theorem~\ref{thm:1.1}.  

{\begin{thm}\label{thm:6cyclesdisplayedtreeversion}
Consider the class of $n$-leaf binary level-1 networks with cycles of length $\geq 6$. 
Let $\N$ and $\N'$ be two networks in this class.  
Then, for any $G$-equivariant model with any number of states, $V^G_{\N'}  \subseteq  V^G_{\N}$ if and only if
every displayed tree of $\N'$ is a displayed tree of $\N$.  
Furthermore, $V^G_\N  = V^G_{\N'}$ if and only if $\N = \N'$.
\end{thm}
}

More refined versions of this theorem appear in Section~\ref{sec:summary}, where stronger
and more detailed statements are possible for individual equivariant models that involve
allowing shorter length cycles in the networks.

The paper is structured as follows. In Section 2, we introduce {equivariant} Markov models on phylogenetic trees and networks and review the notions of distinguishability and generic identifiability that will be used throughout the paper. We also review previous results on flattenings and present a result on marginalization for {equivariant} models (Proposition \ref{prop: restriction distinguishable}) that will allow us to consider subnetworks when exploring distinguishability. In Section 3, we introduce a reparametrization of {equivariant} network models which we use to derive general dimension formulas for level-1 network varieties and explicit formulas for the standard equivariant models. This shows that the continuous parameters for level-1 networks are generically locally identifiable under \GM{4}, and also under \JC, \KP{2}, \KP{3}, and \SSM when triangles are excluded (Corollary \ref{cor:cont-params}). In Section 4, we establish rank bounds for flattenings and thin flattenings and use them to give general sufficient conditions for weak generic identifiability of level-1 networks. In Section 5, we develop a general approach for determining algebraic nesting of level-1 network varieties, reducing containment questions to comparisons of the networks associated to individual blobs (Proposition \ref{prop:nestingreducetoblobs}). In Section 6, we specialize to networks with small cycles and the standard equivariant models, using both theoretical and computational methods to establish distinguishability of small sunlets and to resolve the nesting questions needed for stronger identifiability results. Finally, in Section 7, we synthesize these results in conjunction with previous results for the standard 2- and 4-state models, give model-specific descriptions of identifiability and nesting, and highlight the remaining open questions.

All of the code to reproduce the numbers and computational results in this paper can be found at
\begin{center}
    \url{https://github.com/bkholler/EquivariantPhylogeneticNetworks}. 
\end{center}

\section{Preliminaries} \label{sec:preliminaries}

Throughout this work, $\Sigma $ denotes a set of \emph{states} and we call $\kappa \geq 2$ its cardinality. Generally, the elements of $\Sigma$ are denoted from $1$ to $\kappa$ and $\Sigma$ is identified with $[\kappa]$, but when $\kappa=4$, we usually identify $\Sigma$ with the set of four nucleotides, $\Sigma=\{ \a,\c,\g,\t\}$.

\subsection{Markov processes on phylogenetic trees} \label{subsec:Markovprocesses}
Given a tree $\T$, we write $\mathrm{Vert}(\T)$ and $E(\T)$ for the sets of vertices and edges of $\T$,
respectively. The set $\mathrm{Vert}(\T)$ splits into the set of leaves $L(\T)$ (vertices of degree one)
and the set of interior vertices $\mathrm{Int}(\T)$, so that $\mathrm{Vert}(\T) = L(\T) \cup \mathrm{Int}(\T)$. 
A \emph{phylogenetic tree} $\T$ on a set of taxa $[n]$ is a tree whose leaves are in bijection with $[n].$
On a \emph{rooted} tree 
$\T$, the \emph{root} vertex represents the common ancestor of all taxa at the leaves, and it determines an orientation of the edges.

Consider a phylogenetic tree $\T$ with root $\rho$ and associate a discrete random variable with state space $\Sigma$ to each vertex in $\mathrm{Vert}(\T)$. 
A \emph{Markov process} on $\T$ is specified by a distribution $\pi$ at the root node $\rho$ and transition matrices $(M^e)_{e\in E(\T)}$. In what follows, we explain how to compute the probability of a collection of states at the leaves of the tree under this process. 

Given a collection of states $x_A=(x_v)_{v \in A}$ on a subset of nodes $A\subset \mathrm{Vert}(\T)$, an \emph{extension} of $x_A$  is an assignment $\chi:\mathrm{Vert}(\T) \rightarrow [\kappa]$ such that $\chi(v)=x_v$ for each $v\in A$; the set of such extensions is denoted by $\mathrm{ext}(x_A).$
Given $x_A$, we define 
\begin{eqnarray}
\label{def_coef}
p_{x_A}=\sum_{\chi\in \mathrm{ext}(x_A)} \pi_{\chi(\rho)} \prod_{e\in E(\T)}
M^{e}_{\chi(p(e)), \chi(c(e))},
\end{eqnarray}
where $p(e)$, $c(e)$ denote the parent and child of the edge $e$, respectively. As a particular case, if $x_1,\ldots,x_n\in \Sigma$ refer to states at the leaves of $\T$, the \emph{Markov process on} $\T$ assigns to $(x_1,\dots,x_n)$ the probability $p_{x_1 \dots x_n}$ defined above. 

We can extend these parameters to the complex field by considering 

$\W=\{\pi \in \CC^{\kappa} \mid \pi^t \one=1\}$ and $\MM$ the set of $\kappa\times \kappa$ matrices with entries in $\CC$ and rows summing to one.  If we call 
$W=\CC^\kappa$ and identify the standard basis with the elements of $[\kappa]$, the Markov process on $\T$ is 
defined by a polynomial map 
\begin{eqnarray}\label{param_T}
\varphi_{\T}: \Theta_{\T}=\W \times \prod_{e\in E(\T) }\MM \lra \otimes^n W 
\end{eqnarray}
given as
\[\varphi_{\T} (\theta)=\sum_{x_1,\ldots,x_n \in [\kappa]} p_{x_1 \dots x_n}\, x_1 \otimes \dots \otimes x_n,\]
where $\theta=\left (\pi, (M^e)_{e\in E(\T)} \right)\in \Theta_{\T}$. 
The Zariski closure $\overline{\Im \varphi_{\T}} \subseteq \otimes^n W$ of the image of $\varphi_\T$ is an algebraic variety that will be denoted as $\V_{\T}$. 
Note that as $\pi$ satisfies $\pi^t \one=1$ and Markov matrices $M^e$ satisfy $M^e\one=\one$, this image is contained in the hyperplane $\mathbb{H}$ defined by $\sum_{x_1, \ldots, x_n\in [\kappa]} p_{x_1,\ldots,x_n}=1$.

\begin{rmk}\label{rmk:rerootingT}
 It is well known that $V_{\T}$ does not depend on the position of the root in $\T$, see \cite{SHP97} or \cite[Proposition 1]{Allman2003} for example. That is, if $\theta$ are generic parameters and $\T'$ is the same tree as $\T$ but with another root placement $\rho'$, we can consider parameters $\theta'$ such that $\varphi_{\T}(\theta)=\varphi_{\T'}(\theta')$. For instance, if $\rho'$ is adjacent to $\rho$ and $e$ is the edge from $\rho$ to $\rho'$, we can consider 
$\tilde{\pi}^t:=\pi^t {M^e}$ 
 as the distribution on $\rho'$, and replace the transition matrix ${M^e}$ by $D_{\tilde{\pi}}^{-1} (M^e)^t D_{\pi}$ (where $D_w$ is the diagonal matrix with the entries of $w$ as diagonal entries). By keeping all the other parameters as they were, the distribution obtained by rooting $\T$ at $\rho'$ and considering these parameters coincides with $\varphi_{\T}(\theta)$.

\end{rmk}

\subsection{Equivariant models}\label{subsec:equivar}
By imposing restrictions on the set of transition matrices and root distribution, one can define different substitution models on a phylogenetic tree. Some of the most widely studied from the algebraic point of view lie within the class of equivariant models that we define below.

Let $\mathfrak{S}_{\kappa}$ be the symmetric group on the set $[\kappa]$ and let $G\leq\mathfrak{S}_{\kappa}$ be a permutation group.  
A $\kappa\times \kappa$ matrix $A$ is $G$-\emph{equivariant} if $A_{g(i),g(j)}=A_{i,j}$ for all $i,j\in [\kappa]$ and all $g \in G$.
The $G$-\emph{equivariant evolutionary model} is the substitution model defined by taking
transition matrices in 
\begin{eqnarray*}
{\MM}^G=\{A\in \MM \mid A_{g(i),g(j)}=A_{i,j} \mbox{ for all } g \in
G,\, i,j \in [\kappa]\},
\end{eqnarray*}
and the root distribution in 
\[\W^G=\{\pi\in \W \mid \pi_{g(i)}=\pi_i \mbox{ for all } g\in G, \, i \in [\kappa]\}.\] 
By considering the action of $G$ on the standard basis of $W=\CC^\kappa$ which we identified with $[\kappa]$, we view $W$ as the permutation representation of $G$ (by restricting the permutation representation of $\mathfrak{S}_\kappa$).
Within the framework of linear representations, we identify the set of $\kappa\times \kappa$ $G$-equivariant matrices with $\Hom_G(W,W)$, by considering the basis $[\kappa]$. Then, the set of matrices in $\mathbb{M}^G$ is contained in the space $\Hom_G(W,W)$. 

Equivariant models provide a wide family of examples of algebraic evolutionary models. For example, if $\kappa=4$ and we identify the states of the model with the set of nucleotides $\Sigma =\{\a,\c,\g,\t\}$,
it can be seen that the algebraic versions of the Jukes--Cantor model \cite{JC69}, the Kimura models with 2 or 3 parameters \cite{Kimura1980,Kimura1981}, the strand symmetric model \cite{CS} and the general Markov model are instances of equivariant models:
\begin{itemize}
\item if $G=\{e\} \leq \mathfrak{S}_{\kappa}$, we have the \emph{general Markov model on $\kappa$ states} $\mathrm{GM}(\kappa)$, %
\item if $G=\mathfrak{S}_{\kappa}$, this is the \emph{fully symmetric model} on $\kappa$ states. As special cases we have 

the \emph{Cavender--Farris--Neyman model} \CFN for $\kappa=2$ and the

\emph{algebraic Jukes--Cantor model} \JC if $\kappa =4$, 
\item if $G= \langle (\a\c\g{\t}),(\a\g) \rangle $, we have the (algebraic) \emph{Kimura 2-parameter model} \KP{2},
\item if $G=\langle (\a\c)(\g\t),(\a\g)(\c\t) \rangle$, we have the (algebraic) \emph{Kimura 3-parameter model} \KP{3}, 
\item if $G=\langle(\a\t)(\c\g)\rangle$, then the  corresponding model is known as the \emph{strand symmetric model} \SSM. 

\end{itemize}
The models in this list have been studied extensively in the literature (see \cite{Draisma_equiv} or \cite{CF11}), and throughout this paper, they are referred to as the \emph{standard equivariant models}. For convenience, we use the name of the model to denote the group presented above (e.g. $G=\KP{3}$ means $G=\langle (\a\c)(\g\t),(\a\g)(\c\t) \rangle$). The models \CFN, \JC, \KP{2}, and \KP{3} are also known as \emph{group-based models} in some previous works \cite{Sturmfels2005}.

For later reference, we set up the linear representation theory framework for a group $G\leq \mathfrak{S}_{\kappa}$. Write $N_1,\ldots,N_s$ for the irreducible representations of the group $G$, with $N_1\cong \CC$ denoting the identity (trivial) representation. For any $l\in \mathbb{N}$, $\otimes^l W$ is viewed as the linear representation of $G$ induced by the permutation representation and the action $g\cdot (x_1 \otimes\dots \otimes x_l)=gx_1\otimes\dots\otimes gx_l,$ $x_i\in [\kappa].$ 
We write $(\otimes^l W)^G$ for the space of $G$-invariant tensors. This natural representation 
induces a decomposition of $\otimes^l W$ into isotypic components (Maschke's theorem, \cite{Serre1977}),
\begin{eqnarray}\label{dec:maschke}
\otimes^l W = \bigoplus_{i=1}^s \;(\otimes^l W)_i \, ,
\end{eqnarray}
where each component is isomorphic to several copies of one of the irreducible representations of $G$: $(\otimes^l W)_i\cong N_i \otimes \CC^{m_i(l)}$, $i=1,\dots,s$. 
For each $l\geq 1$, we write $\mathbf{m}(l)$ for the  $r$-tuple of multiplicities $\mathbf{m}(l)=(m_1(l),\ldots,m_s(l))$, where $m_i(l)$ is the \emph{multiplicity} of $\otimes^l W$ relative to the irreducible representation $N_i$. 
We also denote $a_l^G=m_1(l)$, which corresponds to the dimension of the space of $G$-invariant tensors: 
\begin{eqnarray}\label{defn_alG}
a_l^G=\dim (\otimes^l W)^G.
\end{eqnarray} 

As above, $\Hom_G(\otimes^l W, \otimes^m W)$ denotes the space of $G$-equivariant homomorphisms.

If $\T$ is a phylogenetic tree, we can restrict the parametrization \eqref{param_T} to the corresponding $G$-equivariant parameters ($G$-invariant root distribution and $G$-equivariant matrices) and consider it as a map 
\begin{eqnarray*}
\varphi_{\T}^G: \Theta_{\T}^G =\W^G \times \prod_{e\in E(\T) }\MM^G\rightarrow (\otimes^n W)^G
\end{eqnarray*}
 whose image lies in the space of $G$-invariant tensors \cite[Lemma 4.3]{Draisma_equiv}. The Zariski closure of the image of this map is the algebraic variety $\V_{\T}^G$ corresponding to the $G$-equivariant model on the tree $\T$. As the sum of coordinates of these tensors is equal to one, $\V_{\T}^G$ actually lies in $$\LL^G_n=(\otimes^n W)^G\cap \mathbb{H}$$ (for the general Markov model, $G=\{e\}$ and $\LL^G_n$ is simply denoted $\LL_n$).
The dimension of $\LL_n^G$ equals $a_n^G-1$ and a formula in terms of $n$ was given in \cite{CFK}: for the groups mentioned above we have 
that the dimension of $ \LL^G_n$ is $2^{2n-1}-1$ for \SSM, $4^{n-1}-1$ for \KP{3}, $2^{2n-3}+2^{n-2}-1$ for \KP{2}, and $\frac{2^{2n-3}-2}{3}+2^{n-2}$ for \JC.

\subsection{Networks} 
A \emph{binary phylogenetic network} on a set of taxa $[n]$ is a rooted acyclic directed graph $\mathcal N$ with a distinguished root node $\rho$ 
that satisfies:
\begin{enumerate}
\item the root $\rho$ has in-degree zero and out-degree two or three, 
\item every vertex with out-degree zero has in-degree one and is called a leaf,
\item all other vertices have either in-degree one and out-degree two (which are called \emph{tree vertices}),
or in-degree two and out-degree one (which are called \emph{reticulation vertices}),
\item the leaves of the graph are in bijection with $[n]$.
\end{enumerate}

We will stick to tree-child networks (see \cite{Cardona}), that is,
at least one of the children of every non-leaf vertex must be either a tree vertex or a leaf.

\noindent Keeping the notation used for trees, we will denote the sets of vertices, leaves, and edges of a network $\N$ by $\mathrm{Vert}(\N)$, $L(\N)$ and $E(\N)$, respectively. The \emph{level} of a phylogenetic network is the maximum number of
reticulation vertices in a biconnected component of the network. Of particular interest in this paper are \emph{level-1 networks}, which can also be characterized as phylogenetic networks where no vertex belongs to more than one cycle in the network's skeleton \cite{Cardona11}.
The \emph{girth} of a network is the length of its shortest cycle (see \cite{diestel2017graph}). According to this, trees can be seen as networks with infinite girth.

Examples of level-1 networks of particular interest are \emph{$k$-sunlets}, that is, networks with a single reticulation node, a single cycle of size $k$ and $k$ leaves, each adjacent to a node of the cycle. They will be denoted by $\SS_k$.

We can extend the notion of splits in trees to splits in networks. Let $A\cup B$ be a partition of $L(\N)$ with $A,B$ non-empty. 
An edge $e$ in a network $\N$ \emph{separates} $A$ and $B$ if every path (not necessarily directed) between any $a\in A$ and $b\in B$ contains $e$.
If $e$ separates $A$ and $B$ then we call $e$ a \emph{split edge} and we say $\N$ \emph{has the $A|B$ split}. 
Maximal connected subnetworks that have no split edges are called \emph{blobs}. 
On a binary level-1 network, each blob is either a cycle or a tree node of degree 3. A \emph{$k$-blob} is just a cycle of length $k\geq 3$.

Let $\N$ be a binary level-1 $n$-leaf phylogenetic network with $r$ reticulation vertices $\R=\{w_1, \ldots, w_r\}$.
Each $w_i$ has in-degree two, and we denote by $e^0_i$ and $e^1_i$ the two edges directed into $w_i$. 
Each binary vector $\sigma \in \{0,1\}^r$ encodes the possible choices for the reticulation edges, where a 0 or a 1 in the $i$-th coordinate indicates that the edge $e^0_i$ or $e^1_i$ was deleted, respectively. Any $\sigma$ results in an $n$-leaf tree $\T_{\sigma}$ rooted at $\rho$. {The trees $\T_{\sigma}$ for $\sigma\in \{0,1\}^r$ are the \emph{displayed trees} of the network. }  In this section, when we define the network parametrization, we allow displayed trees to contain degree-2 vertices. Later on, when referring only to the topology of a displayed tree, we suppress these vertices.

\begin{figure}
 \centering
 \includegraphics{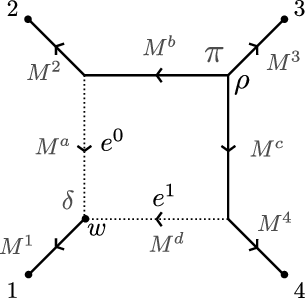}
 \caption{Markov process on a 4-sunlet network $\N$. For clarity, the parameters of the network model are shown in dark gray, while the names of vertices and edges are shown in black. Following the notation in the text, $w$ denotes the reticulation vertex, and $e^0$ and $e^1$ are the two reticulation edges directed into it. The root $\rho$ is assigned the distribution $\pi$, and each edge of the network is associated with a substitution matrix. The parameter $\delta$ at the reticulation vertex $w$ represents the probability that a site inherits information through the reticulation edge $e^1$, while $1-\delta$ is the probability that it inherits information through the other edge $e^0$.
 }
 \label{fig:4cycle}
\end{figure}

To define a Markov process on $\N$ we consider discrete random variables at the nodes of $\N$ taking values in $[\kappa]$. We consider a distribution $\pi$ at the root $\rho$ and associate a $\kappa \times \kappa$ transition matrix to each {directed} edge of $\N$. 
For $1 \leq i \leq r$, denote by $\delta_i$ the parameter corresponding to the probability that a particular site was inherited along the edge $e^1_i$  (see Figure \ref{fig:4cycle}). The collection of parameters (the values of the $\delta$'s, the root distribution, and the transition matrices) is denoted as $\theta$ and we call $\theta_{\sigma}$ the restriction of $\theta$ to the tree $\T_{\sigma}$.
We can then define a distribution on $n$-tuples of states in $\Sigma$ at the leaves of the network as follows
\begin{eqnarray}\label{eq:distr_net}
\varphi_{\N}(\theta)=\sum_{\sigma\in \{0,1\}^r} \left (\prod_{i=1}^r \delta_i^{1-\sigma_i}(1-\delta_i)^{\sigma_i}\right ) \varphi_{\T_{\sigma}} (\theta_{\sigma}).
\end{eqnarray}

Letting $\Theta_{\N}$ be $\CC^r \times \W \times \prod_{e\in E(\N)}\MM$, we obtain a polynomial map
\begin{eqnarray}\label{param_N}
 \varphi_{\N}: \Theta_{\N} \lra \otimes^n W, 
\end{eqnarray}
which parametrizes the algebraic variety $V_{\N}=\overline{\Im(\varphi_{\N})}$ inside $\LL_n$.
Similarly, we can restrict the parametrization \eqref{param_N} to $G$-equivariant parameters:
\begin{eqnarray}\label{par_net_G}
\varphi_{\N}^G: \Theta_{\N}^G =\CC^r \times \W^G \times \prod_{e\in E(\N)}\MM^G \longrightarrow (\otimes^n W)^G \,.
\end{eqnarray}

 For a given permutation group $G$, a \emph{network model} or a \emph{displayed trees model} under the $G$-equivariant substitution model 
 is the family $\mathcal{M}_\N^G$ of distributions that arise as the image of $\varphi_{\N}^G$ restricted to stochastic parameters. 
The parameters of this model are the graph $\N$ (the \emph{network parameter}) and the stochastic parameters in $\Theta^G_\N$ (\emph{continuous parameters}). We will denote the Zariski closure of the image of \eqref{par_net_G} by $\V_{\N}^G = \overline{\Im \varphi_{\N}^G} \subseteq \LL^G_n$ (and for the general Markov model, $G=\{e\}$ and $V_\N^G$ is also denoted as $V_\N$, see above). In this paper, to study identifiability of network models, we will deal with the algebraic constraints of the models and will not consider semi-algebraic restrictions. 

We refer to \cite{Sullivant2026} for a description of the displayed trees model as a graphical model.

\subsection{Gluing networks} 
Given two (rooted) networks $\N_1$ and $\N_2$ with leaf sets $L_1,L_2$ and reticulation vertex sets $\R_1$, $\R_2$, respectively, choose a leaf $\ell_1\in L_1$, and another leaf $\ell_2\in L_2$ in the connected component of $\N_2 \setminus \R_2$ that contains the root of $\N_2$. 
By identifying $\ell_1$ with $\ell_2$, we can glue $\N_1$ and $\N_2$ to obtain a new network $\N=\N_1\ast \N_2$, where we create a new edge $e$ joining the pendant edges $e_1,e_2$ incident to $\ell_1,\ell_2$, and all other edges remain the same.
The set of leaves of $\N$ is $L(\N) = (L_1\setminus\{\ell_1\}) \cup (L_2\setminus\{\ell_2\})$.
The root of $\N$ is taken to be the root of $\N_1$, and $\N$ is oriented accordingly. Note that the condition on the root of $\N_2$ is to guarantee that the orientation of $\N$ is compatible with the reticulation nodes of $\N_2$.
Note that this operation is not symmetric, although the notation does not reflect this.

Relabel the leaves of $\N_1$ and $\N_2$ so that $\ell_1$ is the last leaf of $\N_1$ and $\ell_2$ is the first leaf of $\N_2$.

Given $P^1\in \otimes_{L_1} W$ with coordinates $p^1_{x_1,\ldots,x_{l-1},y}$ and $P^2\in \otimes_{L_2} W$ with coordinates $p^2_{y,x_l,\ldots,x_n}$ where $l=|L_1|$, 
we define a new tensor $P:=P^1\ast P^2$ in $\otimes_{L(\N)} W$ with coordinates defined by
\begin{eqnarray*}
 p_{x_1,\ldots,x_n}=\sum_{y\in [\kappa]} p^1_{x_1,\ldots,y}\cdot p^2_{y,\ldots,x_n}. 
\end{eqnarray*}
This $P$ is the tensor corresponding to $P^1$ and $P^2$ through the gluing $\N=\N_1\ast \N_2$. {If $P^1=\varphi_{\N_1}^G(\theta_1)$ and $P^2=\varphi_{\N_2}^G(\theta_2)$, then $P^1\ast P^2$ coincides with $\varphi_\N^G(\theta)$, by taking the parameters $\theta$ 
to agree with the parameters on each $\N_i$ except for the transition matrix on the new edge $e$, which is the product $M^{e_1}M^{e_2}.$}

\begin{rmk}\label{glue_split}
 If $\N$ has a split $A|B$, then we can decompose $\N=\N_A *\N_B$, where $\N_A$ and $\N_B$ are the networks defined as follows: take an extra node $\ell$ in the split edge $e$ that separates $A$ and $B$, and define $\N_A$ (resp. $\N_B$) as the network composed of all the edges and vertices between $\ell$ and any leaf in $A$ (resp. $B$) with the inherited orientation from $\N$. {Any distribution $\varphi_\N^G(\theta)$ can be described as $\varphi_{\N_A}^G(\theta_A)*\varphi_{\N_B}^G(\theta_B)$ by taking in each subnetwork the parameters inherited from $\theta$ and putting $M^e$ on the pendant edge incident to leaf $\ell$ in $\N_A$ and the identity matrix on the pendant edge incident to leaf $\ell$ in $\N_B$ (or the other way around).}
\end{rmk}

\subsection{Identifiability and Distinguishability}\label{sec:iden}

Here, we give the formal definitions for identifiability and distinguishability, and we review a key tool for establishing identifiability using polynomials that vanish on the models (Proposition \ref{prop:distwithinvariants}). 

\begin{defi}
Let $\mathcal{M}^G_{\N_1},\mathcal{M}^G_{\N_2}$ be two network models and denote by $\varphi^G_{\N_1}$ and $\varphi^G_{\N_2}$ their parametrization maps, as in \eqref{par_net_G}. 

We say that the network models $\mathcal{M}^G_{\N_1},\mathcal{M}^G_{\N_2}$ are \emph{distinguishable} if 
\begin{itemize}
\item[(1)] the set of stochastic parameters in $\Theta^G_{\N_1}$ that 
$\varphi^G_{\N_1}$ maps into $\mathcal{M}^G_{\N_2}$ is a set of Lebesgue measure zero, and 
\item[(2)] the set of stochastic parameters in $\Theta^G_{\N_2}$ that 
$\varphi^G_{\N_2}$ maps into 
$\mathcal{M}^G_{\N_1}$ is a set of Lebesgue measure zero. 
\end{itemize}
In this situation, we will equivalently say that the network models of $\N_1$ and $\N_2$ are \emph{distinguishable under the $G$-equivariant model}. 
We say that $\mathcal{M}^G_{\N_1},\mathcal{M}^G_{\N_2}$ are \emph{weakly distinguishable} if {at least one} of the conditions (1) or (2) holds. We say that $\mathcal{M}^G_{\N_1},\mathcal{M}^G_{\N_2}$ 
are \emph{nested} if either $\mathcal{M}^G_{\N_1}\subsetneq \mathcal{M}^G_{\N_2}$ or $\mathcal{M}^G_{\N_2}\subsetneq \mathcal{M}^G_{\N_1}$. 
In these cases, we also say that the network models of $\N_1$ and $\N_2$ are \emph{(weakly) distinguishable or nested under the $G$-equivariant model}, as appropriate.
\end{defi}

Since we use algebraic geometry in this paper to prove identifiability for classes of $G$-equivariant network models, it will be useful to have analogues of the previous definitions in terms of the corresponding algebraic varieties.

\begin{defi}
The network models $\mathcal{M}^G_{\N_1},\mathcal{M}^G_{\N_2}$ are \emph{algebraically distinguishable} if $\V^G_{\N_1} \cap \V^G_{\N_2}$ is a proper subvariety of $\V^G_{\N_1}$ and of $\V^G_{\N_2}$. They are \emph{weakly algebraically distinguishable} if $\V^G_{\N_1}\neq \V^G_{\N_2}$. Finally, they are \emph{algebraically nested} if either $\V^G_{\N_1}\subsetneq \V^G_{\N_2}$ or $\V^G_{\N_2}\subsetneq \V^G_{\N_1}$ (note that this implies that the varieties do not coincide). 
 \end{defi}

By a slight abuse of terminology, we will sometimes say that two networks are (algebraically) distinguishable, meaning that their associated models are (algebraically) distinguishable, if the underlying equivariant model is clear from the context.

\begin{rmk}
Note that the \emph{algebraic} versions of distinguishability are stronger than the original ones: 
\begin{eqnarray*}
\emph{(Weakly) Algebraically Distinguishable} & \Rightarrow & \emph{(Weakly) Distinguishable} 
\end{eqnarray*}
{The reason for this is that the algebraic model is the Zariski closure of the model. In particular, if two network models are nested, then they are algebraically nested or equal.} 
If network models are algebraically distinguishable or algebraically nested, then they are weakly algebraically distinguishable. Actually, the converse also holds, so we obtain:
\begin{eqnarray*}
 \emph{Weakly Algebraically Distinguishable} \Leftrightarrow \left \{ \begin{array}{c} \emph{Algebraically Distinguishable} \\ or \\\emph{Algebraically Nested} \end{array} \right . 
\end{eqnarray*}
\end{rmk}

In this paper, we consider {classes of phylogenetic network models}, 
that is, families of network models where the network parameter varies over a well-defined subset $N$ of binary level-1 networks with a fixed number of leaves, and where all stochastic parameters are taken from the same $G$-equivariant substitution model.
For example, one may consider the class $\mathcal C_N^{G}$, where $N$ is the set of binary level-1 networks with $n$ leaves and no cycles of size 3 (see also Definition \ref{def:class}).

\begin{defi}
\label{defn: genericallyidentifiable}
Let $N$ be a collection of networks and $C_N=\{ \mathcal{M}^G_{\mathcal{N}}\}_{\N\in N}$ 
be a class of phylogenetic network models associated to a $G$-equivariant substitution model.
The network parameter 
is \emph{generically identifiable within ${C}_N$}
if any two network models of distinct networks in $N$ 
are distinguishable. The network parameter is \emph{weakly generically identifiable} if any two network models in ${C}_N$
are weakly distinguishable, but not necessarily distinguishable.
\end{defi}

In other words, 
the network parameter is generically identifiable within a class if, given a specific network, the distribution obtained from a generic choice of root distributions and transition matrices could have only come from this network. 
We say that networks can be distinguished \emph{up to triangles} if the network structure can be identified except for the orientation of 3-cycles; that is, the location of the reticulation node within a 3-cycle may remain ambiguous. We say that networks can be distinguished \emph{up to 3-blobs} if the network structure can be identified except within 3-blobs, where ambiguity may arise either from the orientation of a 3-cycle or from distinguishing a 3-cycle from a degree-3 node.

\begin{rmk}
We note that previous literature has focused mainly on conditions for generic identifiability, e.g. \cite{grosslong, Grossetal, HolleringSullivant,Englander2025}. Here, we are adding additional definitions, such as weakly generically identifiable, to handle cases where some models are lower-dimensional subsets of others. In these cases, the correct model could still be inferred from perfect generic data, and thus it is also a natural situation to consider. 
\end{rmk}

For the $G$-equivariant network model $\mathcal M_{\mathcal N}^G$, let 
\[ \mathcal I (V_{\mathcal N}^G):=\{ f \in \mathbb C [p_{x_1\ldots x_n}] \ : f(p) = 0 \, \mbox{ for all }\, p \in V_{\mathcal N}^G \} .\]
The elements of $\mathcal I(V_{\mathcal N}^G)$ are referred to in the literature as \emph{phylogenetic invariants}. The following proposition is a standard tool for using phylogenetic invariants to prove distinguishability results.

\begin{prop}[Proposition 16.1.12 of \cite{sullivant2018algebraic}] \label{prop:distwithinvariants}
Let $\mathcal{M}^G_{\N_1}$ and $\mathcal{M}^G_{\N_2}$ be two phylogenetic network models under the same $G$-equivariant model and where $\N_1$ and $\N_2$ have the same number of leaves. If there exist polynomials $f_1$ and $f_2$ such that $f_1 \in \mathcal{I}(\V^G_{\N_1})\setminus \mathcal{I}(\V^G_{\N_2})$ and $f_2 \in \mathcal{I}(\V^G_{\N_2}) \setminus \mathcal{I}(\V^G_{\N_1})$ then 
 \[
 \dim(\V^G_{\N_1} \cap \V^G_{\N_2}) < \min \left \{\dim(\V^G_{\N_1}),\dim(\V^G_{\N_2}) \right \}.
 \]
 In particular, the network models $\mathcal{M}^G_{\N_1}$ and $\mathcal{M}^G_{\N_2}$ are algebraically distinguishable. 

 Analogously, if there exists a polynomial $f \in \mathcal{I}(\V^G_{\N_1})\setminus \mathcal{I}(\V^G_{\N_2})$ then 
 \[\V^G_{\N_1} \neq \V^G_{\N_2},\]
 and the network models $\mathcal{M}^G_{\N_1}$ and $\mathcal{M}^G_{\N_2}$ are weakly algebraically distinguishable.
\end{prop}

We use Proposition \ref{prop:distwithinvariants} for many arguments throughout this paper. In particular, in Section~\ref{sec:id-via-flatt}, we will focus on proving identifiability results using this proposition, where the polynomials $f_1$ and $f_2$ 
will come from rank conditions on flattenings. In Section~\ref{sec:small-networks}, we will also use this technique to prove some stronger identifiability results for some special equivariant models where we can explicitly compute a (partial) generating set of the vanishing ideal $\mathcal{I}(V_{\N})$ of the network variety. 

\subsection{Semi-directed networks}\label{sec:semi-directed}
As pointed out in Remark \ref{rmk:rerootingT}, we can reroot a phylogenetic tree 
without changing its associated variety. This can be extended to networks to some extent. 
Given a $G$-equivariant model and a rooted network $\mathcal N$ with reticulation vertex set $\mathcal{R}$, the associated variety remains unchanged as long as the root is moved along the nodes of
the connected component $\mathcal{C}$ of $\N \setminus \R$ that contains the root $\rho$. Moving the root along this component and changing the parameters accordingly (as explained in Remark \ref{rmk:rerootingT}) produces the same distributions at the leaves of the network. This implies that the directed structure of the network cannot be fully identified from the distributions at the leaves. For this reason, and to follow the convention in previous work (see \cite{SLA2016, grosslong, banos2019identifying, Grossetal, allman2024identifiability, holtgrefe2025}), we will consider \emph{semi-directed phylogenetic networks}. A semi-directed network is obtained from a directed network by removing the root and the direction of edges in $\mathcal{C}$ that are not incident to reticulation nodes. As the reticulation edges keep their direction, they implicitly direct all edges outside the component $\mathcal{C}$. 
Deleting the root can create parallel edges, but we can replace them by a single edge as in \cite[\S 2.3]{Grossetal}. Therefore, we will assume that our semi-directed networks do not have 2-cycles.

\subsection{Flattenings} \label{subsec:flattenings}

Given a bipartition $A|B$ of $L$ and $P\in\otimes^nW$, the \emph{flattening of $P$ relative to $A|B$} is the $\kappa^{|A|}\times \kappa^{|B|}$-matrix $\flatt_{A|B}(P)$ whose $(x_A,x_B)$ entry is the coordinate of $P$
corresponding to states $x_A$ at the indices in $A$ and states $x_B$ at the indices in $B$. For example, if $A=\{1,\dots,l\}$, $B=\{l+1,\dots,n\}$ then the entry $(x_A,x_B)$ of $\flatt_{A|B}(P)$ is precisely $p_{x_1\dots x_n}$. 

\begin{defi} \label{def:parsimony}
{Let $\T$ be a tree, and let $A|B$ be a bipartition of its set of leaves $L=L(\T)$. A $\{0,1\}$-labeling of the vertices of $\T$ is \emph{compatible} with $A|B$ if all leaves in $A$ have the same label, and all leaves in $B$ have the other label.}
 The \emph{parsimony score of $A|B$ on $\T$} is the smallest number of edges whose adjacent vertices
 have different labels in any compatible $\{0,1\}$-labeling of $\T$. We denote this by $\ell_{\T}(A|B)$.
\end{defi}

\begin{thm}[\cite{Allman2008,CF11,Snyman}] \label{thm:GM_rank}
Let $\T$ be a phylogenetic tree and let $P$ be a generic point in $\V_{\T}$. If $A|B$ is a bipartition of $L(\T)$, then \[\mathrm{rank} \, \flatt_{A|B}(P)=\kappa^{\ell_{\T}(A|B)}.\] 
In particular, $A|B$ is a split edge if and only if $\mathrm{rank} \, \flatt_{A|B} (P)=\kappa$. 
\end{thm}

If $P\in (\otimes^n W)^G$ for some permutation group $G$ as introduced above, representation theory reveals some structure of these flattening matrices, as proposed by \cite{Draisma_equiv}. More precisely, the well-known isomorphism
\begin{eqnarray*}
(\otimes^n W)^G \cong \Hom_G(\otimes_A W, \otimes_B W),
\end{eqnarray*}
implies that every tensor $P\in(\otimes^n W)^G$ can be identified with a $G$-equivariant homomorphism from $\otimes_A W$ to $\otimes_B W$. Now, if we decompose each of these spaces into their isotypic components and use the fact that $\Hom_G(N_i,N_j)=0$ if $i\neq j$ and $\Hom_G(N_i,N_i)\cong \CC$ (Schur's lemma), 
we can establish a linear isomorphism 
\[(\otimes^n W)^G \; \cong \; \bigoplus_{i=1}^s \Hom_{\CC}(\CC^{m_i(a)}, \CC^{m_i(b)}),\]
where $a,b$ are the cardinalities of $A$ and $B$, respectively. This allows the identification of $P$ with a collection of linear maps between linear spaces. These linear maps can be represented together in a single block-diagonal matrix with $\sum_i m_i(a)$ rows and $\sum_i m_i(b)$ columns, which will be called the \emph{thin flattening of $P$ relative to $A|B$} and denoted by $\Tf_{A|B}(P)$ (see \cite{CF11,CF25} for more details). 
Now, Theorem~\ref{thm:GM_rank} can be generalized to the equivariant setting: if $P=\varphi_{\T}^G(\theta)$ and $\mathbf{rk}$ refers to the \emph{block-rank} (that is, the collection of ranks of the corresponding blocks in the diagonal), 
it turns out that $\mathbf{rk} \, \Tf_{A|B}(P)= \mathbf{m}(\ell_{\T}(A|B))$ for generic $\theta\in \Theta^G_{\T}$, see \cite{CF11}. In particular, $A|B$ is a split edge of $\T$ if and only if $\mathbf{rk} \, \Tf_{A|B}(P)= \mathbf{m}(1)$ for generic $P$. Moreover, for any $P \in V_{\T}^G$,
we have $\mathbf{rk} \, \Tf_{A|B}(P)\leq \mathbf{m}(\ell_{\T}(A|B))$ (where $\mathbf{u}\leq \mathbf{v}$ means that each entry of $\mathbf{u}$ is less than or equal to the corresponding entry of $\mathbf{v}$).

\subsection{Marginalization and Restriction of Networks}\label{sec:margin}

An important technique for studying networks from smaller networks is \emph{marginalization}. If $L(\N)=[n]$, the marginalization over the variable at leaf $1$ is the map $\mu_1:\otimes^n W \longrightarrow \otimes^{n-1} W$ that maps a tensor $P$ to the tensor $Q$ whose coordinates are
$q_{x_2\dots x_n}=\sum_{x_1\in [\kappa]} p_{x_1\dots x_n}$, and marginalization $\mu_i$ over the variable at leaf $i$ is defined analogously. By \cite[Lemma 4.11]{CFM}, if $P=\varphi_{\T}^G(\theta)$ for some group $G$, tree $\T$, and parameters $\theta$, then $Q=\mu_1(P)$ is a distribution in $\mathcal M _{\T'}^G$ where the tree $\T'$ is obtained by pruning leaf $1$ from $\T$ (and suppressing degree-2 nodes if necessary); more specifically, $Q=\varphi_{\T'}^G(\theta')$ where $\theta'$ is obtained by restricting $\theta$ to $\T'$, and consequently $\overline{\mu_1(\V^G_{\T})}=\V^G_{\T'}$. 
We can extend this result to networks: if $\N'$ is obtained by pruning leaf $1$, deleting any degree-2 nodes and suppressing parallel edges if necessary, it can be seen from equation \eqref{eq:distr_net} that $\mu_1(\varphi^G_\N(\theta))$ is a distribution in $\mathcal M^G_{\mathcal N'}$ obtained by restricting parameters to $\N'$.
Thus, we have $\overline{\mu_1(\V^G_\N)}=\V^G_{\N'}.$

Through these observations on marginalization, we can show that two networks are distinguishable by restricting to a set of leaves and showing that the two resulting networks are distinguishable. 
If $\N$ is an $n$-leaf phylogenetic network with root $\rho$,
and $A \subseteq [n]$, the \emph{lowest stable ancestor of $A$} is the lowest vertex that lies on every directed path from $\rho$ to every leaf in $A$ \cite{SteelPhylogeny}. The \emph{restriction of $\N$
to $A$} is the phylogenetic network $\N_{|A}$ obtained by taking the union of all directed paths from the lowest stable ancestor of $A$ to the leaves in $A$, suppressing all vertices of in-degree 1 and out-degree 1, and removing parallel edges.  
If $\mathcal N|_A$ is a sunlet, we call $\mathcal N|_A$ an \emph{induced sunlet.} 

We have the following result.

\begin{prop}
\label{prop: restriction distinguishable}
Let $\N_1$ and $\N_2$ be distinct $n$-leaf networks with leaf set $L$. If $A\subseteq L$ is a subset of leaves such that the network models $\mathcal{M}^G_{\N_{1|A}},\mathcal{M}^G_{\N_{2|A}}$ 
are (weakly) algebraically distinguishable for some group $G$, then so are the network models $\mathcal{M}^G_{\N_1},\mathcal{M}^G_{\N_2}$. 
\end{prop}

\begin{proof} As usual, write $L=[n]$. By reordering the leaves if necessary, we may assume that $A=\{1,\dots,m\}$. 
Write $p_{x_1\dots x_n}$ and $q_{x_1\dots x_m}$ for the coordinates in $\otimes^n W$ and $\otimes^m W$, respectively. Suppose that $\V^G_{\N_{1|A}}$ and $\V^G_{\N_{2|A}}$ are algebraically distinguishable. We will show
$\V^G_{\N_1} \cap \V^G_{\N_2}$ is a proper
subvariety of $\V^G_{\N_1}$. 
By definition of distinguishability, we have
$\V^G_{\N_{1|A}} \cap \V^G_{\N_{2|A}} \subsetneq \V^G_{\N_{1|A}}$ is a proper subvariety.
Therefore, there exists $f \in \mathbb{C}[\{q_{x_1\dots x_m}\}]$ that vanishes on $\V^G_{\N_{2|A}}$ but not on $\V^G_{\N_{1|A}}$. 
Let $\mu:\otimes^n W \rightarrow \otimes^m W$ be the marginalization map over the variables at the leaves \emph{not in} $A$. 
Let $\phi_A: \mathbb{C}[\{q_{x_1\dots x_m}\}] \to \mathbb{C}[\{p_{x_1\dots x_n}\}]$ be the
ring homomorphism corresponding to $\mu$, that is, 
\[\phi_A(q_{x_1\dots x_m})=\sum_{y_{m+1},\dots,y_n \in \Sigma} p_{x_1\dots x_m y_{m+1}\dots y_n}.\]
Since $\overline{\mu(\V^G_{\N_1})}=\V^G_{\N_1|A}$, the polynomial $\phi_A(f) \in \CC[\{p_{x_1\dots x_n}\}]$ vanishes on $\V^G_{\N_{2}}$ but not on $\V^G_{\N_{1}}$.
Therefore, $\V^G_{\N_1} \cap \V^G_{\N_2}$ is a proper subvariety of $\V^G_{\N_1}$.
The same argument shows that $V^G_{\N_1}\cap V^G_{\N_2} \subsetneq V^G_{\N_2}$ and we can proceed similarly if the models are only weakly algebraically distinguishable.
\end{proof}

\section{Dimension and Reparametrization} \label{sec:dim}

In this section we want to compute the dimension of the varieties associated with phylogenetic networks under any equivariant model. To this end, we will give a parametrization of these varieties different from the natural parametrization \eqref{par_net_G} and with fewer parameters. 

This is related to the identifiability of the continuous parameters. As we will see,  in the presence of reticulation nodes, every distribution in a network model $\mathcal{M}_\N$ admits infinitely many parameters 
giving rise to it.

\begin{ex} \rm
Consider the network $\N$ in Figure \ref{fig:4cycle} and keep the notation as above. For generic stochastic parameters $\theta=(\delta;\pi;M^1,\ldots,M^4,M^a,M^b,M^c,M^d)\in \Theta_{\N}^G$, the coordinates of $P=\varphi_{\N}^G(\theta)$ are 
\begin{eqnarray*}
p_{x_1,x_2,x_3,x_4}=\sum_{i_j\in \Sigma} \pi_{i_3} M^1_{i_1,x_1} M^2_{i_2,x_2} M^3_{i_3,x_3} M^4_{i_4,x_4} M^b_{i_3,i_2} M^c_{i_3,i_4}  \left (\delta M^a_{i_2,i_1}+(1-\delta) M^d_{i_4,i_1} \right).
\end{eqnarray*}
Assuming the $\JC$ model, let $a$ and $d$ denote the diagonal entries of $M^a$ and $M^d$, respectively. Although the expression inside the parentheses depends on $M^a$, $M^d$, and $\delta$, it has only two degrees of freedom. Indeed, depending on the values of $i_1$, $i_2$ and $i_4$, this expression may take four different values, all of which can be written in terms of the parameters
$u=\frac{\delta(4a-1)}{3}$ and $v=\frac{(1-\delta)(4d-1)}{3}$:
\begin{eqnarray*}
    \delta M^a_{i_2,i_1}+(1-\delta) M^d_{i_4,i_1} = \left \{ \begin{array}{ll}
    \delta a+(1-\delta) d=\frac{1+3u+3v}{4} & \mbox{ if }i_1=i_2=i_4.     \\
    \delta \frac{1-a}{3}+(1-\delta) d =\frac{1-u+3v}{4} & \mbox{ if }i_1=i_4 \neq i_2.   \\
    \delta a+(1-\delta) \frac{1-d}{3} =\frac{1+3u-v}{4}& \mbox{ if }i_1=i_2\neq i_4.   \\
    \delta \frac{1-a}{3}+(1-\delta) \frac{1-d}{3} =\frac{1-u-v}{4} & \mbox{ if } i_1\neq i_2 \mbox{ and }
i_1\neq i_4.
    \end{array}
    \right .
\end{eqnarray*}
Consequently, under the $\JC$ model, the dimension of the image of $\varphi_{\N}^G$ drops by one, at least. A similar phenomenon occurs under the $\KP{2}$ and $\KP{3}$ models. The situation is different for the $\SSM$ and $\GM{4}$ models: as we will see, infinitely many pairs of matrices $M^a,M^d$ within these models give rise to the same distribution $P$, so the dimension drop is even greater.
\end{ex}

\subsection{Reparametrization}
To encode the parameters associated to reticulation nodes and edges of a network model $\M^G_\N$, we first consider tensors in $\otimes^3 W$ subject to specific constraints.
Write $\E^G \subseteq (\otimes^3 W)^G$ for the subspace of $G$-invariant tensors $t=(t_{x,j,k})$ that satisfy 
\begin{equation}\label{eq:tensor}
		t_{x,j,k}-t_{x,j',k}=t_{x,j,k'}-t_{x,j',k'} \quad \forall \, x, j,j',k,k'\in [\kappa]
	\end{equation}
and define the linear variety
 \[\EE^G=\left \{t\in \E^G \mid \sum_{x\in [\kappa]} t_{x,j,k}=1 \mbox{ for all } j,k \in [\kappa]\right \}.\] 

 \begin{lemma} \label{dim_tensors} 
	With the notation of $a_l^G$ introduced in \eqref{defn_alG}, we have 
	\begin{itemize}
		\item[(a)] $\dim \W^G=a_1^G-1$ and $\dim \MM^G=a_2^G-a_1^G$.
		\item[(b)] $\dim (\EE^G)=2 \, a^G_2-3 \, a^G_1+1$. 
	\end{itemize}
\end{lemma}

\begin{proof}

(a) The first equality is immediate and the second was proven in \cite{CFM}.
 
(b) First, we prove that $\dim (\E^G)=2 \, a^G_2-a^G_1$. Consider the linear map 
		\begin{eqnarray*}
			\psi: \Hom_G(W,W) \times \Hom_G(W,W) & \rightarrow & \E^G
		\end{eqnarray*}
		that sends $(A,B)$ to the tensor $t=\psi(A,B)$ defined by 
 \begin{eqnarray*}
 t_{x,j,k}=\frac{1}{2} A_{j,x}+\frac{1}{2} B_{k,x}, \quad x,j,k\in \Sigma. 
 \end{eqnarray*}
 Note that $\psi$ is well-defined, that is, if $t=\psi(A,B)$ then it satisfies \eqref{eq:tensor} and is $G$-invariant: 
		\begin{eqnarray*}
			t_{x,j,k} - t_{x,j',k} & = & \frac{1}{2}(A_{j,x}+B_{k,x}) - \frac{1}{2} (A_{j',x}+B_{k,x}) = 
			\frac{1}{2} A_{j,x}- \frac{1}{2} A_{j',x} \\ & = & \frac{1}{2} (A_{j,x}+B_{k',x}) - \frac{1}{2} (A_{j',x}+B_{k',x}) \\ & = & 
			t_{x,j,k'} - t_{x,j',k'}.
		\end{eqnarray*}
		The $G$-invariance of $t$ follows directly from the $G$-equivariance of the matrices $A,B\in \Hom_G(W,W)$. 
		Next, we show that $\psi$ is surjective. Given $t\in \E^G$, we take $(A,B)\in \Hom_G(W,W) \times \Hom_G(W,W)$ as follows: 
 for each $j,x,k\in \Sigma$, define
 \begin{eqnarray}\label{defn_matrices}
			A_{j,x}=2\,t_{x,j,x}-t_{x,x,x} \qquad B_{k,x}=2\,t_{x,x,k}-t_{x,x,x}.
		\end{eqnarray}
		Note that $A$ and $B$ are well-defined and by \eqref{eq:tensor}, we have that $\psi(A,B)=t$. The $G$-equivariance of matrices $A$ and $B$ follows from the $G$-invariance of $t$. 

		To compute the dimension of $\E^G$, we start by describing the preimage of a tensor $t\in \E^G$ under $\psi$. Note that if $\psi(\bar{A},\bar{B})=0$, then
 \[\bar{A}_{j,x}=-\bar{B}_{k,x}, \qquad \mbox{for every }x,j,k\in [\kappa]. \]
 This means that each column of $\bar{A}$ is constant and the corresponding column of $\bar{B}$ is just the opposite. Thus, we can write 
		\begin{eqnarray*}
			\bar{A}= & (\mathbf{1}) \cdot D_w \qquad 
			\bar{B}= & -(\mathbf{1}) \cdot D_w 
		\end{eqnarray*}
		where $(\mathbf{1})$ is the $\kappa\times \kappa$-matrix with 1 everywhere, and $w\in W^G$ (as $\bar{A},\bar{B}$ are $G$-equivariant). 
 From this, we have that if $(A,B)$ are defined as in \eqref{defn_matrices}, then the preimage of $t$
 \begin{eqnarray*}
 \psi^{-1}(t)=(A,B)+\mathrm{Ker}(\psi)=\big \{\left (A+(\mathbf{1})\cdot D_w, B-(\mathbf{1})\cdot D_w \right ) \mid w\in W^G \big \} 
 \end{eqnarray*}
 is isomorphic to $W^G$. We conclude that 
		\begin{eqnarray*}
			\dim \E^G = 2 \, \dim \Hom_G(W,W)-\dim(W^G) = 2\, a^G_2 -a^G_1.
	\end{eqnarray*}
 To compute the dimension of $\EE^G$, we proceed to restrict the map $\psi$ to $\MM^G \times \MM^G$, so that the image lies in $\EE^G$. 
 Given $t\in \EE^G$, let $A,B$ be the matrices defined in \eqref{defn_matrices} so that 
 \begin{eqnarray*}
 t_{x,j,k}=\frac{1}{2} A_{j,x}+\frac{1}{2} B_{k,x}, \quad x,j,k\in \Sigma. 
 \end{eqnarray*}
 By summing over $x$, we infer that for each $j,k\in \Sigma$
 \begin{eqnarray*}
 2=\sum_x A_{j,x}+\sum_x B_{k,x}.
 \end{eqnarray*}
 In particular, we have that $\sum_x A_{j,x}$ and $\sum_x B_{k,x}$ do not depend on $j$ or $k$, so we can write 
 \begin{eqnarray*}
 A\cdot \mathbf{1}=\lambda_A\cdot \mathbf{1} \qquad 
 B\cdot \mathbf{1}=\lambda_B\cdot \mathbf{1} 
 \end{eqnarray*}
 where $\lambda_A+\lambda_B=2$. 
 Therefore, the preimage of $t\in \EE^G$ under the restriction of $\psi$ to $\MM^G\times \MM^G$ is 
 \begin{eqnarray*}
 (\psi_{|\MM^G \times \MM^G})^{-1}(t)=
 \big \{ \left (A+(\mathbf{1})\cdot D_w,B-(\mathbf{1})\cdot D_w \right ) \mid w\in W^G, w^t\cdot \mathbf{1}=1-\lambda_A \big \}
 \end{eqnarray*}
 and has dimension $a^G_1-1$. %
 The claim follows by counting dimensions. 
 \end{proof}

\begin{ex}\rm 
 \begin{itemize}
\item[(i)] For the general Markov model on $\kappa$ states, we have $G=\{e\}$, $a_1^G=\kappa$ and $a_2^G= \kappa^2$. We deduce that 
$\dim \E^G=2 \kappa^2 - \kappa$.
Moreover, we have $\dim \EE^G=2\kappa^2-3\kappa+1$. If $\kappa=4$, this gives 21.

\item[(ii)] In Tables \ref{table_dimensions_kappa2} and \ref{table_dimensions}, we depict the values of $\dim \EE^G$ for the groups of the standard equivariant models for $\kappa=2$ and $\kappa=4$.
\end{itemize}
\end{ex}

Given a binary phylogenetic network $\N$, write $\R=\{u_1,\ldots,u_r\}$ for the set of its reticulation nodes. Call $E_{p}(\N)$ its set of \emph{pure tree edges}, that is, edges where both ends are not reticulation vertices. Consider a new space of parameters 
\[\tilde{\Theta}^G_\N={\W}^G \times \prod_{e\in E_{p}(\N)} {\MM}^G \times \prod_{u \in \R} \EE_u^G,\]
where each $\EE_u^G$ is a copy of $\EE^G$ for vertex $u$. 
We define the map
\begin{equation} 
\begin{array}{rcl} 
			f_{\N}^G: \tilde{\Theta}^G_\N & \longrightarrow & \otimes^n W\\
			\tilde{\theta} & \mapsto & \sum_{x_i\in [\kappa]} q_{x_1,\dots,x_n} \,x_1\otimes \ldots \otimes x_n,
		\end{array}
	\end{equation}
	where, if $\tilde{\theta}=(\pi;\{M^e\}_{e\in E_{p}(\N)};\{t^{u_i}\}_{i=1}^r)$ and $v^0_i, v^1_i$ denote the parents of a reticulation node $u_i$ and $v_i$ denotes its child, $q_{x_1\dots x_n}$ is defined as
 \begin{equation}\label{eq:param-f}
 q_{x_1\dots x_n}=\sum_{\chi \in \mathrm{ext}( x_1\dots x_n)}\pi_{\chi(\rho)}\prod_{e\in E_{p}(\N)}M^e_{\chi(p(e)),\chi({c(e)})} \prod_{i=1}^r t^{u_i}_{\chi(v_i),\chi(v^0_i),\chi(v^1_i)}. 
 \end{equation}
 
\begin{prop}[Reparametrization]
Let $\N$ be a binary phylogenetic network and consider a $G$-equivariant Markov process on it. Then, $\Im (f_{\N}^G)=\Im(\varphi_{\N}^G)$ and, in particular, $ \V_{\N}^G=\overline{\Im (f_{\N}^G)}$.
 \end{prop}

\begin{proof} 
Using the notation introduced above, we consider $\tilde{\theta}=(\pi;\{M^e\}_{e\in E_{p}(\N)};\{t^u\}_{u\in \R})\in \tilde{\Theta}^G_\N$
and let $Q=f_{\N}^G(\tilde{\theta})$.
To prove that $Q\in \Im (\varphi^G_{\N})$, for each reticulation node $u$ we need to provide $G$-equivariant transition matrices for the three edges $e$, $e^0$, and $e^1$ incident to it ($e^i$ denote the two reticulation edges) and the probability $\delta_u$ of inheritance along $e^1$.
To define the matrices we use the same idea as in the proof of Lemma \ref{dim_tensors}. Given $u\in \R$, for any $x,j,k\in [\kappa]$, define 
 \begin{eqnarray}\label{defn_matrices2}
			A_{j,x}=2\,t^u_{x,j,x}-t^u_{x,x,x} \qquad B_{k,x}=2\,t^u_{x,x,k}-t^u_{x,x,x}.
		\end{eqnarray}
 In Lemma \ref{dim_tensors} we already proved that these matrices are well-defined and are $G$-equivariant. {Moreover, $\mathbf{1}$ is a right eigenvector of both, with eigenvalues $\lambda_A$ and $\lambda_B$. By taking a matrix $(\mathbf{1})\, D_\omega$ with $ w\in W^G$ such that $w^t \cdot \mathbf{1}=1-\lambda_A$, we can consider $M^{e^0}=A+(\mathbf{1})\cdot D_{w},M^{e^1}=B-(\mathbf{1})\cdot D_{w}$, both in $\MM^G$}. 
 Now take $M^{e}$ equal to the identity matrix and consider $\delta=\frac{1}{2}.$ As we have $t^u_{x,j,k}=\frac{1}{2}(M^{e_0}_{j,x}+M^{e_1}_{k,x})$, substituting this in \eqref{eq:param-f} for each reticulation node $u$ we obtain the same expression as \eqref{eq:distr_net}. Thus, $Q$ is the image of this set of parameters under $\varphi_{\N}^G$.

\vspace{3mm}

Conversely, we consider parameters $\theta=\left(\pi; \{\delta_i\}_{i=1}^r, \{M^e\}_{e\in E(\N)} \right)\in \Theta^G_\N$. If we define $P=\varphi_\N^G(\theta)$, then $p_{x_1\dots x_n}$ is given by \eqref{eq:distr_net} but can also be expressed as
\[\sum_{\chi \in \mathrm{ext}( x_1\dots x_n)}\pi_{\chi(\rho)}\prod_{e\in E_{p}(\N)}M^e_{\chi({p(e))},\chi({c(e)})} \prod_{i=1}^r\left(\delta_i^c(M^{e^0_i}M^{e_i})_{\chi({v^0_i}),\chi(v_i)}+\delta_i(M^{e^1_i}M^{e_i})_{\chi(v^1_i),\chi(v_i)}\right)\]
 where $\delta_i^c=1-\delta_i$, $e_i=(u_i,v_i)$ denotes the tree edge from $u_i$ to $v_i$, and $v^j_i=p(e^j_i)$, $j=0,1$. Hence, taking the tensor $t^{u_i}=(t^{u_i}_{x,j,k})$ defined as 
		\begin{eqnarray}\label{def_Tensor_T}
			t^{u_i}_{x,j,k}=(1-\delta_i) (M^{e^0_i}M^{e_i})_{j,x} + \delta_i (M^{e^1_i}M^{e_i})_{k,x},
		\end{eqnarray}
		we have that it is $G$-invariant, it satisfies \eqref{eq:tensor} and $f_{\N}^G(\pi;\{M^e\}_{e\in E_{p}(\N)},\{t^u\}_{u\in \R})$ coincides with $P$. Thus, $\Im \varphi_{\N}^G \subseteq \Im f_{\N}^G$, which concludes the proof. 
	\end{proof}

 \subsection{Dimension}
From the above, we see that the map $f_{\N}^G$ provides a new parametrization of varieties $\V_{\N}^G$ with a smaller number of parameters than $\varphi_{\N}^G$ \eqref{par_net_G}. 
Now, we proceed to compute the dimension of the space of parameters and the dimension of these varieties (see also \cite{Sullivant2026} for the first results in this direction). 

\begin{defi}\label{def:edim}
 Let $\N$ be a binary level-1 phylogenetic network with $r$ reticulation nodes. Then, the \emph{expected dimension} of $ \V_{\N}^G$ is
 \[\edim( \V_{\N}^G)= \dim \W^G+|E_{p}(\N)|\, \dim \MM^G+r\, \dim(\EE^G),\]
 where $|E_{p}(\N)|$ is the number of pure tree edges in $\N$. Note that the expected dimension coincides with the dimension of the space of parameters $\tilde{\Theta}_\N^G$.
\end{defi}

We refer to Tables \ref{table_dimensions_kappa2} and \ref{table_dimensions} for the expected and the actual dimension of $ \V_{\N}^G$ when $\N$ is a $k$-sunlet with $k \leq 4$ and the model is one of the standard equivariant models. 

\begin{table}[]
\begin{tabular}{ll|ccc|ccc|ccc|}
\cline{3-11}
 & & \multicolumn{3}{c|}{$n=3$}  & \multicolumn{3}{c|}{$n=4$}  & \multicolumn{3}{c|}{$n=5$}  \\ \hline
\multicolumn{1}{|l|}{Model} & $\mathrm{dim}\, \EE^G$ & \multicolumn{1}{c|}{$\mathrm{dim}\, \mathbb{L}^G_3$} & edim & dim & \multicolumn{1}{c|}{$\mathrm{dim}\, \mathbb{L}^G_4$} & edim & dim & \multicolumn{1}{c|}{$\mathrm{dim}\, \mathbb{L}^G_5$} & edim & dim \\ \hline
\multicolumn{1}{|c|}{\GM{2}} & \multicolumn{1}{c|}{3} & \multicolumn{1}{c|}{7} & 10 & 7 & \multicolumn{1}{c|}{15} & 14 & 13 & \multicolumn{1}{c|}{31} & 18 & 18 \\ \hline
\multicolumn{1}{|c|}{\CFN} & \multicolumn{1}{c|}{2} & \multicolumn{1}{c|}{3} & 5 & 3 & \multicolumn{1}{c|}{7} & 7 & 6 & \multicolumn{1}{c|}{15} & 9 & 9 \\ \hline
\end{tabular}
\caption{\label{table_dimensions_kappa2} For the equivariant models for $\kappa=2$, and for small numbers of leaves $n$, we show the expected dimension ($\mathrm{edim}$) and the actual dimension ($\mathrm{dim}$) of the varieties of the $n$-sunlets $\SS_n$. The dimension of $\EE^G$ and the dimension of the ambient space $\LL^G_n$ are also shown. Note that in both models, the varieties of the 3-sunlets fill the whole space $\LL^G_3$.} 
\end{table}

\begin{table}[]
\centering
\begin{tabular}{cc|ccc|ccc|}
\cline{3-8}
\multicolumn{1}{l}{} & \multicolumn{1}{l|}{} & \multicolumn{3}{c|}{$n=3$} & \multicolumn{3}{c|}{$n=4$} \\ \hline
\multicolumn{1}{|l|}{Model} & \multicolumn{1}{l|}{$\dim \EE^G$} & \multicolumn{1}{c|}{$\dim \LL_3^G$} & edim & dim & \multicolumn{1}{c|}{$\dim \LL_4^G$} & edim & dim \\ \hline
\multicolumn{1}{|c|}{\GM{4}} & 21 & \multicolumn{1}{c|}{63} & 60 & 60 & \multicolumn{1}{c|}{255} & 84 & 84 \\ \hline
\multicolumn{1}{|c|}{SS} & 11 & \multicolumn{1}{c|}{31} & 30 & 29 & \multicolumn{1}{c|}{127} & 42 & 42 \\ \hline
\multicolumn{1}{|c|}{\KP{3}} & 6  & \multicolumn{1}{c|}{15} & 15 & 14 & \multicolumn{1}{c|}{63} & 21 & 21 \\ \hline
\multicolumn{1}{|c|}{\KP{2}} & 4  & \multicolumn{1}{c|}{9} & 10 & 9 & \multicolumn{1}{c|}{35} & 14 & 14 \\ \hline
\multicolumn{1}{|c|}{\JC} & 2  & \multicolumn{1}{c|}{4} & 5 & 4 & \multicolumn{1}{c|}{14} & 7 & 7 \\ \hline
\end{tabular}
\caption{\label{table_dimensions} 
For the standard equivariant models for $\kappa=4$, and for small numbers of leaves $n$, we show the expected dimension ($\mathrm{edim}$) and the actual dimension ($\mathrm{dim}$) of the varieties of the $n$-sunlets $\SS_n$, $n=3,4$. In the case of the 3-sunlets, the actual dimension does not reach the expected dimension for \KP{3} and \SSM, while for \JC and \KP{2}, the 3-sunlet fills the whole space $\LL_3^G$. For 4-sunlets, both values coincide. We refer to our supplementary files for computations for \KP{2}, \KP{3}, SS, and \GM{4}; see also \cite{grosslong}.}
\end{table}

A binary
semi-directed phylogenetic network with $n$ leaves and $r$ reticulations has
$2n - 3 + 3r$ edges. 
In terms of the number of parameters in the standard parametrization $\varphi_\N$ of a
level-1 phylogenetic network, we have
\[
a^G_1 - 1 + (2n - 3 + 3r)(a^G_2 - a^G_1) + r
\]
parameters coming from the root distribution, the transition matrices on each edge,
and the $r$ reticulation mixing parameters (cf. Lemma \ref{dim_tensors}). Since there is a loss
of dimension associated to each reticulation node, we end up with the formula
\begin{equation}\label{eq_edim}
 a^G_1 - 1 + (2n - 3)(a^G_2 - a^G_1) + r(2a^G_2 - 3 a^G_1 + 1),
\end{equation}
which is the same formula as for the expected dimensions
in Definition \ref{def:edim} but with quantities
replaced by their respective formulas in terms of $a^G_1$ and $a^G_2$. Note that this is a drop of $r a^G_2$ from the initial parameter count.

\begin{thm}\label{thm:dimensionadd}
{Consider a $G$-equivariant model on a network $\N$. Let $e$ be a split edge of $\N$ and write $\N$ as the gluing of two networks $\N_1$ and $\N_2$ along $e$, so that $\N=\N_1\ast \N_2$. Then, 
 \[\dim(\V^G_\N) = \dim(\V^G_{\N_1}) + \dim(\V^G_{\N_2}) - \dim(\MM^G) - \dim(\W^G).\]}
\end{thm}

\begin{proof}
Write $\ell_1 \in L(\mathcal{N}_1)$ and $\ell_2 \in L(\mathcal{N}_2)$ for the joining leaves of $\mathcal{N}_1$ and $\mathcal{N}_2$, respectively. The edge $e$ has an induced orientation, which we can assume is from $\N_1$ to $\N_2$ without loss of generality. Then in network $\N_2$ we can take $\ell_2$ as the root and in network $\N_1$ we can assume that $\ell_1$ is not the root. 
Write $A= L(\N_1)\setminus \{\ell_1\}$ and $B=L(\N_2)\setminus \{\ell_2\}$ for the other leaves of $\N_1$ and $\N_2$, respectively. 
Consider the variety $\V'_{\N_2}$ defined as the closure of the image of the restriction of
$\varphi_{\N_2}$ to 
$\pi=\mathbf{1}$. 
{That is, $\V'_{\N_2}$ is the closure of conditional distributions of the leaves in $B$ given the root leaf $\ell_2$.}
We have that $\dim(V'_{\N_2}) = \dim(\V_{\N_2}) - \dim(\W^G)$. 
Given $P^1 \in \V_{\N_1}$ and $P^2 \in V'_{\N_2}$, consider $P\in \otimes^n W$ with coordinates
\begin{eqnarray}\label{def_P}
p_{x_A,x_B}=\sum_{x_l \in \Sigma} p^1_{x_A,x_l}\, p^2_{x_B,x_l}.
\end{eqnarray}
Clearly, we have
\begin{eqnarray*} \label{dec_flat} 
\flatt_{A|B}(P) = \flatt_{A|\ell_1}(P^1) \, \flatt_{\ell_2 | B}(P^2). 
\end{eqnarray*}
Consider the map 
\begin{eqnarray*}
\begin{array}{rcl}
 \phi: \V_{\N_1} \times V'_{\N_2} &\rightarrow& \V_{\N}\\
 (P^1,P^2)&\mapsto & P
\end{array}
\end{eqnarray*}
This map is dominant because $\phi$ maps  $\Im \varphi_{\N_1}\times\Im \varphi_{\N_2}$ onto tensors $P\in\Im \varphi_\N$ and the claim follows by taking closure: 
\begin{eqnarray}\label{ast_variety}
\V_{\N}=\overline{\phi(\V_{\N_1}\times \V'_{\N_2})}.
\end{eqnarray}
We need to show that the preimage of a general point has dimension $\dim(\MM^G)$, to complete the proof. 

Generically, the matrices $\flatt_{A|B}(P)$, $\flatt_{A|\ell_1}(P^1)$ and $ \flatt_{\ell_2 | B}(P^2)$ have rank $\kappa$. Indeed, if all the transition matrices in the networks are taken to be the identity matrix, these three matrices are easily seen to have rank $\kappa$. Since the rank is a lower semicontinuous function, the claim follows. 

Let $M$ be a $\kappa^m \times \kappa^n$ matrix with rank $\kappa$. If we have two factorizations: $M = CD = EF$, where $C$ and $E$ are $\kappa^m \times \kappa$ and $D$ and $F$ are $\kappa \times \kappa^n$, then there exists a matrix $X \in GL_\kappa$ such that
$E = CX$ and $F = X^{-1}D$. Hence, to conclude it suffices to show that if $C,D,E,F$ are $G$-equivariant matrices, then the matrix $X$ is $G$-equivariant as well. 

Given $g\in G$, as $C$ is $G$-equivariant we have
\begin{eqnarray*}
E_{g(i),g(j)}=\sum_l C_{g(i),l} X_{l,g(j)}=\sum_l C_{i,g^{-1}(l)}X_{l,g(j)}=\sum_k C_{i,k}X_{g(k),g(j)}.
\end{eqnarray*}
As $E$ is $G$-equivariant this expression must be equal to $E_{i,j}=\sum_k C_{i,k}X_{k,j}.$ Thus for each $g\in G$ and each $i,j$ we have
\[\sum_k C_{i,k}(X_{k,j}-X_{g(k),g(j)})=0.\]
As $C$ has rank $\kappa$, its kernel is zero and as a consequence the above system of equations has zero as its unique solution. Thus $X_{k,j}=X_{g(k),g(j)}$ for each $g\in G$, and we conclude that $X$ is $G$-equivariant.
\end{proof}

For each $k\geq 3$, let $d^G_k$ be the defectivity of the $k$-sunlet; that is,
$d^G_k$ is the loss of dimension from the expected dimension for the variety of a $k$-sunlet $\SS_k$. In symbols
\begin{eqnarray}\label{def_formula}
d^G_k & = & \edim(\V^G_{\SS_k})-\dim(\V^G_{\SS_k}) \nonumber \\
& = & a^G_1 - 1 + (2k - 3)(a^G_2 - a^G_1) + (2a^G_2 - 3 a^G_1 + 1) 
- \dim(\V^G_{\SS_k}).
\end{eqnarray}
Using Theorem~\ref{thm:dimensionadd} 
we have the following formula for the dimension of a level-1 phylogenetic
network.

\begin{corollary}\label{cor:cycledimsum}
 Let $\N$ be a binary level-1 network with $n$ leaves, $r$ reticulations,
 and for each $k \geq 3$ write $\cyc{k}$ for the number of $k$-cycles in $\N$.
 Then,
\begin{eqnarray*}
\dim(V^G_\N) & = & \edim V_{\N}^G -\sum_{k\geq 3} d_k^G \cyc{k}  \\
 & = & a^G_1 - 1 + (2n - 3)(a^G_2 - a^G_1) + r(2a^G_2 - 3 a^G_1 + 1) - \sum_{k \geq 3} d^G_k\, \cyc{k}.
\end{eqnarray*}
\end{corollary}

\begin{proof}
We use Theorem~\ref{thm:dimensionadd} and induction to complete the
proof. Let $\N$ be a network. If $\N$ is a $k$-sunlet then $n = k$, $r = 1$, $\cyc{k} = 1$, 
and all other $\cyc{i} = 0$. Then the formula
reduces to 
\[
a^G_1 - 1 + (2k - 3)(a^G_2 - a^G_1) + 1(2a^G_2 - 3 a^G_1 + 1) - d^G_k
\]
which is the correct dimension by the definition of $d^G_k$.  If $\N$ is a tree with $n$ leaves, the formula is $a^G_1 - 1 + (2n - 3)(a^G_2 - a^G_1)$
which is correct because equivariant tree models have the expected dimension by \cite[Theorem 3.5]{CFM}.

If $\N$ is not a sunlet then there is a tree edge
that splits $\N$ into two strictly smaller networks $\N_1$ and $\N_2$. For the networks $\N, \N_1,$ and $\N_2$, 
write $n, n_1, n_2$ for the number of their leaves, $r, r_1, r_2$ for the number of their reticulations and $\cyc{k},\cyc{k,1},\cyc{k,2}$ for the number of their $k$-cycles, respectively.
Note that $n = n_1 + n_2 - 2$, $r = r_1 + r_2$, and $\cyc{k} = \cyc{k,1} + \cyc{k,2}$.
By induction, since $\N_1$ and $\N_2$ are smaller, they satisfy the stated formulas
for the dimension, namely
\[
\dim V^G_{\N_i} = (a^G_1 - 1) + (2n_i - 3)(a^G_2 - a^G_1) + r_i(2a^G_2 - 3 a^G_1 + 1) - \sum_{k \geq 3} d^G_k \, \cyc{k,i},\quad i=1,2.
\]
Now, Theorem~\ref{thm:dimensionadd}, together with straightforward manipulations, implies that
\begin{eqnarray*} 
 \dim(V^G_\N) & = & \dim(V^G_{\N_1}) + \dim(V^G_{\N_2}) - \dim(\MM^G) - \dim(\W^G)  \\
 & = & a^G_1 - 1 + (2n - 3)(a^G_2 - a^G_1) + r(2a^G_2 - 3 a^G_1 + 1) - \sum_{k \geq 3} d^G_k \, \cyc{k}. 
\end{eqnarray*}
This concludes the proof. 
\end{proof}

We believe that for most models, most of the terms $d^G_k$ are equal to zero,
and the $k$-sunlets have the expected dimension (see Table \ref{tab:valuesofd}). 
In fact, we have the following
useful result that describes the relationship between the values $d^G_k $ and $d^G_{k+1}$.

\begin{lemma}\label{lem:sunlet}

For any $G$-equivariant model and any $k\geq 3$, we have \[d^G_{k+1} \leq d^G_{k}.\]
In particular, 
 if the $k$-sunlet under the $G$-equivariant model has the expected dimension
 then the $(k+1)$-sunlet also has the expected dimension. 
\end{lemma}

\begin{proof}
For a given $(k+1)$-sunlet $\SS_{k+1}$, suppose that the leaves are labeled in circular
order from $1$ to $k+1$ and that $k+1$ is the leaf below the reticulation.
Since the root can be at any leaf besides $k+1$, we can assume it is at leaf $1$. 
Let $\pi$
be the root distribution.
Let $A_1, \ldots, A_k$ be $G$-equivariant transition matrices associated to the leaves
$1, \ldots, k$, let $B_1, \ldots, B_{k-1}$ be the $G$-equivariant transition matrices associated
to the non-reticulation edges on the sunlet (see Figure \ref{fig:kcycle}). Let $t\in \EE^G$ be the tensor associated to the reticulation vertex and its three edges.
Let $P=f_{\SS_{k+1}}^G (\pi,A_1,\ldots,B_{k-1},t)$ be the image of generic parameters under $f_{\SS_{k+1}}^G$, and 
consider the fiber consisting of all tuples of parameters
that yield the same joint distribution $P$. The dimension of the fiber is
$d^G_{k+1}$. We need to show that this fiber has dimension $\leq d^G_k$.

We compute two marginal distributions of $P$ (see Figure \ref{fig:kcycle}).
First we look at the marginalization over the variable at the leaf $k+1$. We are left with a tree distribution $P_1$.
The resulting tree $\T$ is a caterpillar from $1$ to $k$, whose transition matrices associated
to the leaves $1$ and $k$ are $\bar{A}:=A_1B_1$ and $\bar{B}=B_{k-1}A_k$, respectively, with all the other parameters unchanged (see Figure \ref{fig:kcycle}). By \cite[Theorem 3.5]{CFM}, trees without degree-2 nodes have the expected dimension. Thus for a generic choice of the point $P$, there are finitely
many parameter values for $A_2, \ldots, A_{k-1}$, $B_2, \ldots, B_{k-2}$, 
$\pi$, $\bar{A}$, and $\bar{B}$ that are compatible with this marginal distribution, i.e. \[P_1=\varphi_\T^G(\pi,\bar{A},A_2, \ldots, A_{k-1},B_2, \ldots ,B_{k-2},\bar{B}).\]

Second, we look at the marginalization over the leaf $2$. The resulting
distribution $P_2$ arises from a $k$-sunlet $\SS_k$, with leaves $1$, $3, \ldots, k+1$, and parameter
matrices $A_1, A_3, A_4, \ldots, A_k$ associated to the leaf edges, $\bar{C}:=B_1B_2$, $B_3, \ldots, B_{k-1}$ associated to the internal edges, the tensor $t$, and the root distribution $\pi$ 
\[P_2=f^G_{\SS_k}(\pi,A_1, A_3, A_4, \ldots, A_k,\bar{C},B_3,\ldots,B_{k-1},t).\]
By definition of $d^G_k$, the fiber for $P_2$ under $f_{\SS_k}^G$ has dimension $d^G_k$.

We claim that for a generic point in the fiber $F=(f^G_{\SS_k})^{-1}(P_2)$, there are 
at most finitely many choices for parameters on $\tilde{\Theta}_{\SS_{k+1}}^G$ that are compatible with it. 
\begin{figure}
 \centering
 \includegraphics[scale=0.75]{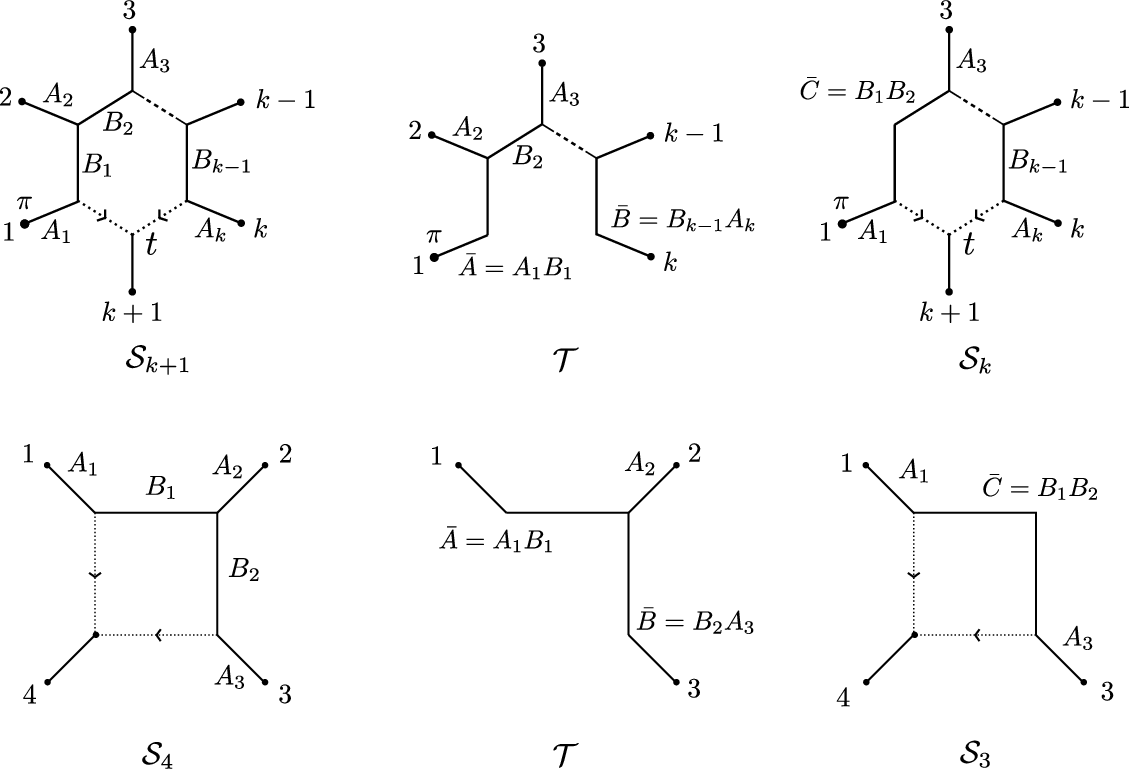} 
 \caption{This figure illustrates the proof of Lemma \ref{lem:sunlet}. Top left: the $(k+1)$-sunlet considered in the proof. Top center and right: the networks obtained by marginalizing over the variables associated with leaves $k+1$ and $2$, respectively. Bottom: the corresponding networks in the case $k=3$.
 \label{fig:kcycle}}
\end{figure}
Indeed, consider a choice of parameters in $F$: 
\[
(\tilde{\pi}, \tilde{A}_1, \tilde{A}_3, \ldots, \tilde{A}_k, \tilde{C}, \tilde{B}_3, \ldots, \tilde{B}_{k-1}, \tilde{t} )\in \tilde{\Theta}_{\SS_k}^G. 
\]

We need to show that given these parameters, there are finitely many choices for
$A_2$, $B_1$, and $B_2$ that are compatible with $P$. 
We know that if the parameters are compatible with $P$, then they lie over the fiber of $P_1$ under $\varphi_\T^G$, which is finite. 

Assume that $k\geq 4$. This gives a finite number of possibilities for $B_2$, $A_2$ and $\bar{A}$. By solving $B_1=\tilde{A}_1^{-1}\cdot \bar{A}$, we see that there are a finite number of possibilities for $B_1$, too.
This shows that the dimension of the fiber is
at most equal to $d^G_k$. This argument works for $k \geq 4$.

In the case $k = 3$, we proceed in the same way, but now the justification of the dimension of the fibers of $f_{\SS_4}^G$ is as follows: the marginalization over leaf 4 gives rise to the tripod tree and there are finitely many possibilities for the transition matrices $\bar{A}=A_1B_1$, $A_2$ and $\bar{B}=B_2A_3$ compatible with the marginal distribution $P_1$. 
The fiber of the marginalization $P_2$ under $f_{\SS_3}^G$ has dimension $d^G_3$. For every choice of parameters $(\tilde{\pi},\tilde{A}_1,\tilde{C},\tilde{A}_3,\tilde{t})$ in this fiber, we can solve for $B_1=\tilde{A}_1^{-1} \bar{A}$ and $B_2=\bar{B} \tilde{A}_3^{-1}$ to obtain a finite number of possibilities for these matrices. As above, this shows that the dimension of the fiber is at most equal to $d^G_k$. 
\end{proof}

\begin{table}[]
\begin{tabular}{|c||c|c|c|c|c|c|c|}
\hline
Model & \GM{2} & \CFN & \GM{4} & \SSM & \KP{3} & \KP{2} & \JC \\ \hline
$d^G_3$ & 3 & 2 & 0 & 1 & 1 & 1 & 1 \\ \hline
$d^G_4$ & 1 & 1 & 0 & 0 & 0 & 0 & 0 \\ \hline
$d^G_5$ & 0 & 0 & 0 & 0 & 0 & 0 & 0 \\ 
\hline
\end{tabular}
 \caption{Values of the defectivity $d^G_k$ of the $k$-sunlet for $k=3,4,5$ and the standard equivariant models.}
 \label{tab:valuesofd}
\end{table}

The following result (which follows directly from Corollary \ref{cor:cycledimsum} and Lemma \ref{lem:sunlet}) shows that, regardless of the number of states or the equivariant model considered, it suffices to check that 3-sunlets have the expected dimension to ensure that all binary level-1 networks do as well.

\begin{corollary}
For any $G$-equivariant model for which 3-sunlets have the expected dimension and any binary level-1 network $\N$ with $n$ leaves, we have $\dim(V^G_\N)=\edim(V^G_\N)$ and this equals
\[ a^G_1 - 1 + (2n - 3)(a^G_2 - a^G_1) + r(2a^G_2 - 3 a^G_1 + 1),
\]
where $r$ is the number of reticulation nodes.
\end{corollary}

In all, we have the following formulas for the dimensions of the standard equivariant models on
binary level-1 networks. 

\begin{thm}\label{conj:dimensions}
 Let $\N$ be a binary level-1 network with $n$ leaves, $r$ reticulations,
 $\cyc{3}$ 3-cycles (triangles), and $\cyc{4}$ 4-cycles. Then the dimension of the phylogenetic network model for the standard equivariant models is the following:
 
\begin{center}
\begin{tabular}{cll}
\GM{2} & : & $4n-5 + 3r - 3 \,\cyc{3} - \,\cyc{4}$ \\
\CFN & : & $2n-3 + 2r - 2\,\cyc{3} - \,\cyc{4}$ \\
\GM{4} & : & $24n - 33 + 21 r$ \\
\SSM & : & $12n - 17 + 11r - \,\cyc{3}$ \\
\KP{3} & : & $6n - 9 + 6r - \,\cyc{3}$ \\
\KP{2} & : & $4n-6 + 4r - \,\cyc{3}$ \\
\JC & : & $2n-3 + 2r -\,\cyc{3}$ 
\end{tabular}
\end{center}
\end{thm}

\begin{proof}
These formulas follow immediately from Corollary \ref{cor:cycledimsum}, Lemma \ref{lem:sunlet}, and the formulas for $d^G_k$ in Table \ref{tab:valuesofd}.
For example, suppose we wanted to
compute the dimension formula for the 2-state model \GM{2}.
We have that $a^G_1 = 2$ and $a^G_2 = 4$ in this case,
as well as $d^G_3 = 3$, $d^G_4 = 1$, and $d^G_k = 0$ for all $k \geq 5$.
\end{proof}

For later purposes, we need to investigate for which equivariant models the variety of the tripod fills the whole space $\LL^G_3$. 
Given a permutation group $G$ acting on $\Sigma$, for each $g\in G$ write $\mathrm{fix}(g)$ for the number of elements in $\Sigma$ that remain invariant under the action of $g$.
By Burnside's lemma (see  \cite[Theorem 3.24]{Rotman1995}),
\[a^G_k=\dim\, (\otimes^k W)^G=\frac{1}{|G|}\sum_{g\in G} \mathrm{fix}(g)^k.\]

\begin{lemma}\label{lem_dimtrees} 
Let $\T$ be any trivalent tree with $n$ leaves. Then, $\mathrm{codim}(V_{\T}^G)>0$ if and only if either $\kappa\geq 3$, or $\kappa=2$ and $n>3$.
\end{lemma}

\begin{proof} 
For trivalent trees $\T$ with $n$ leaves, the number of edges is $|E(\T)|=2n-3$. Under a $G$-equivariant model, we have that 
\begin{eqnarray*}
 \dim V^G_{\T}
 & = & (a_1^G-1)+(2n-3)\cdot (a_2^G-a_1^G)  \\
& = & \frac{1}{|G|}\sum_{g\in G} \left ( (2n-3) \mathrm{fix}(g)^2-(2n-4)\mathrm{fix}(g)-1 \right ).
\end{eqnarray*}
Since $\dim \mathbb{L}^G_n=a_n^G-1=\frac{1}{|G|}\sum_{g\in G}(\mathrm{fix}(g)^n-1)$, we infer that the codimension of $V^G_{\T}$ is 
\begin{eqnarray*}
 \mathrm{codim}\, V_\T^G 
 & = & \frac{1}{|G|} \sum_{g\in G} p_n\left (\mathrm{fix}(g) \right ),
\end{eqnarray*}
where $p_n(x)=x^n-(2n-3)x^2+(2n-4)x$. It is immediate that $x=0$ and $x=1$ are roots. It is straightforward to check that there is another root $\alpha_n\in(1,2]$, which tends to $1$ as $n$ grows, and there are no more positive roots. So, $p_n(m)\geq 0$ for any  non-negative integer $m$ (note that $p_n(0)=p_n(1)=0$).

First, consider the case $\kappa=2$. 
For $G=\{e\}$, we have $\mathrm{fix}(e)=2$. Then, $\codim V^G_{\T}=p_n(2)=2^n-4n+4$, which is $0$ if $n=3$, and is strictly positive if $n>3$. %
For $G=\mathfrak{S}_2=\{e,(12)\}$, we have $\mathrm{fix}(e)=2$ and $\mathrm{fix}((12))=0$. Then, $\codim(V^G_{\T})=2^{n-1}-2n+2$, which is 0 if and only if $n=3$. %
This shows that for $\kappa=2$, the varieties of the tripod fill the whole space $\LL^G_3$ for the \GM{2} and the \CFN models and have positive codimension for $n>3$. 

Next, consider the case $\kappa\geq 3$. For any group $G \leq \mathfrak{S}_{\kappa}$, the term $\mathrm{fix}(e)=\kappa\geq 3$ and $p_n(\mathrm{fix}(e))>0$. Since all the other terms in the sum above are $\geq 0$, the codimension of $V^G_{\T}$ is strictly positive. 
\end{proof}

The above lemma is needed to compare the dimension of the varieties associated to tripods and 3-sunlets.

\begin{prop}\label{prop:dim3sunlet} 
Consider a $G$-equivariant model on $\kappa$ states, $\kappa \geq 3$. Then the variety of the 3-sunlet $V_\N^G$ has larger dimension than the variety of the tripod $V_{\T}^G$. 
\end{prop}

\begin{proof}
Let $f=f_\N^G$ be the parametrization of the 3-sunlet $\N$ with reticulation node the parent of leaf 1, and let $\varphi_\T^G$ be the parametrization of the tripod $\T$. To prove that $\dim V_{\N}^G> \dim V_{\T}^G$, it is enough to give parameters $\theta=(\pi;M_2,M_3,M; t)\in \tilde{\Theta}^G_\N$ for which the Jacobian $\Jac$ of the parametrization $f$ satisfies \[\rank\, \Jac(\theta)>\dim V_{\T}^G.\]
By \cite{CFM}, we know that  
the no-evolution point $P^0=\varphi_{\T}^G(\pi;\mathrm{Id},\mathrm{Id},\mathrm{Id})$ is a smooth point of $V_{\T}^G$ for a generic $\pi$. Thus, if $\theta^0=(\pi;\mathrm{Id},\mathrm{Id},\mathrm{Id})$, then the Jacobian of $\varphi_{\T}^G$ at  $\theta^0$ has rank equal to $d=\dim V_{\T}^G$. By Lemma \ref{lem_dimtrees}, $d$ is smaller than $\dim \LL^G_3$.

We now define parameters $\theta = (\pi; M_2, M_3, M; t)$ for the 3-sunlet network (here $M_i$ refers to the transition matrix of the pendant edge to leaf $i$ and $M$ to the transition matrix of the non-reticulation edge). 
Fix a generic distribution $\pi$ and let $t\in \EE^G$ be the tensor defined by
\[
{t_{xxk} = 1 \quad \text{for all } x, k \in \Sigma,}
\]
and all other entries equal to zero.
We choose transition matrices
$M_2 = M_3 =\mathrm{Id}$ and let $M$ be the matrix whose off-diagonal entries are equal to some fixed $a \in \mathbb{R}$, $a \neq 0$, and whose diagonal entries are $b = 1-(\kappa-1)a$.

We consider the free parameters in $\tilde{\Theta}_\N^G$ included in: $\pi_j$ for $j< \kappa$, $M^2_{i,j}$, $M^3_{i,j}$, $M_{i,j}$, $i\in [\kappa]$, $ j<\kappa$, and $t_{x,j,j}$, $t_{x,k,x}$ for $x<\kappa$, $j\in [\kappa]$, $k\neq x$. Note that the constraints on $t$ give $t_{x,j,k}=t_{x,j,x}+t_{x,k,k}-t_{x,k,x}$ for $x<\kappa$, and $t_{\kappa,j,k}=1-\sum_{x<\kappa} t_{x,j,k}$, so the other parameters of the tensor can be written in terms of the ones chosen here. On the other hand, the action of $G$ might give fewer free parameters than the ones listed above. The parametrization map $f$ has coordinates 
\[{f}_{x_1,x_2,x_3}=\sum_{u,v \in [\kappa]}\pi_u M^2_{u,x_2}M_{u,v}M^3_{v,x_3}t_{x_1,u,v},\]
where each non-free parameter must be substituted by its expression in terms of the free parameters above.

Within the set of free parameters considered above, remove the free parameters of type $t_{x,k,x}$ and call $\mathcal{P}$ this subset of parameters. We first consider the restriction of the Jacobian $\Jac$ of $f$ at $\theta$ to this subset $\mathcal{P}$ of columns, $\Jac_{|\mathcal{P}}(\theta)$.
If $\varepsilon_{x,y}$ denotes the Kronecker delta,  for a pattern $(x_1,x_2,x_3)$, the 
partial derivatives at $\theta$ with respect to these parameters are:
\begin{eqnarray*}
\frac{\partial \, {f}_{x_1,x_2,x_3}}{\partial \pi_j}(\theta)
& = & \varepsilon_{x_1,j}\varepsilon_{x_2,j} m_{j,x_3}-\varepsilon_{x_1,\kappa}\varepsilon_{x_2,\kappa} m_{\kappa, x_3}\,,\\
\frac{\partial \, {f}_{x_1,x_2,x_3}}{\partial M^2_{j,x}}(\theta) 
& = & (\varepsilon_{x_2,x}-\varepsilon_{x_2,\kappa})\varepsilon_{x_1,j}\pi_j m_{j,x_3}\,,\\
\frac{\partial \, {f}_{x_1,x_2,x_3}}{\partial M^3_{j,x}}(\theta) 
& = & (\varepsilon_{x_3,x}-\varepsilon_{x_3,\kappa})\varepsilon_{x_1,x_2}\pi_{x_2} m_{x_2,j}\,,\\
\frac{\partial \, {f}_{x_1,x_2,x_3}}{\partial t_{x,j,j}}(\theta)
& = & (\varepsilon_{x_1,x}-\varepsilon_{x_1,\kappa})\varepsilon_{x_3,j}\pi_{x_2} m_{x_2,x_3}\,.
\end{eqnarray*}

It is easy to see that when $a=0$,  the restriction  $\Jac_{|\mathcal{P}}(\theta)$ coincides with the Jacobian of $\varphi_\T^G(\pi,N^1,N^2,N^3)$ at $\theta^0$. Thus, when $a=0$, the rank of $\Jac_{|\mathcal{P}}(\theta)$ is equal to $d$. 
As the partial derivatives are linear in $M$ and this matrix is $M=(b-a)Id+a\textbf{1}$,  the rank of $\Jac_{|\mathcal{P}}(\theta)$ is at least $d$ when $a$ takes a generic value.

Now we check that the rank of the full Jacobian $\Jac(\theta)$ is larger than the rank of the restriction $\Jac_{|\mathcal{P}}(\theta)$. Consider two different states $r,s \in [\kappa]$  with $r\neq \kappa$, and add the column $\frac{\partial }{\partial t_{r,s,r}}$. We have
\[\frac{\partial\, f_{x_1,x_2,x_3} }{\partial t_{r,s,r}}(\theta)=
(\varepsilon_{x_1,r}-\varepsilon_{x_1,\kappa})
(\varepsilon_{x_2,s}-\varepsilon_{x_3,s})
\pi_{x_2} m_{x_2,x_3}.
\]
We show that the column corresponding to this partial derivative is linearly independent of those corresponding to the partial derivatives of the parameters in $\mathcal{P}$. Indeed, consider a linear combination 
\begin{equation}\label{eq:lincomb}
\sum a_i\frac{\partial}{\partial \pi_i}+\sum b_{i,j}\frac{\partial}{\partial M^2_{i,j}}+\sum c_{i,j}\frac{\partial}{\partial M^3_{i,j}}+\sum d_{i,j}\frac{\partial}{\partial t_{i,i,j}}+e\, \frac{\partial}{\partial t_{r,s,r}}=0.
\end{equation}

When we look at the row $(x_1,x_2,x_3)$ of $\Jac_{|\mathcal{P}}(\theta)$ with $x_1\neq x_2$, we have all entries equal to zero, except, possibly, for the columns corresponding to $M^2$ and $t$. We consider different rows of the matrix to show that all these coefficients are zero. By considering another state $l\neq r,s$ (here we need $\kappa \geq 3$) we have the following:  

\begin{itemize}
\item[-] For the $(r,l,r)$-row, note that $\frac{\partial\, f_{r,l,r}}{\partial t_{r,s,r}}(\theta)$ vanishes as well. Thus, all columns have zero entries except the corresponding to $M^2_{r,l}$, so we obtain $b_{r,l}=0$. 
\item[-] For the $(r,l,l)$-row, all columns vanish except those corresponding to $M^2_{r,l}$ and to $t_{r,r,l}$. Since $b_{r,l}=0$, we get $d_{r,l}=0$. 
\item[-] For the $(r,s,l)$-row, as $d_{r,l}=0$, 
the only terms that survive in \eqref{eq:lincomb} are $b_{r,s}\frac{\partial \, f_{r,s,l}}{\partial M^2_{r,s}}(\theta)+e\frac{\partial\,f_{r,s,l} }{\partial t_{r,s,r}}(\theta)=0$. This is $b_{r,s}\pi_ra+e \pi_sa=0$, which implies $b_{r,s}\pi_r+e \pi_s=0$ if $a\neq 0$.
\item[-] For the $(r,s,r)$-row, from
\eqref{eq:lincomb} we get  $b_{r,s}\frac{\partial \, f_{r,s,r}}{\partial M^2_{r,s}}(\theta)+e\frac{\partial\,f_{r,s,r} }{\partial t_{r,s,r}}(\theta)=0.$ This gives $b_{r,s}\pi_rb+e \pi_sa=0$.
If $a\neq b$, $a\neq 0$, and $\pi_s\neq0$, this equation together with the former gives $e=0$. 
\end{itemize}

This shows that $\frac{\partial }{\partial t_{r,s,r}}$ is linearly independent of the other columns. 
Therefore, for generic $a$ and generic $\pi$, the rank of $\Jac(\theta)$ is strictly greater than $\dim V_\T^G$, as we wanted to prove.
\end{proof}

\begin{rmk}
From the proof above, it can be deduced that the no-evolution point is a singular point of the 3-sunlet variety.
\end{rmk}

\subsection{Identifiability of continuous parameters}
Now we turn our attention to identifiability of continuous parameters. In terms of algebraic geometry, generic identifiability of continuous parameters requires that the parametrization map has finite fibers for generic points in the image. In other words, the dimension of the image and the dimension of the domain must be the same. Thanks to the results above, we can only expect generic identifiability of the continuous parameters for the reparametrization map $f_\N^G$.

 Moreover, we can only expect identifiability up to permutations: as in the case of models on phylogenetic trees, permuting the distribution at the root and the rows of transition matrices accordingly gives rise to the same distribution. If the reparametrization map $f^G_\N$ has generic finite fibers, then the preimage of a generic point $p= f^G_{\N}(\theta_0)$ can contain permutations of the parameters in $\theta_0$ and possibly other points. However, when we restrict to a neighborhood of $\theta_0$ (analytic neighborhood), $\theta_0$ is the unique preimage of $p$. Therefore, if $f^G_\N$ has generic finite fibers, we say that the continuous parameters are 
generically locally identifiable. 

\begin{corollary} \label{cor:cont-params}
 For the \GM{4} phylogenetic network model on a binary level-1 network $\N$, the continuous parameters of the reparametrization $f_\N^G:\tilde{\Theta}_\N^G\longrightarrow \LL_n^G$ are generically locally identifiable. 
 
 Similarly, if $G$ is \SSM, \KP{3}, \KP{2}, or \JC, and $\N$ is a network without 3-cycles, then the continuous parameters of the reparametrization $f^G_\N:\tilde{\Theta}^G_\N\longrightarrow \LL_n^G$ are generically locally identifiable.
\end{corollary}
\begin{proof} Theorem~\ref{conj:dimensions} proves that, in the cases we are considering, $V_\N^G$ has the expected dimension. That is, the dimension of $V_\N^G$ coincides with the dimension of the parameter space $\tilde{\Theta}^G_\N$. Thus, the generic fibers of $f_\N^G$ are finite and the parameters are generically locally identifiable.
\end{proof}

\section{Identifiability of Networks from Rank Conditions}
\label{sec:id-via-flatt}

In this section, we first establish rank conditions on flattenings that can be used to distinguish two networks with different features, for example, networks with different split edges or networks with different induced bipartitions after removing some edges. These rank conditions will allow us to show that any two distinct level-1 networks with cycles of length at least 6 are weakly algebraically distinguishable under any equivariant model (Theorem~\ref{thm:largecycles}). Furthermore, for equivariant models, we will give sufficient conditions to establish weak generic identifiability for all binary level-1 networks with cycles of length at least $k$ (Theorem~\ref{thm:k-to-infinity}), which will later allow us to strengthen our results for specific models in Section~\ref{sec:smallcycles}.

\subsection{Rank conditions on flattenings}

Let $\T$ be a phylogenetic tree rooted at node $\rho$. Here, we consider an alternative parametrization of $V_{\T}$ distinct from $\varphi_{\T}$. Keeping the notation of Subsection~\ref{subsec:Markovprocesses}, write $\theta=(\pi; \{M^e\}_{e\in E})$ for the parameters of $\varphi_{\T}$. Choose one edge $e_0$ adjacent to the root $\rho$ and replace $M^{e_0}$ by $A^{e_0}=D_{\pi}M^{e_0}$, while keeping the rest of the transition matrices unchanged, $A^e=M^e$ if $e\neq e_0$. 

One checks immediately that $\varphi_{\T}(x_L;\theta)=\psi_{\T}(x_L;(A^e)_{e})$ if we define \[\psi_{\T}(x_L;(A^e)_{e})=\sum_{\chi\in \mathrm{ext}(x_L)}\prod_{e\in E(\T)}A^e_{\chi(p(e)), \chi(c(e))}.\]
Therefore, we can omit the root parameter $\pi$ from the set of parameters. Note that, as $G \leq \mathfrak{S}_{\kappa}$ is a permutation group and the parameters $\theta$ are $G$-equivariant, so are the new parameters $(A^e)_{e}$.

Given a set of edges $e_1, \dots, e_s \in E(\T)$, construct a new tree $\T'$ by introducing new nodes $U= \{u_1, \dots, u_s \}$, where each node $u_j$ splits the directed edge $e_j = v \to w$ into two directed edges $\epsilon^1_j = v \to u_j$ and $\epsilon^2_j = u_j \to w$.
On the modified tree $\T'$, assign the identity matrix to each edge $\epsilon^1_j$, and the matrix $A^{e_j}$ to each edge $\epsilon^2_j$. {By a slight abuse of notation, we still denote by $\theta$ 
the resulting collection of parameters associated with the edges of $\T'$.}

The new nodes split the tree into $s+1$ subtrees $\T^{i}$, $i=1,\ldots,s+1$, and each tree $\T^{i}$ inherits the orientation and the parameters from $\T'$. We write $L_i=L(\T)\cap \T^{i}$ and denote the restriction of states or parameters to $\T^{i}$ with the subscript $i$: $\theta_i$.

According to the parametrization \eqref{def_coef} in Section~\ref{sec:preliminaries}, if $P\in \Im \psi_{\T}$ we have
\[p_{x_{L,U}}=\sum_{\chi\in \mathrm{ext}(x_{L,U})} \prod_{e\in E(\T)} A^e_{\chi(p(e)),\chi(c(e))}\qquad p_{x_{L_i,U_i}}=\sum_{\chi\in \mathrm{ext}(x_{L_i,U_i})} \prod_{e\in E(\T^i)} A^e_{\chi(p(e)),\chi(c(e))},\] 
and it is immediate  that 
\begin{equation}\label{eq:factor}
 p_{x_{L,U}}=\prod_{i=1}^{s+1} p_{x_{L_i,U_i}}.
\end{equation}

So, given particular states of the random variables at the nodes $u_1,\ldots,u_s$, we can write every component of $P$ as a product.

\bigskip
Our aim in what follows is to mimic this for the components of the parametrization of networks. 
First of all, note that the change of parameters described above also works for networks, that is, if $\N$ is a phylogenetic network and $\theta$ are evolutionary parameters on $\N$, then we can consider parameters $\theta'$ with no specific parameters for the root and the new map $\psi_\N$ or $\psi_\N^G$. 

Throughout this section, $A|B$ will denote a bipartition of the set of leaves $L=L(\N)$.

\begin{defi}
 Let $\N$ be a phylogenetic network, 
 and let $A|B$ be a bipartition of the leaf set $L(\N)$.
 Define $\mic{\N}{A|B}$ to be the minimum cardinality of a set of edges 
 $\{e_1,\ldots,e_s\}\subset E(\N)$
 such that every path from a leaf $a \in A$ to a leaf $b \in B$ contains at least one edge of the set. The value $\mic{\N}{A|B}$ is called the \emph{minimum cut} separating $A$ and $B$. 

\end{defi}

The following result, together with Proposition \ref{prop:ranklbound}, generalizes Theorem~\ref{thm:GM_rank} to networks. We refer the reader to \cite{Sullivant2026} for another proof in the GM case.

\begin{thm}\label{thm_flat} 
Let $\N$ be a phylogenetic network and consider a $\kappa$-state $G$-equivariant model. Let $P\in\Im \varphi^{G}_{\N}$.
\begin{enumerate}
\item[(a)] If $A|B$ is a bipartition of $L=L(\N)$, then 
\[\rank \flatt_{A|B}(P) \leq \kappa^{\mic{\N}{A|B}}.\]
\item[(b)] 
The block-rank of $\Tf_{A|B}(P)$ is bounded by the vector of multiplicities $\mathbf{m}(\mic{\N}{A|B})$:
\[\rk \Tf_{A|B}(P) \leq \mathbf{m}(\mic{\N}{A|B}).\]
\end{enumerate}
\end{thm}

\begin{proof}
Consider a collection of edges $\mathbf{e}=\{e_1,\ldots,e_s\}\subset E(\N)$ as above so that every path from a leaf in $A$ to a leaf in $B$ contains at least one edge of $\mathbf{e}$ and with minimal cardinality, $s=\mic{\N}{A|B}$. For each $i$, add a node $u_i$ in $e_i$ if $e_i$ is a tree edge, or take $u_i$ equal to the parent node of $e_i$ if it is a reticulation edge (see Example \ref{example_construc}) so that the set of leaves of each connected component of $\N \setminus \mathbf{e}$ is entirely contained in either $A$ or $B$.
Consider $U = \{u_1, \dots, u_s\}$. 
Write $\N_i$, for $i = 1, \ldots, c$, for the connected components of $\N\setminus U$. 
For each $\N_i$ denote by $R_i$ the set of reticulation vertices of $\N$ lying in $\N_i$, and $r_i$ its cardinality: $r_i=|R_i|$. 
Similarly, denote by $U_i=U\cap \N_i$ and $L_i=L\cap \N_i$. 
Note that $L_i$ and $R_i$ may be empty. 

From \eqref{eq:distr_net}, we have that if $P=\psi_{\N}(\theta)$, then we can write
\[P=\sum_{\sigma\in \{0,1\}^r} a_{\sigma} \psi_{\T_{\sigma}}(\theta), \quad \mbox{ where }a_{\sigma}=\prod_{j=1}^r \delta_j^{1-\sigma_j} (1-\delta_j)^{\sigma_j}.\]

Given $\sigma\in \{0,1\}^r$, write $\T_{\sigma}$ for the tree displayed by the network $\N$. For each $i=1,\ldots,c$, write $\sigma^{(i)} \in \{0,1\}^{r_i}$ for the restriction of $\sigma$ to $R_i$.  
Then, up to reordering the components $\N_i$, we can write $\sigma=(\sigma^{(i)})_{i=1,\dots,c}$. Similarly, we can decompose $a_{\sigma}=\prod_{i=1}^c a_{\sigma^{(i)}}$, where $a_{\sigma^{(i)}}=\prod_{j\in R_i} \delta_j^{1-\sigma_j} (1-\delta_j)^{\sigma_j}$ (and $a_{\sigma^{(i)}}=1$ if $R(i)=\emptyset$).
Also, the connected components $\N_i$ induce a partition of the tree $\T_{\sigma}$, 
\[\T_{\sigma} = \bigcup_{i=1}^c \T_{\sigma}^{i},\]
 where $\T_{\sigma}^{i}:=\T_{\sigma}\cap \N_i$. Note that $\T_{\sigma}^{i}$ may not be connected, so it may be a forest instead of a tree (see Example \ref{example_construc} below). 
Note also that if $R_i=\emptyset$, then $\T_{\sigma}^{i}$ does not depend on $\sigma$. 

For clarity, we will introduce the following notation. 
Given states $x_{L,U}=(x_v)_{v \in L\cup U}$ and $\sigma\in \{0,1\}^r$, define \[p^{\sigma}_{x_{L,U}}=\psi_{\T_{\sigma}}(x_{L,U};\theta).\]
Accordingly, if we set $p_{x_{L,U}}=\sum_{\sigma} a_{\sigma} \, p^{\sigma}_{x_{L,U}}$, then the coordinates $p_{x_L}$ of $P$ satisfy 
\begin{eqnarray}\label{sum_par}
p_{x_L}=\sum_{x_U\in [\kappa]^s} p_{x_{L,U}}.
\end{eqnarray}
Similarly, for each connected component $\N_i$, $i=1,\ldots,c$, we write 
\[
p^{\sigma}_{x_{L,U}\mid \N_i} =\psi_{\T^i_{\sigma}}(x_{L_i,U_i};\theta_i),
\] 
where $\theta_i$ is the restriction of $\theta$ to the space of parameters of $\T_\sigma^i$. 

Proceeding as in \eqref{eq:factor}, we can always write
\begin{eqnarray*}
 a_{\sigma} \cdot p^{\sigma} _{x_{L,U}} = 
  {\prod_{i=1}^c a_{\sigma^{(i)}}\cdot p^{\sigma}_{x_{L,U}\mid \N_i}}
\end{eqnarray*}
and note that every factor 
{$a_{\sigma^{(i)}} \cdot p^{\sigma}_{x_{L,U}\mid {\N_i}}$}
is independent of $\sigma^{(j)}$ for $j\neq i$. Therefore, 
{\begin{eqnarray}\label{aux_decomp}
 p_{x_{L,U}} & = & \sum_{\sigma\in \{0,1\}^r} a_{\sigma} \cdot p^{\sigma}_{x_{L,U}} = \nonumber
 \sum_{\sigma^{(1)}} \dots \sum_{\sigma^{(c)}} \;\prod_{i=1}^c a_{\sigma^{(i)}} \cdot p^{\sigma}_{x_{L,U}\mid \N_i} \\
 & = & \left ( \sum_{\sigma^{(1)}} a_{\sigma^{(1)}} \cdot p^{\sigma}_{x_{L_1,U_1}\mid \N_1}\right ) 
 \dots \left ( \sum_{\sigma^{(c)}} a_{\sigma^{(c)}} \cdot p^{\sigma}_{x_{L_c,U_c}\mid \N_c} \right ) 
\end{eqnarray}
where each $\sigma^{(i)}$ takes values over $\{0,1\}^{r_i}$ so that it accounts for a particular choice of the reticulation edges in $\N_i$.}
By grouping together the components $\N_i$ for which $L_i$ is either empty, contained in $A$ or contained in $B$, we can write 
\begin{eqnarray} \label{dcmp}
p_{x_{L,U}}=q_{x_U}\cdot q_{x_{A},x_U}\cdot q_{x_B,x_U}, 
\end{eqnarray}
where 
\begin{eqnarray}
\label{coef_q}
 q_{x_U} = & 
 \prod_{i:L_i=\emptyset} \; \sum_{\sigma^{(i)}} p^{\sigma}_{x_{U}\mid \N_i} \, ,
 \\ \nonumber
 q_{x_A,x_U} = & a_{\sigma^{(i)}} \cdot
 \prod_{i: L_i \subset A} \; \sum_{\sigma^{(i)}} a_{\sigma^{(i)}} \cdot p^{\sigma}_{x_{L,U}\mid \N_i} \, 
 \\\nonumber q_{x_B,x_U} = & 
 \prod_{i: L_i\subset B} \; \sum_{\sigma^{(i)}} a_{\sigma^{(i)}} \cdot p^{\sigma}_{x_{L,U}\mid \N_i}
 .
\end{eqnarray}
For each collection of states $x_{L,U}$ attached to the vertices in $L$ and $U$, take $p_{x_{L,U}}$ as the entries of a $\kappa^{|A|}\times \kappa^{|B|}$-matrix $F^{x_U}_{A|B}$ so that rows and columns are indexed by the possible states at the leaves in $A$ and $B$, respectively. By allowing the states in $A$ and $B$ 
to vary, the matrix $F^{x_U}_{A|B}$ can be written as 
 \begin{eqnarray*}
 F^{x_U}_{A|B}=q_{x_U} \cdot ( M_A^{x_U}\cdot M_B^{x_U})
\end{eqnarray*}
where $q_{x_U}\in \CC$, $M^{x_U}_A = (q_{x_A,x_U})_{x_A}$ is a $(\kappa^{|A|}\times 1)$-matrix and $M^{x_U}_B=(q_{x_B,x_U})^t_{x_B}$ is a $(1\times \kappa^{|B|})$-matrix. Therefore, $F^{x_U}_{A|B}$ has rank at most 1.
By taking the sum over all possible states at the vertices in $U$, we have 
\begin{eqnarray*}
 \flatt_{A|B}(P)=\sum_{x_U\in \Sigma^s} F^{x_U}_{A|B}
\end{eqnarray*}
and so, 
\[\rank \flatt_{A|B}(P)\leq \sum_{x_U\in [\kappa]^s} \rank F^{x_U} _{A|B}\leq \kappa^{s}. \]
As $s=\mic{\N}{A|B}$, the statement in (a) follows. 

To prove the statement in (b), consider the tensors 
\begin{eqnarray*}
Q_A \in (\otimes_A W) \otimes (\otimes_U W) \quad \mbox{ and } \quad Q_B \in (\otimes_B W) \otimes (\otimes_U W) 
\end{eqnarray*}
with coefficients $q_{x_U}\cdot q_{x_A,x_U}$ and $q_{x_B,x_U}$ defined in \eqref{coef_q} above. 
Note that the equalities \eqref{sum_par} and \eqref{dcmp} above imply that 
\[p_{x_A,x_B}=p_{x_L}=\sum_{x_U\in [\kappa]^s} p_{x_{L,U}} = \sum_{x_U\in [\kappa]^s} (q_{x_U} \cdot q_{x_A,x_U}) \cdot q_{x_B,x_U},\]
that is, 
\begin{eqnarray}\label{flat_factors}
\flatt_{A|B}(P)=\flatt_{A|U}(Q_A)\cdot \flatt_{U|B}(Q_B).
\end{eqnarray}
Assume now that $P=\varphi_{\N}^G(\theta)\in \Im \varphi^G_{\N}$,  where $\theta\in \Theta^G_{\N}$. 
{Note that the change of parameters described at the beginning of the section preserves the $G$-equivariance, that is, $P=\psi_{\N}((A^e)_e)$, where all matrices $A^e$ are $G$-equivariant. }
Since the coefficients of both tensors $Q_A$ and $Q_B$ are defined by expressions on the $G$-equivariant parameters $\theta$, both $Q_A$ and $Q_B$ are $G$-invariant.
Consider the Maschke decompositions of $\otimes_A W$, $\otimes_BW$ and $\otimes_U W=\otimes_{j=1}^s W_{u_j}$ into the corresponding isotypic components. 
As described in Subsection \ref{subsec:equivar}, any $G$-invariant tensor can be regarded as a $G$-equivariant map, 
so the above factorization \eqref{flat_factors} tells us that the $G$-equivariant map $f_P: \otimes_AW \rightarrow \otimes_BW$ corresponding to $P$ factors as $f_P=f_B \circ f_A$, where $f_A:\otimes_AW \rightarrow \otimes_U W$ and $f_B:\otimes_U W \rightarrow \otimes_B W$ are $G$-equivariant maps. 
In particular, the factorization \eqref{flat_factors} is consistent with the block-diagonal structure of the thin flattenings: 
\begin{eqnarray*}
 \Tf_{A|B}(P)=\Tf_{A|U}(Q_A)\cdot \Tf_{U|B}(Q_B).
\end{eqnarray*}
From this, we have that $\rk \Tf_{A|B}(P) \leq \mathbf{m}(s)=\mathbf{m}(\mic{\N}{A|B})$. 
\end{proof}

\begin{rmk}\label{rmk:aviodthin}
{As $V_\N^G$ is the Zariski closure of $\Im\varphi_\N^G$, the rank inequalities proven in Theorem~\ref{thm_flat} hold also for all points in these varieties. }

Although computing the thin flattening can be cumbersome, the results of \cite{CF25} provide a way to avoid this. Indeed, the authors prove that, for distributions on a Zariski open subset of the ambient space, 
the block-rank of the thin flattening of a $G$-equivariant model is bounded above by $\mathbf{m}(s)$ if and only if the distribution belongs to $\LL^G_n$ and the rank of the usual flattening is bounded above by $\kappa^s$.
\end{rmk}

\begin{ex}\rm
\label{example_construc}
 To illustrate the construction in the proof of Theorem~\ref{thm_flat}, consider the 4-sunlet of Figure \ref{fig:4cycle}, with the bipartition $A|B=12|34$. Take a set $\mathbf{e}$ of edges as described there, so that the leaves of the connected components of $\N\setminus \mathbf{e}$ lie entirely within either $A$ or $B$. For example, we may take $\mathbf{e}$ as the horizontal edges. Now, choose the vertices $U=\{u_1,u_2\}$, where $u_1$ lies on $e_1$ and $u_2$ is the parent node of the reticulation edge $e_2$ (see Figure \ref{fig:decompo}). 
 Let $\N_1$, $\N_2$ and $\N_3$ denote the connected components of $\N\setminus U$. 
 For each $\N_i$ and each displayed tree $\T_{\sigma}$, $\sigma=0,1$, take $\T_{\sigma}^i=\T_{\sigma} \cap \N_i$. 
 In this case, 
 $\T^{i}_0=\T^i_1$ for $i=2,3$ and we denote the corresponding tensors by 
 {$p_{|\N_2},p_{|\N_3}$} respectively. On the other hand, $R_1$ consists of a single vertex, namely the parent node of leaf 1. For this network, we then have 
\begin{eqnarray*}
 {p_{x_{L,U}} = a_{0} \, p^{0}_{x_{L,U}} + a_{1} \, p^{1}_{x_{L,U}}= 
 \left ( \delta \, p^{0}_{x_{L,U}\mid \N_1} + (1-\delta) \, p^{1}_{x_{L,U}\mid \N_1} \right ) \cdot p_{x_{L,U}\mid \N_2}\cdot p_{x_{L,U}\mid \N_3}.}
\end{eqnarray*}
This equality is precisely (\ref{aux_decomp}) for this example.

\begin{figure}
 \centering
 \includegraphics[scale=0.25]{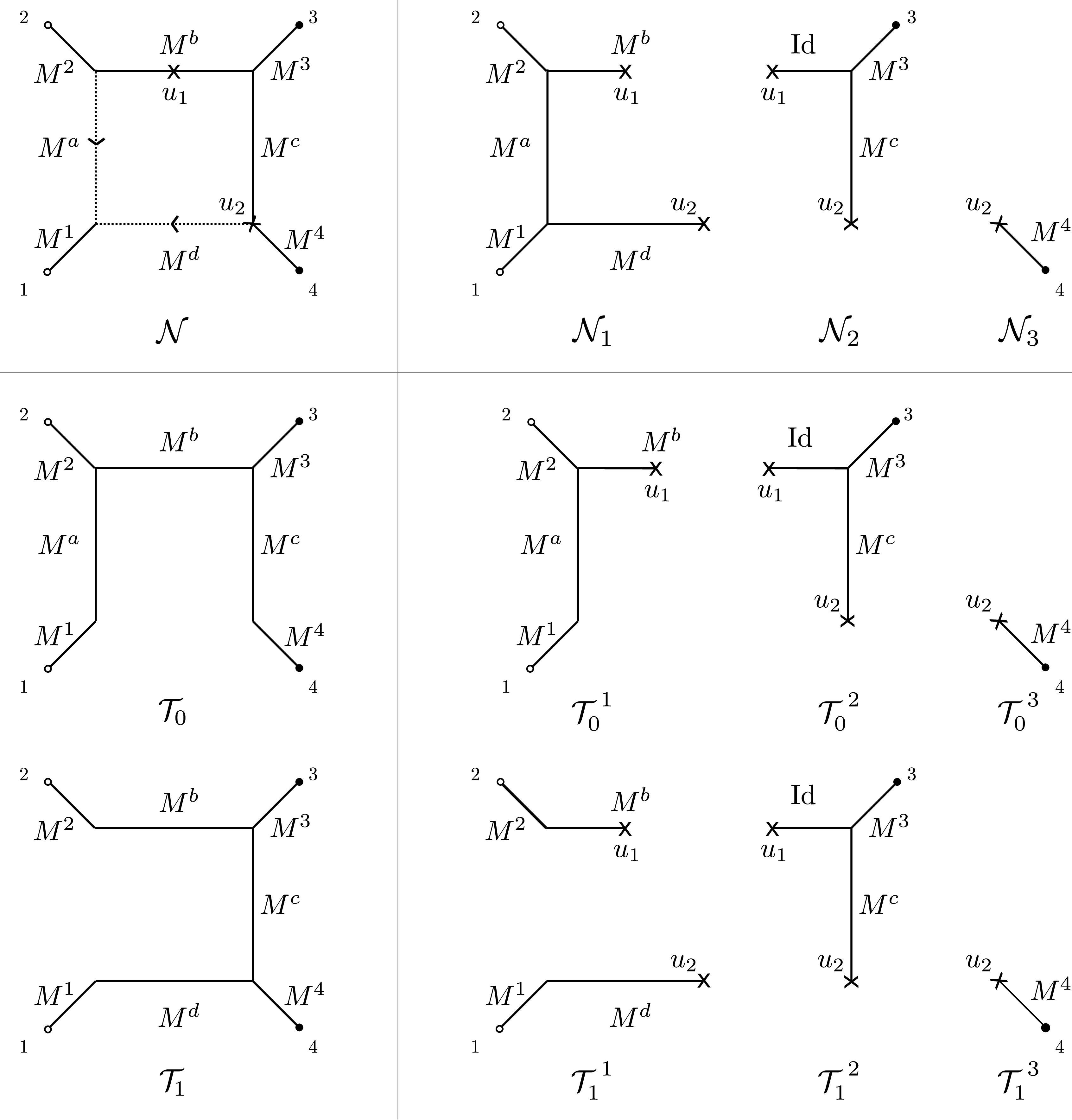} 
 \caption{ For the 4-sunlet $\N$ of Figure \ref{fig:4cycle}, consider the bipartition $A|B=12|34$ and vertices $U=\{u_1,u_2\}$ as shown above. On the left, we represent the displayed trees $\T_{\sigma}$, $\sigma=0,1$. On the top, we represent the connected components of $\N\setminus U$: $\N_1$, $\N_2$ and $\N_3$, which induce a partition of each displayed tree $\T_{\sigma}$: $\T_{\sigma}=\T_{\sigma}^1 \cup \T_{\sigma}^2 \cup \T_{\sigma}^3$.
 \label{fig:decompo} }
\end{figure} 
\end{ex}

{For any tree $\T$, the value of $\mic{\T}{A|B}$ introduced above coincides with the parsimony score $\ell_{\T}(A|B)$ introduced in Section~\ref{sec:preliminaries}. This is not the case for networks in general, so we need to introduce the following definition.}

\begin{defi}
Given a bipartition $A|B$ of the set of leaves of a network $\N$, the \emph{upper parsimony score} of $A|B$ relative to $\N$ is 
\[\ell_{\N}(A|B)=\max\{l_{\T}(A|B)\mid \, \mathcal T \textrm{ is displayed in } \N\}, \]
where $\ell_{\T}(A|B)$ is the parsimony score of $A|B$ on $\mathcal T$ as defined in Definition \ref{def:parsimony}. 
\end{defi}

Note that if $A|B$ is a split edge of $\N$, then $\ell_{\N}(A|B)=\mic{\N}{A|B}=1.$
 
\begin{prop}\label{prop:ranklbound}
Let $\N$ be a phylogenetic network and consider a $\kappa$-state $G$-equivariant model.  Let $A|B$ be a bipartition of $L(\N)$ and let $P$ be a generic point in $\V^G_{\N}$.
\begin{itemize}
 \item[(a)] Then 
\[\rank \flatt_{A|B}(P) \geq \kappa^{\ell_{\N}(A|B)}.\]

\item[(b)] 
The block-rank of the thin flattening $ \Tf_{A|B}(P)$ is bounded below, componentwise, by $\mathbf{m}(\ell_{\N}(A|B))$.
\end{itemize}
\end{prop}
\begin{proof}
If $\T$ is a tree displayed by $\N$ that achieves the largest parsimony score $\ell_\N(A|B) = \ell_{\T}(A|B)$, then \cite[Proposition 3.1]{CF11} gives 
\[\rk \Tf_{A|B}(Q) = \mathbf{m}(\ell_{\N}(A|B))\]
for a generic distribution $Q\in \V_{\T}^G$. This can be translated into the rank of the usual flattening to obtain $\rank \flatt_{A|B}(Q)= \kappa^{\ell_{\N}(A|B)}$, using either Remark \ref{rmk:aviodthin} (cf. \cite[Section 5]{CF25}) or \cite{Snyman} directly (the generic conditions specified in \cite{Snyman} also hold for generic distributions evolving under equivariant models).

Generic distributions $Q\in \V_{\T}^G$ lie also in $\V_\N^G$ and, as the rank is lower semicontinuous, for generic distributions $P\in\V_\N^G$ we have 
\begin{eqnarray*}
\rk \Tf_{A|B}(P)\geq \rk \Tf_{A|B}(Q), \qquad \rank \flatt_{A|B}(P)\geq \rank \flatt_{A|B}(Q) 
\end{eqnarray*}
as we wanted to prove. 
 \end{proof}

In general, we always have that $\mic{\N}{A|B} \geq \ell_{\N}(A|B)$,
since  if $\mathbf{e}$ separates $A$ and $B$ in $\mathcal{N}$, the set of edges $\mathbf{e} \cap E(\T)$
 will also separate $A$ and $B$ in any displayed tree $\T$ of $\mathcal N$, hence the cardinality of $\mathbf{e}$ gives an upper bound on $\ell_{\T}(A|B)$. 
However, it is not the case that $\mic{\N}{A|B} = \ell_{\N}(A|B)$ for all networks, as shown in the next example.

\begin{figure}
 \centering
 \includegraphics[scale=0.6]{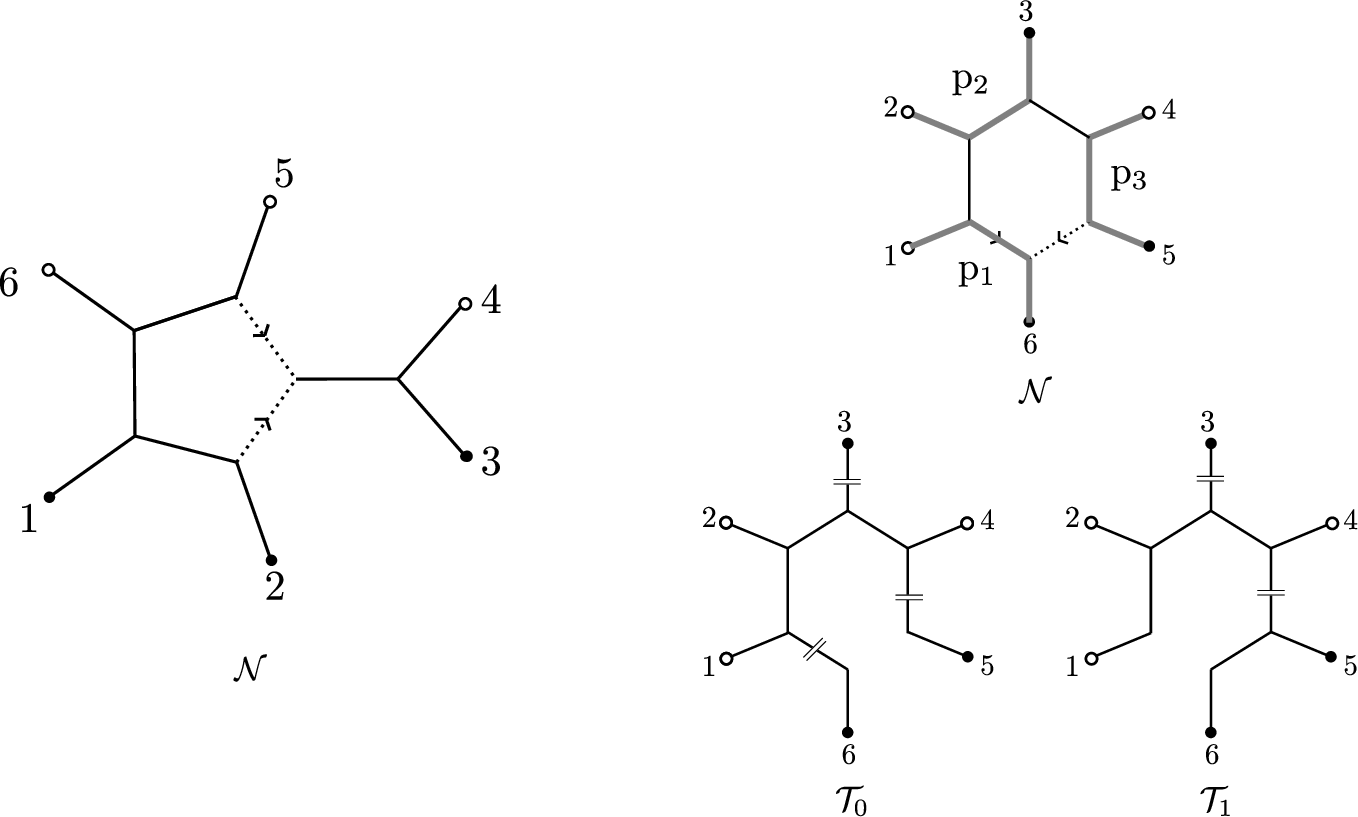}
 \caption{On the left, a network $\mathcal{N}$ with $\mic{\N}{123|456} = 3$ and $\ell_{\N}(123|456) = 2$ (Example \ref{ex:rank_bounds}). On the right, a 6-sunlet and its displayed trees to illustrate the proof of Proposition \ref{equal_parsimony_sunlet}.}
 \label{fig:diffparsimony}
\end{figure}

\begin{ex}\label{ex:rank_bounds}\rm
 Consider the network $\N$ on the left of Figure \ref{fig:diffparsimony}, and the bipartition
 $A|B = 123|456$. With this network we have
 \[\mic{\N}{123|456} = 3 \quad \mbox{ and } \quad \ell_{\N}(123|456) = 2. \]
 So Theorem~\ref{thm_flat} and Proposition \ref{prop:ranklbound} give bounds
 of
 \[
\kappa^3 \geq \rank \flatt_{123|456} (P) \geq \kappa^2
 \]
 for a generic point $P$ in $\V_{\N}$. For $\kappa = 4$, 
 simulations give that the generic rank is $2 \kappa^2 = 32$ under the
 general Markov model.
\end{ex}

On the other hand, for sunlet networks, we have an equality between these two
quantities, a fact that will be important in our identifiability
proofs.

\begin{prop} \label{equal_parsimony_sunlet}
Let $A|B$ be a bipartition of $[k]$. For any $k$-sunlet $\SS_k$, we have 
$\mic{\SS_k}{A|B} = \ell_{\SS_k}(A|B)$.
\end{prop}

\begin{proof}
It is enough to show that $\varepsilon_{\N}(A|B)\leq \ell_{\N}(A|B)$ as the other inequality is always true. 
For any network $\N$, we have that $\ell_{\N}(A|B) \leq \mic{\N}{A|B}$. 
 If we take any displayed tree $\T_{\sigma}$ of $\N$, the set of edges $\mathbf{e} \cap \T_{\sigma}$
 will also separate $A$ and $B$ in $\T_{\sigma}$
 and, hence, $n$ gives an upper bound on $\ell_{\T_{\sigma}}(A|B)$ for any displayed tree in $\N$. 
 
On the other hand, suppose that $\N$ is a sunlet network. By Menger's theorem \cite[Theorem 3.3.1]{diestel2017graph}, $\varepsilon_{\N}(A|B)$ is equal to the largest size of a set of edge-disjoint paths connecting $A$ and $B$. 
We claim that, since $\N$ is a sunlet network, these edge-disjoint paths
can be chosen so that none uses both reticulation edges of the sunlet. 

We now prove the claim. 
Let $\p_1, \ldots, \p_m$ be a set of edge-disjoint undirected paths in $\N$ that connect
elements in $A$ to elements in $B$. If no path contains both reticulation edges, we are done. So suppose that there is one path, say $\p_1$, that connects $a \in A$ to $b \in B$ and contains both reticulation edges. The leaf $c$ that
lies below the reticulation is not part of any other path and belongs to $A$ or $B$. 
So, we could replace one of the ends of the path $\p_1$ with $c$ to obtain a new path $\p'_1$ still connecting $A$ and $B$ and satisfying the desired property. 
This proves the claim. 

Now, we can take the displayed tree $\T$ of $\N$ that involves the edges that appear in our collection of edge-disjoint paths. In this tree, the minimal cut set has size $m$, and this value is the parsimony score in that tree. Therefore, $\varepsilon_{\N}(A|B)\leq \ell_{\N}(A|B)$. 
\end{proof}

\subsection{Sufficient conditions for identifiability of level-1 networks}

Now that we have given some rank conditions for flattenings, we can proceed to state a theorem with sufficient conditions for (weak) identifiability of level-1 networks. Note that the theorem reduces the task of establishing (weak) identifiability for 
$G$-equivariant models to verifying only a finite number of conditions. We will use this theorem for our identifiability results in Sections \ref{sec:smallcycles} and \ref{sec:summary}. 

The combinatorial approach given is based upon previous work on phylogenetic networks, see \cite{banos2019identifying,allman2024identifiability, rhodes2025identifying,Englander2025}. To uniquely identify a binary level-1 phylogenetic network, i.e. distinguish it from every other network in a given class, it is sufficient to identify:
\begin{itemize}
 \item[(1)] the \emph{split edges}: after this, we can recover the tree of blobs \cite{gusfield07,allman2025} and the problem is reduced to identifying the cycle that induced each blob (see Proposition \ref{prop: restriction distinguishable});
 \item[(2)] the \emph{reticulation node} on each cycle;
 \item[(3)] the \emph{circular order} (see Definition \ref{def:cicular_order}) of taxa around cycles.
\end{itemize}
On a binary level-1 phylogenetic network, a blob with more than three nodes corresponds automatically to a cycle. However, a blob with three nodes incident edges  can be either a 3-cycle or a single tree vertex. Thus, the above would allow us to distinguish networks {\emph{up to 3-blobs}.} 
To have a complete identification of networks with triangles we would need to be able to 
\begin{itemize}
 \item[(4)] distinguish between \emph{tripods} and \emph{3-cycles}. 
\end{itemize}

The results from the previous section allow us to identify split edges.

\begin{prop}[Identifying split edges] \label{prop:splitedges} 
Let $\N_1, \N_2$ be two level-1 phylogenetic semi-directed networks with the same set of leaves $L$. 
If there exists a bipartition $A|B$ of $L$ such that
\begin{eqnarray*}
 \mic{\N_1}{A|B}=1 \quad \mbox{and} \quad \mic{\N_2}{A|B}\geq 2, 
\end{eqnarray*}
then the network models $\mathcal M^G _{\N_1}$ and $\mathcal M^G_{\N_2}$ are weakly algebraically distinguishable under any $G$-equivariant model. 
\end{prop}

\begin{proof} 
First note that if $\mic{\N_2}{A|B}\geq 2$ then $\ell_{\N_2}(A|B)\geq 2$. Indeed, assume that for a displayed tree $\T_{\sigma}$ of $\N_2$, we have $\ell_{\T_{\sigma}}(A|B)=1$. Let $e_{\sigma}\in E(\T_{\sigma})$ be an edge whose removal induces the bipartition $A|B$. We can assume that this edge is not a reticulation edge in $\N_2$, since otherwise we could replace it by the edge just below the reticulation node, which would also induce the bipartition $A|B$. If the edge $e_{\sigma}$ lies in a cycle in $\N_2$, then switching the reticulation edge of this cycle yields another displayed tree in which that edge is not a split edge.  We conclude that if 
for all trees $\T_\sigma$ displayed by $\N_2$ we have $\ell_{\T_{\sigma}}(A|B)=1$, then the edge $e_\sigma$ is a split edge of $\N_2$, and the same for all trees.
We have identified a split edge of the network whose removal induces $A|B$, so $\mic{\N_2}{A|B}=1$, contradicting the assumption. 
%

%
%

By applying Theorem~\ref{thm_flat}(a), we have that $\rank \flatt_{A|B}(P)\leq \kappa$ for any $P\in \V_{\N_1}$, and by Proposition \ref{prop:ranklbound}(a), we have that $\rank \flatt_{A|B}(P)\geq \kappa^2$ if $P\in \V_{\N_2}$ is generic. Thus, the $(\kappa+1)$-minors of $\flatt_{A|B}(P)$ vanish on $V_{\N_1}$ while they do not on $V_{\N_2}$. Thus, the models for $\N_1$ and $\N_2$ are weakly algebraically distinguishable under the general Markov model. Under a $G$-equivariant model, the same argument applies by using Theorem~\ref{thm_flat}(b) and Proposition \ref{prop:ranklbound}(b).
\end{proof}

We now give sufficient conditions for identifying reticulation nodes.

\begin{lemma}[Identifying reticulation nodes]\label{lem:reticulate} 
For any equivariant model on $\kappa$ states, if $k\geq 5$, then the network models of any two $k$-sunlets with distinct reticulation nodes are algebraically distinguishable. 
The same conclusion holds for $4$-sunlets, provided that $\kappa \geq 3.$
\end{lemma}

\begin{proof}
Let $\N,\N'$ be two $k$-sunlets. 

We prove that $\V_{\N'}^G$ is not included in $\V_{\N}^G$.
Assume that leaf $1$ lies below the reticulation node for $\N$ but not for $\N'$.
Consider the marginalization map $\mu_1$ that maps each distribution to its marginalization over the variable at leaf $1$, as introduced in Subsection~\ref{sec:margin}. Then $\overline{\mu_1(\V_\N^G)}=\V_{\T}^G$ for a caterpillar tree $\T$, while $\overline{\mu_1(\V_{\N'}^G)}=\V_{\N''}$ for a network $\N''$. 

If $k\geq 5$, there is a tree $\T'\neq \T$ displayed in $\N''$. We consider a split edge $A|B$ of $\T$ that is not a split edge in $\T'$. By Proposition \ref{prop:ranklbound}, $\overline{\mu_1(\V_{\N'}^G)}$ cannot be contained in $\V_{\T}^G$ and, in particular, $\V_{\N'}^G$ cannot be contained in $\V_{\N}^G$.
 
If $k=4$ and $\kappa \geq 3$, then $\T$ is a tripod and $\N''$ is a 3-sunlet. By Proposition \ref{prop:dim3sunlet}, $\V_{\N''}^G$ cannot be a subvariety of $\V_{\T}^G$ and $\V_{\N'}^G$ cannot be included in $\V_{\N}^G$.

By symmetry we will have that $\V_{\N}^G\not\subseteq \V_{\N'}^G $. Therefore, $\V_{\N}^G$ and $ \V_{\N'}^G $ have proper intersection and they are algebraically distinguishable.
\end{proof}

\begin{rmk}\label{rmk:flat}
\rm If $k\geq 5$, the proof above only uses invariants from rank conditions on flattenings because it relies on Proposition \ref{prop:ranklbound}. For $k=4$ it also relies on Proposition \ref{prop:dim3sunlet} which was stated for $\kappa\geq 3$ (see Lemma \ref{lem_dimtrees}).
The case $\kappa=2$, meaning the \CFN and \GM{2} models, will be discussed in Section~\ref{sec:smallcycles}.
\end{rmk}

\begin{defi}\label{def:class}
Given $n,k\geq 3$, we will denote by $\cC_{n,k}$ the collection of all binary level-1 networks with $n$ leaves and girth $\geq k$. 
Note that since there are no cycles of length 1 or 2, we have that $\cC_{n,1}=\cC_{n,2}=\cC_{n,3}$. Also, if $k>n$, then $\cC_{n,k}=\cC_{n,\infty}$ which is the class of network models of trees with $n$ leaves, and if $k=n$, $\cC_{n,n}$ also includes the $n$-sunlets.
Moreover, we have
\begin{eqnarray}\label{chain}
 \cC_{n,\infty} \subsetneq \cC_{n,n} \subsetneq \ldots \subsetneq \cC_{n,4} \subsetneq \cC_{n,3}.
\end{eqnarray}
Given a permutation group $G\leq\mathfrak{S}_{\kappa}$, we will denote by $C^G_{n,k}$ the class of all network models with $\N\in \cC_{n,k}$ under the $G$-equivariant substitution model. Note that this includes all models of binary trees on $n$ leaves. 
Note also that we have an analogous chain to (\ref{chain}) for the classes $C^G_{n,k}$.
\end{defi}

The following theorem now distills verifying identifiability for a specific $G$-equivariant model into checking a small number of conditions that, for small enough $G$-equivariant models, can be confirmed computationally. To prove this theorem it will be helpful to refer to the circular order of leaf labels around a sunlet. 

\begin{defi} \label{def:cicular_order}
A \emph{circular order} for a finite set $\mathcal X=\{x_1, \ldots, x_n \}$ is an ordering $(x_1, \ldots, x_n)$ of its elements, considered up to cyclic permutation and reversal. In other words, two orderings represent the same circular order if one can be obtained from the other by rotating the sequence or by reversing it. For example, $(x_1, \ldots, x_n)$ and $(x_n, \ldots, x_1)$ define the same circular order, as do $(x_1, \ldots, x_n)$ and $(x_2, \ldots, x_n, x_1)$. The \emph{circular order of a sunlet network} $\mathcal N$ on leaf set $\mathcal X$ is obtained by starting at a leaf and recording leaves in either a clockwise or counterclockwise direction from the starting leaf. 
\end{defi}

\begin{thm}
\label{thm:k-to-infinity}
Fix a $G$-equivariant model of evolution on {$\kappa \geq 3$ states}, and consider the class $\cC_{n,k}$ of level-1 networks introduced in Definition \ref{def:class}.

Assume that
\begin{itemize}
 \item[(H1)] if $k \geq 4$, then any two $k$-sunlets with the same reticulation leaf are distinguishable, 
 \item[(H2)] if $k=3$, any two different 3-sunlets are distinguishable and any two 4-sunlets with the same reticulation leaf are distinguishable. 
\end{itemize} 
Then the network parameter is weakly generically identifiable within $C^G_{n,k}$.
\end{thm}

\begin{rmk} Note that networks in $\cC_{n,k}$ can have cycles of size $l$ larger than $k$ but our hypothesis (H1) in the theorem above only considers $k$-sunlets. The proof of the theorem will show that to have distinguishability of $l$-sunlets for $l\geq k$ it is enough to be able to distinguish $k$-sunlets.
\end{rmk}

\begin{proof}
Assume $\mathcal N$, $\mathcal N' \in \cC_{n,k}$ are distinct networks. If $\mathcal N$ or $\mathcal N'$ contains a split edge that is not a split edge in the other network, then $\mathcal N$ and $\mathcal N'$ are weakly distinguishable due to Proposition \ref{prop:splitedges}. Thus, we can assume that the two trees of blobs $\TB{\mathcal N}$ and $\TB{\mathcal N'}$ are the same. In particular, we can assume that there exists a set of leaf labels $A \subset [n]$ that corresponds to a blob such that $\mathcal N_{|A}$ and $\mathcal N'|_{A}$ are unique induced sunlets on $|A|= m$ leaves with $m \geq k$. 

In the case where $\mathcal N_{|A}$ and $\mathcal N'|_{A}$ have distinct reticulation nodes, the two networks are distinguishable: if $m\geq 4$, 
this follows from Lemma \ref{lem:reticulate}; 
if $m=3$, this is a direct consequence of the hypothesis (H2). Therefore, $\mathcal N$ and $\mathcal N'$ are distinguishable. 

In the case where $\mathcal N_{|A}$ and $\mathcal N'|_{A}$ have the same reticulation nodes and $k \geq 4$, then let $i_1, \ldots, i_m$ and $j_1, \ldots, j_m$ be the leaves in $A$ appearing in the circular order around $\mathcal N_{|A}$ and $\mathcal N'|_{A}$ respectively such that $i_1=j_1$ is the reticulation leaf, $i_2 < i_m$, and $j_2 < j_m$. Let $p$ be the first index such that $i_p \neq j_p$ (such a $p$ exists since the two restrictions are unique) and let $q$ be such that $i_q = j_p$. Let $B \subseteq A$ be a set of size $k$ that contains $i_1, i_p, i_q$ and $k-3$ other leaves constructed the following way: choose $i_1, i_{2}, \ldots, i_{1+r}$ where $r=\min(k-3, p-2)$, choose $i_q, i_{q+1}, \ldots, i_{q+s}$ where $s = \min(m-q, k-r-3)$, and choose $t= k-r-s-3$ elements from $\{i_{p+1}, \ldots, i_{q-1} \}$ including $j_m$ if available. We now argue that $\mathcal N_{|B}$ and $\mathcal N'|_{B}$ are distinct. 

In the case that $r \neq 0$, then the circular order of $\mathcal N_{|B}$ has the form $(i_1, \ldots, i_{1+r}, i_p, \ldots, i_q, \allowbreak \ldots)$ 
while the circular order of $\mathcal N'|_{B}$ has the form $(i_1, \ldots, i_{1+r}, j_p = i_q, \ldots, i_p, \ldots)$ 
and thus cannot be the same circular order, since $i_{1+r}$ and $i_p$ are adjacent in the former, but not the latter. In the case when $r=0$ and $s \neq 0$, the circular order of $\mathcal N_{|B}$ has the form $(i_1, i_p, \ldots, i_q, \ldots, i_{q+s})$ while the circular order of $\mathcal N'|_{B}$ has the form $(i_1, i_q, \ldots, i_p, \ldots)$, which means $i_1$ and $i_q$ are adjacent in the latter, but not the former, and thus cannot be the same circular order. In the case when $r=0$ and $s=0$, then the circular order of $\mathcal N_{|B}$ has the form $(i_1, i_p, \ldots, j_m, \ldots, i_q=i_m)$ while the circular order of $\mathcal N'|_{B}$ has the form $(i_1, i_q, \ldots, i_p, \ldots, j_m)$, which means the circular orders are not the same since $i_1$ and $i_p$ are adjacent in one but not the other. Since $\mathcal N_{|B}$ and $\mathcal N'|_{B}$ are distinct $k$-sunlets with the same reticulation, they are distinguishable by hypothesis (H1) and thus $\mathcal N$ and $\mathcal N'$ are distinguishable. 

Finally, in the case where $\mathcal N_{|A}$ and $\mathcal N'|_{A}$ have the same reticulation nodes and $k =3$, then we can follow the same procedure to choose a set of labels $B$ such that $|B|=4$. Applying hypothesis (H2) gives us that the two restricted networks are distinguishable and thus $\mathcal N$ and $\mathcal N'$ are distinguishable.
\end{proof}

For $\kappa=2$ the only equivariant models are \CFN and \GM{2}. In this case, we cannot distinguish 3-cycles from tripods, so networks can be identified up to 3-blobs. To state the following result with precision, we introduce the following definition: {considering a $G$-equivariant model of evolution on phylogenetic networks}, we say that the condition 
\begin{center}
    $(\mathrm{A}_k)$ holds {for $\M^G$} if \emph{any two $k$-sunlets with the same reticulation leaf are distinguishable}.
\end{center}

\begin{thm}\label{thm:kappa2}
 Consider a $G$-equivariant model of evolution on $2$ states (i.e. $G=\GM{2}$ or $G=\CFN$), and consider the class $C^G_{n,k}$ as above.

 \begin{itemize}
 \item[(a)] If $k\geq 5$, assume that $(\mathrm{A}_k)$  holds {for $\M^G$}. Then the network parameter is weakly generically identifiable within $C^G_{n,k}$. 
\item[(b)] If $k=4$, assume that $(\mathrm{A}_4)$ holds {for $\M^G$}, and that any two 4-sunlets with different reticulation leaves are distinguishable. Then, the network parameter is weakly generically identifiable within $C^G_{n,4}$. 
 \item[(c)] If $k=3$, assume  that all 4-sunlets are distinguishable. Then the network parameter is weakly generically identifiable within $C^G_{n,3}$ {up to 3-blobs}.  
\end{itemize} 

\end{thm}
\begin{proof}
(a) If $k\geq 5$, the proof is exactly the same as the proof of Theorem~\ref{thm:k-to-infinity}.

(b) Consider $k=4$. As $\kappa =2$, we cannot apply Lemma \ref{lem:reticulate} for $k=4$ as we have done in the proof of Theorem~\ref{thm:k-to-infinity}. 
However, the assumption 
that we have added in (b) guarantees that we can distinguish the reticulation node when $k=4$. The rest of the proof is as in Theorem~\ref{thm:k-to-infinity}.

(c) If $k=3$, we cannot claim that we can distinguish 3-cycles from tripods or other 3-cycles, but the assumption still guarantees that we can identify 4-sunlets. Then we can conclude by applying the rest of the proof of Theorem~\ref{thm:k-to-infinity}.
\end{proof}

\begin{rmk}\label{rmk:CFN4sunlet} The theorem above cannot actually be applied in the \CFN model case for $k=4$. Indeed, there are 4-sunlets with different reticulation vertices that give rise to the same algebraic variety \cite{grosslong}. 
\end{rmk}

\subsection{Identifiability of level-1 networks with cycles of length $\geq 6$}
In this subsection, we see that using Theorem~\ref{thm:k-to-infinity}, we can establish identifiability for level-1 networks with cycles of length at least six. Furthermore, for these networks, to establish this identifiability, we need only the rank conditions on flattenings from Theorem~\ref{thm_flat} and Proposition \ref{prop:ranklbound}.

\begin{thm} \label{thm:largecycles}
 Fix $k \geq 6$ and consider a $G$-equivariant model with $\kappa$ states on phylogenetic networks with $n$ leaves. Then the network parameter is weakly generically identifiable within $C^G_{n,k}$. Furthermore, every pair of network models in $C^G_{n,k}$ is {weakly} {algebraically} distinguishable {(by using rank conditions from flattenings).}
\end{thm}
\begin{proof} 
We only need to verify item (H1) from Theorem~\ref{thm:k-to-infinity} if $\kappa\geq 3$ (or the analogous condition called 
{($\mathrm{A}_k$)}
if $\kappa=2$). Since the networks considered in item (H1) have the same reticulation leaf, we can verify that any two networks in this set are distinguishable if any two networks in this set with distinct circular orders are distinguishable. 

To determine the circular order of taxa around a cycle, we need that if $A|B$ is a bipartition of the leaf set, then the rank of the flattening of points on the corresponding variety is (i) less than or equal to $\kappa^2$ if $A|B$ can be obtained by removing two edges, and (ii) greater than $\kappa^2$, otherwise. Condition (i) is immediate from Theorem~\ref{thm_flat}. Note that (ii) follows easily from Proposition \ref{equal_parsimony_sunlet}, as for sunlets, we know that $\mic{\N}{A|B}=\ell_{\N}(A|B)$. In particular, if $\mic{\N}{A|B}\geq 3$, then some displayed tree $\T$ of the network has $\ell_{\T}(A|B)\geq 3$. The required condition follows from Proposition \ref{prop:ranklbound}.

Finally, the result follows from the fact that 
a circular order is determined by all bipartitions $A|B$ obtained by removing 2 edges where both $|A|,|B| \geq 3$ (this is a consequence of the following lemma). 
\end{proof}

\begin{lemma}\label{lem:circular} Let $\mathcal N_1$ and $\mathcal N_2$ be $n$-sunlets with $n \geq 6$
and distinct circular orders.  
{Then  $\N_1$ has a bipartition $A|B$ such that $\mic{\N_1}{A|B}=2$ and  $\mic{\N_2}{A|B} \geq 3.$    }
In particular,  under any equivariant model, {the network models on} $\mathcal N_1$ and $\mathcal N_2$ are algebraically distinguishable (by using rank conditions from flattenings).
\end{lemma}
\begin{proof} If $\N_1$ and $\N_2$ have different reticulation nodes, the result follows from Lemma \ref{lem:reticulate} and Remark \ref{rmk:flat}. Now assume that $\N_1$ and $\N_2$ have the same reticulation node, adjacent to leaf 1.
Let $(1, i_2, \ldots, i_n)$ with $i_2 < i_n$ be the circular order on $[n]$ induced by $\mathcal N_1$, and let $(1, j_2, \ldots, j_n)$ with $j_2 < j_n$ be the circular order on $[n]$ induced by $\mathcal N_2$. To show that the circular orders are distinguishable by flattenings, it is enough to find a bipartition $A | B$ of $[n]$ with $|A|, |B| > 2$ that can be obtained by removing two edges in $\mathcal N_1$ but requires the removal of more than two edges in $\mathcal N_2$. 

Consider the two distinct circular orders. Let $k$ be the first index such that $i_k \neq j_k$. There are several cases to consider. If $4 \leq k \leq n-2$, then let $A = \{i_2, \ldots, i_k \}$ and $B = [n] \setminus A$. Then $A | B$ is a bipartition of $[n]$ with $|A|, |B| > 2$ that can be obtained by removing two edges in $\mathcal N_1$ but requires the removal of at least three edges in $\mathcal N_2$. If $k=n-1$, then let $A=\{1, 2, i_n\}$. If $k = 3$ and $\{i_3, i_4\} \neq \{j_3, j_4\}$, then let $A=\{i_2, i_3, i_4\}$. If $k=3$ and $\{i_3, i_4\} = \{j_3, j_4\}$, then let $A = \{1, i_2, i_3\}$. If $k=2$, first notice that both $i_2$ and $i_n$ cannot both be adjacent to 1 in $\mathcal N_2$, else $i_2 = j_2$, a contradiction. Thus, in the $k=2$ case, one of the sets $\{1, i_2, i_n\}$, $\{1, i_2, i_3\}$, or $\{1, i_{n-1}, i_n\}$ is not consecutive in the circular order $(1, j_2, \ldots, j_n)$; let $A$ be one such set.   In all cases described above, the bipartition $A|B$ can be obtained by removing two edges from $\mathcal N_1$, but requires the removal of at least three edges from $\mathcal N_2$. The result then follows from Theorem~\ref{thm_flat} and Proposition \ref{prop:ranklbound}.
\end{proof}

Finally, based on the results in this section, we can summarize sufficient conditions for distinguishing sunlets that hold for all equivariant models. In particular, Lemma \ref{lem:reticulate}, Remark \ref{rmk:flat}, and Lemma \ref{lem:circular} give the following result, which we state separately.

\begin{corollary}
 Let $\SS$ and $\SS'$ be two distinct $n$-sunlets evolving under an equivariant model. If any of the following holds
 \begin{itemize}
 \item[(a)] $n\geq 6$,
 \item[(b)] $n=5$ and $\SS$ and $\SS'$ have different reticulation leaves,
 \item[(c)] $n=4$, $\kappa\geq 3$, and $\SS$ and $\SS'$ have different reticulation leaves,
 \end{itemize}
 then the network models $\M^G_{\SS}$ and $\M_{\SS'}^G$ are algebraically distinguishable.
\end{corollary}

In Section~\ref{sec:small-networks}, we will improve on these conditions for the standard models (e.g. CFN and JC).

\section{Nesting} \label{sec:nesting}

In this section we consider binary level-1 phylogenetic networks. 
Given a permutation group $G\leq \mathfrak{S}_{\kappa}$, our aim is to characterize when the models of two networks with the same leaf set $L$ are algebraically nested. 
Specifically, given two networks $\mathcal{N}$ and $\mathcal{N}'$, we ask under what conditions
\[\V^G_{\N'} \subseteq \V^G_{\N}.\]
We first present general criteria for establishing non-nesting. We then examine how these criteria apply to the familiar equivariant models introduced earlier.

Our first step is to identify a necessary condition for nesting in terms of the tree of blobs $\TB{\N}$ of
the networks. Recall that a tree $\T'$ is a \emph{refinement} of $\T$ if every split of $\T$ is also present in $\T'$.
The following claim follows easily from Proposition \ref{prop:splitedges}.
\begin{prop} \label{prop:treeofblobsrefine}
Let $\N$ and $\N'$ be two networks with leaf set $L$. If $V^G_{\N'} \subseteq V^G_{\N}$ for some group $G$, then $\TB{\N'}$ is a refinement of $\TB{\N}$.
\end{prop}

We want to break the problem of determining nesting into smaller subnetworks.
A useful tool concerns the situation where two networks share a split.

\begin{lemma}\label{prop:breakupalongsplit}
 Let $\N$ and $\N'$ be two networks with the same leaf set $L$ and sharing a split $A|B$. Write $\N' = \N'_A \ast \N'_B$ and $\N = \N_A \ast \N_B$ according to this split (as in Remark~\ref{glue_split}). 
 For any $G$-equivariant model, we have that $V^G_{\N'} \subseteq V^G_{\N}$ if and only if $V^G_{\N'_A} \subseteq V^G_{\N_A}$ and $V^G_{\N'_B} \subseteq V^G_{\N_B}$. 
\end{lemma}

\begin{proof} Because of \eqref{ast_variety} in the proof of Theorem~\ref{thm:dimensionadd}, we have that if 
 $V^G_{\N'_A} \subseteq V^G_{\N_A}$ and $V^G_{\N'_B} \subseteq V^G_{\N_B}$
 then $V^G_{\N'} \subseteq V^G_{\N}$. 
 So we must handle the reverse case. 
 To prove the converse, assume that $V^G_{\N'} \subseteq V^G_{\N}$. 

 Consider a leaf $a\in A $. According to Subsection~\ref{sec:margin}, if $\mu$ is the marginalization over the variables attached to the leaves in $A\setminus \{a\}$ we obtain that $\overline{\mu(V^G_{\N})}=V^G_{\N_B}$ (because restricting $\N$ to $B \cup \{a\}$ gives a subnetwork isomorphic to $\N_B$). Similarly, we have $\overline{\mu(V^G_{\N'})}=V^G_{\N'_B}$. Thus, $V^G_{\N'}\subseteq V^G_{\N}$ implies that $V^G_{\N'_B}\subseteq V^G_{\N_B}$. Arguing analogously with a leaf $b\in B$, we obtain $V^G_{\N'_A}\subseteq V^G_{\N_A}$.
 \end{proof}

Keep the notation above, and assume that $\TB{\N'}$ is a refinement of $\TB{\N}$. Since we are considering binary level-1 networks, every blob is either a cycle or a single vertex.
Consider a blob $\B$ of $\N$, and by a slight abuse of language, denote also by $\B$ the minimal binary subnetwork of $\N$ containing that blob, that is, the edges and vertices involved in the blob, together with all the edges of $\N$ incident to them. Let $E=\{A_1|B_1,\ldots,A_k|B_k\}$ be the collection of these edges, written as the corresponding splits of $L$. 
Since $\TB{\N'}$ is a refinement of $\TB{\N}$, these splits also occur in $\TB{\N'}$. 
Denote by $\B'$ the binary subnetwork of $\N'$ delimited by and containing all these edges. 
The following example illustrates this construction.

\begin{figure} 
\centering 
\includegraphics[scale=0.7]{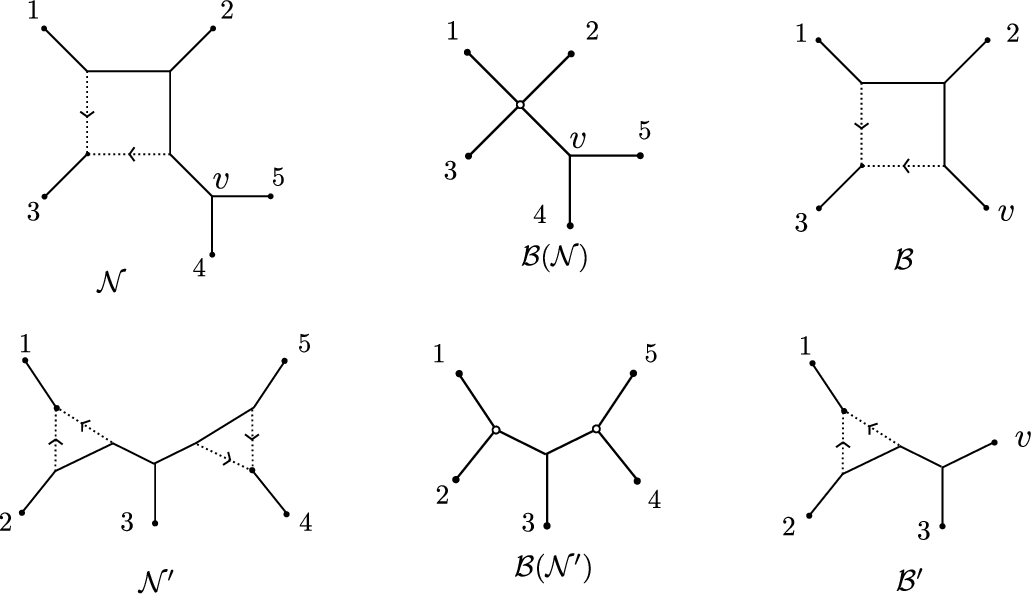} 
\caption{On the left, the networks $\N$ and $\N'$ of Example \ref{ex:blob_construc} are shown, together with their corresponding trees of blobs in the center. On the right, the subnetworks of $\N$ and $\N'$ associated with the 4-blob of $\N$ are shown, where leaf $v$ is the parent node of $\{4,5\}$ in the trees of blobs.} \label{fig:ex_blobs} 
\end{figure} 

\begin{ex} \label{ex:blob_construc}\rm
Consider the 5-leaf networks $\N$ and $\N'$ shown on the left of Figure \ref{fig:ex_blobs}: $\N$ has a single reticulation vertex, and the corresponding cycle has length 4; $\N'$ has two reticulation vertices and two 3-cycles. The trees of blobs of these two networks are shown in the center of the figure. Note that $\TB{\N'}$ is a refinement of $\TB{\N}$. Considering the only 4-blob of $\N$, there is  one nontrivial split edge associated to it, which is $123|45$. This split is also present in $\N'$. Then, the subnetworks $\B$ and $\B'$ constructed above are shown on the right. 
\end{ex}

\begin{prop}\label{prop:nestingreducetoblobs}
Let $\N$ and $\N'$ be two phylogenetic networks with the same leaf set $L$, and suppose that $\TB{\N'}$ is a refinement of $\TB{\N}$. Let $\mathcal{B}_1, \ldots, \mathcal{B}_m$ be the blobs of $\N$, and for each $i$, 
let $\mathcal{B}'_i$ be the associated subnetwork of $\N'$ 
according to the description above. 
For any $G$-equivariant model, we have that 
$V^G_{\N'} \subseteq V^G_{\N}$ if and only if
$V^G_{\cB_i'} \subseteq V^G_{\cB_i} $ for all $i=1,\ldots,m$.
\end{prop}

\begin{proof}
This follows immediately from Lemma \ref{prop:breakupalongsplit}.
Each split that defines the tree of blobs is used to split up the networks into 
smaller and smaller pieces, each of which is based around a blob of $\N$. 
 \end{proof}

According to Proposition \ref{prop:nestingreducetoblobs}, to understand when general binary level-1 networks nest, 
it suffices to understand the case where one
of the networks is a sunlet.   Proposition \ref{prop:1reticulationfornesting} 
shows that a network that nests inside a sunlet has at most $1$-reticulation.
Proposition \ref{prop:equaldimcases} shows that if there is exactly one reticulation,
the length of cycles are restricted.

\begin{prop}\label{prop:1reticulationfornesting}
Let $\N$ be a binary level-1 network with $n$ leaves, and let $\SS_n$ be an $n$-sunlet.
Assume that either 
\begin{itemize}
 \item[(a)] the substitution model is one of the standard equivariant models for $\kappa=4$, or 
 \item[(b)] the substitution model is \CFN or \GM{2}, and $\N$ has no $3$-cycles. 
\end{itemize} 
If $V^G_{\N} \subseteq V^G_{\SS_n}$, then $\N$ has at most one reticulation vertex.
\end{prop}
\begin{proof} 
 The proof is essentially the same in both cases. Under the assumptions on the model, if $\N$ had more than one reticulation, then in nearly all cases $\dim V^G_{\N} > \dim V^G_{\SS_n}$.
 The only exception is when $n = 6$ and $G = \CFN$, and $\N$ is a network with two $4$-cycles, in which case the dimensions of $V^G_{\N}$ and $V^G_{\SS_n}$ are both equal to $11$.
 Indeed, this follows directly from the dimension formulas in Theorem~\ref{conj:dimensions}, since adding each reticulation increases the dimension by at least one in all the cases under consideration. The inclusion $V^G_{\N} \subseteq V^G_{\SS_n}$ implies $\dim V^G_{\N} \leq \dim V^G_{\SS_n}$, which is a contradiction.  This rules out all cases the exceptional \CFN situation mentioned above.   However, in that case, the network with two $4$-cycles will have
 a split that does not appear in $\SS_6$ (which has no splits).  This gives determinants that vanish on $V^G_{\N}$ and not on $V^G_{\SS_n}$.   Since they have the same dimension, $V^G_{\N} \not\subseteq V^G_{\SS_n}$.  
 In conclusion, $\N$ can have at most one reticulation.
\end{proof}


\begin{prop}\label{prop:equaldimcases}
Let $\SS_n$ be an $n$-sunlet and $\N$ be a network with the same set $L$ of $n$ leaves. Assume that $\N$ has exactly one reticulation vertex, and that the corresponding cycle has length $l$. 
 \begin{itemize}
 \item[(a)] Suppose $G$ is one of the standard equivariant models for $\kappa=4$.
 If $V^G_{\N} \subseteq V^G_{\SS_n}$, then either $l=3$ or $l=n$. 
 \item[(b)] Suppose $G$ is \CFN or \GM{2}. 
 If $V^G_{\N} \subseteq V^G_{\SS_n}$, then $l$ must be equal to $3$, $4$, or $n$. 
 \end{itemize}
\end{prop}

\begin{proof}
Suppose that $l<n$. Since a sunlet has no nontrivial splits, there must be a nontrivial split that is present in $\N$ but not in $\SS_n$. This split imposes a nontrivial rank condition on the corresponding flattening for every element of $V^G_{\N}$. By Proposition \ref{prop:splitedges}, the rank of this flattening is generically higher on $V^G_{\SS_n}$. Hence, the inclusion
$V^G_{\N} \subseteq V^G_{\SS_n}$
must be strict. It follows that
$\dim V^G_{\N}<\dim V^G_{\SS_n}$.
We can now use the dimension formulas in Theorem~\ref{conj:dimensions}. The above strict inequality is possible only when $l=3$ if $\kappa=4$, giving (a), or when $l=3,4$ if $\kappa=2$, giving (b).
\end{proof}

After Proposition \ref{prop:equaldimcases}, we are left comparing situations where
$\dim V^G_{\N} < \dim V^G_{\SS_n}$. 
There are two types of situations to consider: either $\N$ has a reticulation or $\N$ is a tree. 
This is the main content of the following proposition, but first we need to introduce some notation that will be used in what follows: 

\begin{notation}\label{sunlet_notation}\rm 
Whenever we refer to a sunlet, the \emph{reticulation leaf} will mean the leaf adjacent to the reticulation node. Moreover, for each $n \geq 3$, we denote by $\SS^1_n$ the $n$-sunlet on leaf set $[n]$, where leaf $1$ is the reticulation leaf and the remaining leaves are labeled in circular order.
\end{notation}

\begin{prop}\label{prop:badtree5}
 Let $\T_4$ be the quartet tree with $13|24$ split, and let $\T_5$ be the quintet tree with two splits $23|145$ and $123|45$. 
 Suppose that the network models $\M_{\SS^1_4}$ and $\M_{\T_4}$ are (distinguishable / alg. distinguishable), and that $\M_{\SS^1_5}$ and $\M_{\T_5}$ are also (distinguishable / alg. distinguishable).
 Then, for $n \geq 4$, the network model $\M_{\SS^1_n}$ is (distinguishable / alg. distinguishable) from $\M_{\T}$ for every binary $n$-leaf tree $\T$, except for the trees displayed by $\SS^1_n$.
\end{prop}

\begin{proof}
 First suppose that $n=4$. There are only three quartet trees, two of which are displayed
 trees of $\SS_4$, so distinguishing $\SS_4$ from $13|24$ handles all four-leaf
 cases. 
 
 By Proposition \ref{prop: restriction distinguishable}, if $\SS_n$ and $\T$ are indistinguishable, then for every set $K \subseteq [n]$, $\SS_n|_K$ and $\T|_K$ are indistinguishable. Equivalently, if $\SS_n|_{K}$ and $\T|_K$ are distinguishable, then so are $\SS_n$ and $\T$.
 With this in mind, we can think about what this implies about trees that might be indistinguishable from an $n$-sunlet. If we restrict the $n$-sunlet to the set $\{2,3, \ldots, n\}$, then we get a caterpillar tree. Since any two trees are distinguishable, this means that we can assume that $\T|_{\{2,\ldots, n \}}$ is also the same caterpillar tree.

 Suppose that $n = 5$. This means that $\T|_{\{2,3,4,5 \}}$ must be the quartet $23|45$. Now we can consider where to add the leaf $1$. If we add it attached to either the pendant edge to $2$ or $5$, we get one of the displayed trees in $\SS_5$. If we add $1$ onto the pendant edge to $3$, then the resulting tree has the quartet $13|24$ which is not a displayed quartet in $\SS_5|_{\{2,3,4,5\}}$. Similarly, if we add $1$ onto the pendant edge to $4$, then the resulting tree has the quartet $14|35$, which is not a displayed quartet in $\SS_5|_{\{2,3,4,5\}}$. The only remaining place to add $1$ is the central edge, which yields the tree $\T_5$ in the statement of the proposition.

 Now suppose that $n > 5$. Restricted to the set of leaves $K = \{2, \ldots, n\}$, the tree $\T$ must be the caterpillar tree that comes from deleting $1$ in $\SS_n$. We analyze the possibilities for where $1$ could go. If it is added to the leaf $2$ or $n$, we get one of the displayed trees in $\SS_n$. If $1$ is added to any other leaf $l$, then the restriction to $K = \{1, 2, l, n\}$ is the quartet $1l|2n$ which is not a displayed quartet of $\SS_n$. If $1$ is added to an internal edge of the tree, then the restriction to the five leaves $\{1,2,3,n-1, n\}$ is not a displayed quintet of $\SS_n$. 
\end{proof}

For trees with $6$ or more leaves, the only way we can get nesting of a tree with a sunlet is when the tree is a displayed tree of the sunlet.

\begin{prop}\label{prop:6sunlettreenest}
 Let $n \geq 6$. Let $\SS_n$ 
 be an $n$-sunlet and $\T$ be a binary $n$-leaf tree. For any $G$-equivariant model, if $V^G_{\T} \subseteq 
 V^G_{\SS_n} $ then $\T$ is a displayed tree of $\SS_n$.
\end{prop}

\begin{proof}
 With the notation introduced above, we assume that the sunlet is $\SS^1_n$. 
 The restriction to the set of leaves
 $K = \{2,3, \ldots, n\}$ on $\SS_n$ yields a tree. Since any two binary trees are  algebraically distinguishable
 in any equivariant model, we can assume that $\T|_K =\SS_n|_K$.
 This common restriction is the caterpillar tree with cherries $2,3$ and $n-1, n$, and the other  leaves ordered sequentially.
 The tree $\T$ is obtained from this caterpillar by adding the leaf $1$ onto some edge in the tree.
 
 Note that if we can show that the proposition is true for $n = 6$ it will also be true for larger
 values of $n$. Indeed, if $\T$ is a tree of the indicated type 
 (caterpillar plus adding $1$) which is not one of the displayed trees of $\SS_n$,
 then there will be a subset $K$ of $[n]$ of size $6$ which also has this property.

 Considering the trees on $6$ leaves that are obtained from the caterpillar on $\{2,3,4,5,6\}$ by 
 adding the leaf $1$, there are only $3$ options up to symmetry that are not displayed trees of $\SS_6$.
 Specifically, they are the following trees given by their splits:
 \begin{itemize}
 \item $\T_1$: $23|1456, 123|456, 1234|56$
 \item $\T_2$: $13|2456, 123|456, 1234|56$
 \item $\T_3$: $23|1456, 14|2356, 1234|56$
 \end{itemize}
 Now consider the split $345|126$. On the sunlet $\SS_6$ we have 
 $\mic{\SS_6}{345|126} = 2$, whereas for each of those trees, we have
 $\ell_{\T_i}(345|126) = 3$. Hence, by Theorem~\ref{thm_flat}, for all $P \in V^G_{\SS_6}$ we have $\rank \flatt_{345|126}(P) \leq \kappa^2$. On the other hand, by Proposition \ref{prop:ranklbound}
 for generic $P \in V^G_{\T_i}$, $\rank \flatt_{345|126}(P) \geq \kappa^3$.
 Hence $V^G_{\T_i} \not\subseteq 
 V^G_{\SS_6} $.
\end{proof}

{
\begin{prop}\label{prop:Nhasdisplayedtree}
    Let $n \geq 6$ and $k \geq 4$.  Let $\N \in \cC_{n,k}$ be a network that is not
    equal to $\SS^1_n$ or either of its displayed trees.  Then $\N$  has a displayed
    tree that is not one of the displayed trees of $\SS^1_n$.
\end{prop}

\begin{proof}
    Let $\N \in \cC_{n,k}$ be a network that is not
    equal to $\SS^1_n$ or either of its displayed trees.  First of all, consider
    the case where $\N$ is also an $n$-sunlet. In the case where $\mathcal N$ and $\SS^1_n$ have the same reticulation leaf,  by Lemma \ref{lem:circular}
    it follows that there is a bipartition $A|B$ of $\SS^1_n$ such that $\mic{\N}{A|B}\geq 3$.
    This implies that one of the displayed trees of $\N$  is not a displayed
    tree of $\SS^1_n$, by Proposition \ref{equal_parsimony_sunlet}.   In the case where $\mathcal N$ and $\SS^1_n$ have different reticulation leaves, note that both displayed trees of $\SS^1_n$ contain the caterpillar tree obtained by restricting $\SS^1_n$ to $\{2, \ldots n\}$. However, when considering the two displayed trees of $\mathcal N$, since the reticulation leaf is in the set $\{2, \ldots n\}$, at most one of the displayed trees of $\mathcal N$ can display this same caterpillar tree. 

    On the other hand, suppose that $\N$ is not an $n$-sunlet.  We can assume that
    $\N$ is not a tree (otherwise it is definitely not one of the displayed trees).
    Since $\N$ is not a tree and not an $n$-sunlet it has a non-trivial split
    and it has a cycle of length $\geq 4$.  We can then restrict to a set of $5$ leaves $K$
    so that the 5-leaf network $\N|_K$ has a $4$-sunlet and a cherry (by taking two leaves
    on the side of the split that does not contain the cycle, and three leaves that touch the cycle).  The restriction ${\SS^1_n|}_{K}$ is either a tree or a  5-sunlet.  
    In either case, $\N|_K$ has two different displayed trees, both of which contain
    the same cherry.  But $\SS^1_n|_K$ does not have two displayed trees that have
    the same cherry.  Thus, one of the displayed trees of $\N|_K$ is not a displayed tree
    of $\SS^1_n|_K$.  But this implies that one of the displayed trees of $\N$ is not
    a displayed tree of $\SS^1_n$.
\end{proof}
}

Now we discuss distinguishability of a sunlet versus a general network that has exactly one reticulation vertex. 

\begin{prop}\label{prop:onlydisplayedtrees}
 Consider a $G$-equivariant model 
 such that 
 $\V^G_{\T}\subseteq \V^G_{\SS_n}$ only if $\T$ is a displayed tree of $\SS_n$. 
 Let $\mathcal{N}$ be any $n$-leaf level-1 network with one reticulation vertex, such that the
 only cycle of $\mathcal{N}$ has length $\geq 4$ and less than $n$. Then
 \[V_{\N}^G \not\subseteq V_{\SS_n}^G.\] 
\end{prop}

\begin{proof}
 If $\N$ has a cycle of length $l$ with $4 \leq l < n$, then at least one of the two  displayed trees of $\N$, say $\T$, is not a displayed tree of $\SS_n$. By the assumption, the network model of $\T$ under the substitution model is not contained in the network model of $\SS_n$. The same argument applies for the varieties: $\V^G_{\N} \not\subseteq \V^G_{\SS_n}$.
\end{proof}

So for models on level-1 networks that only nest a tree if it is a displayed tree, it suffices to consider the case of a level-1 network that has a single $3$-cycle. Furthermore, it suffices to handle the case where both networks have 4 leaves.

\begin{prop}\label{prop:distinguish_sunlets_trees}
 Consider a $G$-equivariant model such that 
 \begin{itemize}
 \item[(1)] the network model $\M^G_{\SS^1_n}$ is {(algebraically)} distinguishable from any tree model $\M^G_{\T}$, for trees with $n$ leaves that are not displayed trees of $\SS^1_n$; and
 \item[(2)] the network model $\M^G_{\SS^1_4}$  is {(algebraically)} distinguishable from any level-1 $4$-leaf network model with a unique reticulation vertex, forming a $3$-cycle. 
 \end{itemize}
 Then, the network model $\M^G_{\SS_n}$ of any $n$-sunlet is {(algebraically)} distinguishable from any level-1 network model with a unique reticulation vertex, forming a $3$-cycle. 
\end{prop}

\begin{proof}
 Let $\N$ be a level-1 network with one reticulation vertex, forming a 3-cycle. By permuting leaf labels if necessary, it is enough to prove that $\M_{\SS_n^1}^G$ and $\M_\N^G$ are distinguishable. {We know that $V_{\SS_n^1}^G \nsubseteq V_\N^G$ by Proposition \ref{prop:treeofblobsrefine} (and hence $\M_{\SS_n^1}^G \nsubseteq \M_\N^G$), so we want to exclude the case $V_\N^G \subseteq \V_{\SS_n^1}^G $ (which in turn excludes $\M_\N^G \subseteq \M_{\SS_n^1}^G $).} 
 There is exactly one displayed tree in $\N$.
 By (1), $\SS_n^1$ is algebraically distinguishable 
 from any tree $\T$ on $n$ leaves that is not one of the displayed trees of $\SS_n^1$,
 so we can assume that the single displayed tree of $\N$ is one of the displayed trees of $\SS_n^1$. 
 By symmetry, we can assume that it is the caterpillar tree $\mathcal{C}$ with cherries $1,2$ and $n-1, n$,
 and the network is obtained from $\mathcal{C}$ by adding a reticulation around one of the internal nodes. 
 If the reticulation is around either of the cherry nodes, we can restrict to the subset of leaves $\{1,2, n-1,n\}$; then $\SS^1_n$ restricts to a $4$-sunlet, while $\N$ restricts to a 4-leaf network with 
 exactly one $3$-cycle. If the reticulation is at the internal vertex leading to 
 some other leaf $j$, then the restriction to leaves $\{1,2,j,n\}$ yields a 4-sunlet from $\SS_n$,
 and a network with exactly one $3$-cycle. In either case, these 4-leaf networks are {(algebraically)} distinguishable by (2), so
 $\N$ and $\SS_n$ are {(algebraically)} distinguishable.
\end{proof}

\section{Identifiability of Networks with Small Cycles} \label{sec:smallcycles}
In this section, we study the nesting and distinguishability of phylogenetic network varieties and
models for specific substitution models. These are based on computations as well as theoretical 
results and, coupled with the combinatorial results in the previous section, allow us to strengthen our identifiability results to classes of networks with smaller cycles for many substitution models. {This section primarily concerns results for small networks.
The applications for general classes of networks with small cycles will 
appear in Section~\ref{sec:summary}.}

Throughout this section, we will often utilize the following results which show how a non-nesting or distinguishability result for one substitution model often implies non-nesting for other substitution models, because the parametrization of two models
can be the same when restricted to a subset of the coordinates. 

\subsection{Generalized group-based models} A substitution model is said to be \emph{group-based} if there is a finite abelian group $\mathcal{G}$ that can be identified with the set of states so that the transition probabilities according to the model can be written as 
\[
M^e_{g,h}=f_e(h-g), \qquad \text{for all } g,h\in \mathcal{G},
\]
for some function $f_e:\mathcal{G}\longrightarrow \mathbb{C}$. In other words, the substitution probability from state $g$ to state $h$ depends only on the group difference $h-g$. 
According to this, the states at the leaves of a network under a group-based model with $n$ leaves are labeled by $\mathcal{G}^n$.

For the group-based phylogenetic models on nucleotides, namely the \JC, \KP{2}, and \KP{3} models, it is convenient to work in \emph{Fourier coordinates}, obtained by applying the discrete Fourier transform to the underlying group $\mathcal{G}=\mathbb{Z}_2 \times \mathbb{Z}_2$; see, for instance, \cite{Sturmfels2005}. In this setting, the four nucleotides are identified with the elements of $\mathbb{Z}_2 \times \mathbb{Z}_2$ via the bijection
\[
\a \longleftrightarrow (0,0), \qquad
\c \longleftrightarrow (1,0), \qquad
\g \longleftrightarrow (0,1), \qquad
\t \longleftrightarrow (1,1).
\]
The Fourier basis of $W$ is $(1,1,1,1)$, $(1,1,-1,-1)$, $(1,-1,1,-1)$, $(1,-1,-1,1)$.
%
In this basis, the transition matrices of the group-based models become diagonal, and the polynomial parametrization becomes monomial \cite{Evans1993}. Consequently, the phylogenetic varieties of trees under these models are toric.

The CFN model is another important example of a group-based model, 
corresponding to $\mathcal{G}=\ZZ_2$. In this case, states at the leaves of an $n$-leaf network are labeled by $\ZZ_2^n$.

\begin{prop}\label{prop:projCFN}
 {Let $\N$ be a phylogenetic network with $n$ leaves. We assume that coordinates in $\CC^{4^n}$ are Fourier coordinates labeled by $(\ZZ_2 \times \ZZ_2)^n$:
 \begin{eqnarray*}
 \{q_{\binom{j_1}{i_1}\ldots \binom{j_n}{i_n}} : i_k,j_k\in \ZZ_2 \}
 \end{eqnarray*}
 and those in $\CC^{2^n}$ are labeled by $\ZZ_2^n$: 
 $\left \{q_{j_1\ldots j_n} : j_k\in \ZZ_2 \right \}$. 
 Consider the coordinate projection map $\pi: \mathbb{C}^{4^{n}} \rightarrow \mathbb{C}^{2^n}$ corresponding to the first copy of $\ZZ_2$, that is, if $p=(q_{\binom{j_1}{i_1},\dots,\binom{j_n}{i_n}})\in \CC^{4^n}$, then $\pi(p)\in \CC^{2^n}$ has coordinates 
 \[q_{j_1,\dots,j_n}=q_{\binom{j_1}{0},\dots,\binom{j_n}{0}}.\] 
 Then for $G = $ \JC, \KP{2}, or \KP{3}, we have
 \[
 \overline{\pi(V^G_\N)} = V^{\CFN}_\N,
 \]
 where the bar denotes the Zariski closure. 
 }
\end{prop}

\begin{proof}
The result follows by considering the structure of the parametrization in the Fourier coordinates for a tree under these models, see for instance \cite{Sturmfels2005}. 

If the result is true
for trees, it is also true for networks, since the network parametrization is just a linear combination of the parametrizations of the displayed trees and $\pi$ is just a projection (and so, it is linear). 
 \end{proof}

The \SSM model is not exactly a group-based model but can be viewed as a generalized group-based model  \cite{CS}. It admits a simultaneous linear change of coordinates on both the probability coordinates and the parameters which vastly simplifies the model. More specifically, we identify the states of the model with tuples $\binom{j}{i}$ where $j \in \mathbb{Z}_2$ and $i \in \{0,1\}$. 
Note that the distinction between the 
two sets of coordinates is that the second $i$ coordinates do not have the structure of a group.
The (generalized) Fourier transform of the probability coordinates $p_{\binom{j_1}{i_1} \ldots \binom{j_n}{i_n}}$ 
is
\[
q_{\binom{j_1}{i_1} \ldots \binom{j_n}{i_n}} = \sum_{k_1, \ldots, k_n \in \{0,1\}}(-1)^{k_1 j_1 + \ldots + k_n j_n} p_{\binom{k_1}{i_1} \ldots \binom{k_n}{i_n}}.
\]
The following transformation of the transition matrices $M^e$ and the root distribution $\pi$ is then used to reparametrize the model in the Fourier coordinates:
\begin{align*}
e_{\binom{j_1}{i_1} \binom{j_2}{i_2}} &= \frac{1}{2}\sum_{k_1, k_2 \in \{0, 1\}} (-1)^{k_1 j_1 + k_2 j_2}M_{\binom{k_1}{i_1} \binom{k_2}{i_2}}^e, \\
r_{\binom{j}{i}} &= \sum_{k \in \{0, 1\}} (-1)^{kj} \pi_{\binom{k}{i}}.
\end{align*}
Note that here we abuse notation and treat $e$ as both an edge in $\T$ and as representing the set of parameters $e_{i_1 i_2}^j$ which correspond to that edge. 

The \SSM model on a tree becomes vastly simpler after performing this linear change of coordinates, and the invariants for {binary} trees have been completely characterized \cite{CS, long2015tying}. In particular, the parametrization of the model in these coordinates is given by
\[
q_{\binom{j_1}{i_1} \ldots \binom{j_n}{i_n}} = \sum_{(i_v) \in \{0, 1\}^{\mathrm{Int}(\T)}} r_{i_{\rho}}^{j_{\rho}} \prod_{e \in E(\T)}e_{i_{p(e)}, i_{c(e)}}^{s(e)}
\]
where $\mathrm{Int}(\T)$ is the set of internal nodes of $\T$, $s(e)$ is the sum of the $j_l$ such that $l$ is a leaf below $c(e)$ in the tree, and $j_{\rho} = j_1 + \ldots + j_n$. Since this change of coordinates is linear on both the probability space and the parameter space of the model, it can also be applied to phylogenetic networks. 

In the following, we prove that both the \GM{2} model and \CFN can be obtained as a projection of the \SSM model and thus identifiability results for \GM{2} and \CFN imply identifiability results for the \SSM model. 
 
\begin{prop}\label{prop:projGM2}
With the notation just introduced, consider 
\begin{eqnarray*}
S = \left \{q_{\binom{0}{i_1}, \ldots, \binom{0}{i_n}} ~:~ i_k \in \ZZ_2 \right\}, \qquad
R = \left \{q_{\binom{j_1}{0}, \ldots, \binom{j_n}{0}} ~:~ j_k \in \ZZ_2 \right\}, 
\end{eqnarray*}
and let $\pi_S: \mathbb{C}^{4^n} \to \mathbb{C}^{2^n}$, $\pi_R: \mathbb{C}^{4^n} \to \mathbb{C}^{2^n}$ be the corresponding coordinate projections, respectively. 
Let $\N$ be any phylogenetic network. Then, 
\begin{itemize}
 \item[(a)] the natural identification $\alpha_S: \CC^{2^n} \rightarrow \CC^{2^n}$ given by $q_{\binom{0}{i_1} \ldots \binom{0}{i_n}} \mapsto p_{i_1 \ldots i_n}$ induces an isomorphism $\overline{\pi_S(V_\N^{\SSM})} \cong V_\N^{\GM{2}}$.
 \item[(b)] the natural identification $\alpha_R: \CC^{2^n} \rightarrow \CC^{2^n}$ given by $ q_{\binom{j_1}{0} \ldots \binom{j_n}{0}} \mapsto q_{j_1 \ldots j_n}$ induces an isomorphism $ \overline{\pi_R(V_\N^{\SSM})} \cong V_\N^{\CFN}$.
\end{itemize}
\end{prop}

\begin{proof}
Assume first that $\N$ is a tree $\T$. Observe that when $q_{\binom{j_1}{i_1} \ldots \binom{j_n}{i_n}} \in S$, meaning that $j_k = 0$ for all $k$, the parametrization in the strand symmetric model reduces to
\[
q_{\binom{0}{i_1} \ldots \binom{0}{i_n}} = \sum_{(i_v) \in \{0, 1\}^{\mathrm{Int}(\T)}} {\rho}_{i_r}^{0} \prod_{e \in E(\T)}e_{i_{p(e)}, i_{c(e)}}^{0}. 
\]
This is exactly the parametrization of the 2-state general Markov model after identifying $r^0_i = \pi_i$ for $i \in \{0, 1\}$ and $e^0_{ij} = M^e_{ij}$ for $i, j \in \{0, 1\}$. Since these models have the exact same parametrization after identifying their parameters as described, the map $\alpha_S: q_{\binom{0}{i_1} \ldots \binom{0}{i_n}} \mapsto p_{i_1 \ldots i_n}$ is an isomorphism which maps $\pi_S(V_{\T}^{\SSM})$ to $V_{\T}^{\GM{2}}$ as claimed.

The same result holds for level-1 networks with the displayed trees model because the parametrization of the network is just a linear combination of the parametrizations of the displayed trees and the projections are linear as well. This proves (a).

The proof of (b) for $\pi_R$ is the same as in Proposition \ref{prop:projCFN}. 
\end{proof}

\begin{corollary}\label{cor:CFNtoBigger}
 Let $\N_1$ and $\N_2$ be distinct phylogenetic networks on $n$ leaves. 
 \begin{enumerate}
 \item[(a)] If $\M^{\CFN}_{\N_1}$ and $\M^{\CFN}_{\N_2}$ are (weakly) algebraically distinguishable, then so are $\M^{G}_{\N_1}$ and $\M^{G}_{\N_2}$ for $G = $\JC, \KP{2}, \KP{3}, or \SSM.

\item[(b)] If $\M^{\GM{2}}_{\N_1}$ and $\M^{\GM{2}}_{\N_2}$ are (weakly) algebraically distinguishable, then so are $\M^{\SSM}_{\N_1}$ and $\M^{\SSM}_{\N_2}$.

\item[(c)] If $\M^{\CFN}_{\N_1}$ and $\M^{\CFN}_{\N_2}$ are not algebraically nested, then neither are $\M^{G}_{\N_1}$ and $\M^{G}_{\N_2}$ for $G=$  \JC, \KP{2}, \KP{3}, or \SSM.

\item[(d)] If $\M^{\GM{2}}_{\N_1}$ and $\M^{\GM{2}}_{\N_2}$ are not algebraically nested, then neither are $\M^{\SSM}_{\N_1}$ and $\M^{\SSM}_{\N_2}$.

 \end{enumerate} 
\end{corollary}

\begin{proof} 
Note that $\M^{\CFN}_{\N_1}$ and $\M^{\CFN}_{\N_2}$ being weakly algebraically distinguishable just means that the corresponding varieties are different: $\V^{\CFN}_{\N_1}\neq \V^{\CFN}_{\N_2}$, while if they are algebraically distinguishable then neither is contained in the other. In either case, we deduce that the same holds for the varieties $\V^G_{\N_1}$ and $\V^G_{\N_2}$ using Proposition \ref{prop:projCFN} when $G=\JC,\KP{2},\KP{3}$, and Proposition \ref{prop:projGM2} when $G=\SSM$. This proves (a). 
The proof of (b) is the same, using now Proposition \ref{prop:projGM2} for $\GM{2}$.
Note that (c) and (d) are particular cases of (a) and (b) for algebraic distinguishability.
 \end{proof}

\subsection{Distinguishing Small Sunlets} \label{sec:small-networks}
In this section we produce several invariants for $G$-equivariant models on small sunlet networks. In particular, we (partially) compute the vanishing ideal for the 2-state general Markov model and the strand symmetric model and use it to show that 4-sunlet networks are pairwise algebraically distinguishable under both of these models. We also provide a certificate that 4-sunlets are identifiable under the 4-state general Markov model which holds with high probability. 

{\textbf{Notation.} Throughout this subsection, we adopt the following notation.
For a matrix $M$ and subsets $A$ and $B$ of row and column indices, we denote by $M_{A,B}$ the submatrix of $M$ consisting of the rows indexed by $A$ and the columns indexed by $B$.
When $A$ is omitted, all rows of $M$ are taken by default.}

The \GM{2} model on any 3-sunlet network fills the ambient space (see Table \ref{table_dimensions_kappa2}), so no two  3-sunlets can be distinguished under this model. However, the 4-sunlet satisfies several nontrivial polynomial equations which can be used to distinguish all 4-sunlets under this substitution model. 

We now give a simple presentation of the ideal of the \GM{2} model on a 4-sunlet in terms of the minors of certain flattening matrices. 
For a tensor $P\in \otimes^4 W$, write $\flatt_{14|23}(P)$ for the $4\times4$ flattening matrix associated to tensors in $\otimes^4 W$ under the 2-state general Markov model. The rows and columns of this matrix are naturally indexed by the 2-tuples $[2]^2 = \{11, 12, 21, 22\}$. We identify $[2]^2$ with $[4]$ by taking the lexicographic order on $[2]^2$. Then for any nonempty subsets $A, B \subset [4]$ let 
\[
y_{A, B} = \det\,\left (\flatt_{14|23}(P)_{A, B}\right ).
\]

\begin{lemma}
\label{lemma:2-State_GMM_ideal}
Consider the network model associated with the 4-sunlet $\SS^1_4$ (see Notation \ref{sunlet_notation}, Figure \ref{fig:4cycle}) under $\GM{2}$. Then the vanishing ideal $\mathcal{I}(V_{\SS^1_4})$ is generated by the $2 \times 2$ minors of the matrix 
\begin{eqnarray*}
\footnotesize
\begin{pmatrix}
 -y_{12,24}+y_{23,24}-y_{14,24}-y_{34,24} & y_{12,24}-y_{34,24} \\ 
-y_{12,23}-y_{12,14}+y_{23,23}+y_{23,14}-y_{14,23}-y_{14,14}-y_{34,23}-y_{34,14} & y_{12,23}+y_{12,14}-y_{34,23}-y_{34,14} \\ 
-y_{12,13}+y_{23,13}-y_{14,13}-y_{34,13} & y_{12,13}-y_{34,13} \\ 
\end{pmatrix}.
\end{eqnarray*}
\end{lemma}

\vspace{2mm}

\begin{proof}
 We prove this with direct computation in Macaulay2 \cite{M2} by first showing that all of these minors vanish on $V_{\SS^1_4}$, and then checking that they generate a prime ideal of dimension 14 which is the dimension of the affine cone of the model. The code for verifying this can be found in the supplementary file \texttt{GMM\_n4\_k2\_ideal.m2}. 
\end{proof}

\begin{corollary}
\label{cor:2-state-gmm-id}
Under the \GM{2} model, the network models associated with distinct 4-sunlet networks are algebraically distinguishable. 
\end{corollary}
\begin{proof}
Observe that for each 4-sunlet, the vanishing ideal of the model is given by the form described in Lemma \ref{lemma:2-State_GMM_ideal} after applying an appropriate permutation to the indices of the polynomials. If $\N_1,\N_2$ are distinct 4-sunlet networks, their corresponding algebraic varieties $\V_{\N_1}, \V_{\N_2}$ are irreducible and have the same dimension. Thus it suffices to show that their (prime) vanishing ideals are not equal. We do this by direct computation which can be found in the supplementary file \texttt{GMM\_n4\_k2.m2}. 
\end{proof}

The previous result together with Corollary \ref{cor:CFNtoBigger} immediately yields the following result for the \SSM model. 

\begin{corollary}\label{cor:distinguish-ssm-4-sunlets}
Under the \SSM model, the network models associated with distinct 4-sunlet networks are algebraically distinguishable.  
\end{corollary}

Unlike most other models we have studied so far, the \SSM model admits the following stronger distinguishability result. 

\begin{prop}\label{prop:SS3sunlet}
The variety $\V^{\SSM}_{\SS_3}$ of a $3$-sunlet under the strand symmetric model is a 29-dimensional projective variety cut out by two quartic equations. 
Moreover, the  network models corresponding to distinct 3-sunlets are {algebraically} distinguishable. 
\end{prop}
\begin{proof}
We also prove this by explicit computation. This was done by first applying the main algorithm of \cite{cummings2023computing} to compute all generators of degree at most 4 of the 3-sunlet ideal in the Fourier coordinates. We then verify that these generate an ideal of dimension 30 that is prime. Lastly, to show that distinct 3-sunlets are algebraically distinguishable, it suffices to show that $\V^{\SSM}_{\SS^1_3} \neq \V^{\SSM}_{\N}$ if  $\mathcal{N}\neq \SS^1_3$. To do this, we check, for the other two choices for $\N$, that the polynomials in $\mathcal{I}(V^{\SSM}_{\SS^1_3})$ do not vanish on at least one point sampled from $\mathcal{M}^{\SSM}_{\N}$. The relevant code  can be found in the supplementary file \texttt{SSM\_n3.m2}. 
\end{proof}

We now turn to the \GM{4} model. We were unable to produce an explicit polynomial which lies in the vanishing ideal $\mathcal{I}(V_\N)$ of a 4-sunlet network $\N$. 
Despite this, we are still able to provide a certificate that 4-sunlet networks are distinguishable using the matroid-based approach of \cite{HolleringSullivant}. 
As usual, let $\varphi_\mathcal{N}^G: \Theta_\mathcal{N}^G \to (\otimes^n W)^G$ be the parametrization of the $G$-equivariant network model on $\mathcal{N}$ and let $\Jac(\varphi_\mathcal{N}^G)$ be the matrix whose $(i, j)$-entry is the partial derivative of the $j$-th coordinate of $\varphi_\mathcal{N}^G$ with respect to parameter $\theta_i$. 
Note that this is the transpose of the standard Jacobian of a map;  however, we will abuse notation and refer to this matrix as the Jacobian of $\varphi_{\N}^G$.
Our identifiability results for \GM{4} will utilize the following key proposition which is adapted from \cite[Proposition 3.1]{HolleringSullivant} to our specific family of network models.

\begin{prop}
\label{prop:matroid-id}
Let $\N_1$ and $\N_2$ be phylogenetic networks with $n$ leaves and let $\Jac(\varphi_{\N_1}^G)$ and $\Jac(\varphi_{\N_2}^G)$ be the Jacobian matrices of the parametrizations of the corresponding $\kappa$-state $G$-equivariant models. If there exist subsets $S_1, S_2 \subseteq [\kappa]^n$ such that 
\[
\rank\, \Jac(\varphi_{\N_1}^G)_{S_1} < \rank\, \Jac(\varphi_{\N_2}^G)_{S_1} \quad \mbox{ and } \quad \rank\, \Jac(\varphi_{\N_2}^G)_{S_2} < \rank\, \Jac(\varphi_{\N_1}^G)_{S_2}
\]
then the network models $\mathcal{M}_{\N_1}^G$ and $\mathcal{M}_{\N_2}^G$ are {algebraically} distinguishable. 
\end{prop}

The existence of the sets $S_1$ and $S_2$ in Proposition \ref{prop:matroid-id} guarantees that there exist polynomials which vanish on $V_{\N_1}^G$ but not $V_{\N_2}^G$ and vice versa. This implies that $\mathcal{M}_{\N_1}^G$ and $\mathcal{M}_{\N_2}^G$  are algebraically distinguishable, since $V_{\N_1}^G \cap V_{\N_2}^G$ is a proper subvariety of both varieties. 
While the matroid approach is more computationally efficient
than computing the full vanishing ideal of the network variety, 
it still requires expensive matrix rank computations over a polynomial ring. 
In the case of the \GM{4} model on a network, the model is simply too big for this fully symbolic approach to be practical. 
However, if we plug random parameter values into $\Jac(\varphi_{\N_i}^G)$, 
the rank equals the generic (symbolic) rank with high probability, and it is never larger. Hence, evaluating the rank of the 
Jacobian at random
parameter values can be used to prove identifiability with high probability. 
In summary, we seek to find a subset $S$ of the columns of $\Jac(\varphi_{\N_i}^G)$ such that
\[
\rank\, \Jac(\varphi_{\N_1}^G|_{\theta = a})_S < |S| \quad \mbox{ and } \quad \rank\, \Jac(\varphi_{\N_2}^G|_{\theta'= a'})_S = |S|
\]
where $a, a'$ are two random choices for the parameters of the model. 
Note that the fact that $\rank\, \Jac(\varphi_{\N_2}^G|_{\theta'= a'})_S = |S|$ implies that $\rank\, \Jac(\varphi_{\N_2}^G)_S = |S|$, or in other words, that the equality also holds symbolically. 
Although it is possible that $\rank\,\Jac(\varphi_{\N_1}^G)_S = |S|$ for that particular choice of $S$, by repeating this process many times, we can produce a certificate that $\rank\, \Jac(\varphi_{\N_1}^G)_S < |S|$ which would guarantee that the models are distinguishable with high probability. 

With this idea in mind, we derive the following result which holds with probability $1 - 10^{-30}$. 

\begin{lemma*}
\label{lemma:distinguish-gmm-4-sunlets}
Under the \GM{4} model, the network models associated with distinct 4-sunlet networks are algebraically distinguishable.
\end{lemma*}
\begin{proof}
This proof is also largely computational. First we note that if $\N_1$ and $\N_2$ have different leaves at the reticulation vertex then they can be distinguished by Lemma \ref{lem:reticulate}. Thus it remains to distinguish 4-sunlets with the same reticulation vertex but different circular orders. We do this by exhibiting explicit sets $S_1$ and $S_2$ which satisfy the conditions of Proposition \ref{prop:matroid-id}; however, as mentioned above, we cannot certify that $\rank\,\Jac(\varphi_{\N_1}^G)_S < |S|$ symbolically. Thus we use \cite[Algorithm 3.6]{HolleringSullivant} to obtain that all pairs of sunlets are distinguishable with probability $1 - 10^{-30}$. The code for this example can be found in the file \texttt{GMM\_n4\_k4.m2}. 
\end{proof}

By combining the distinguishability results above for small networks evolving under these three $G$-equivariant models with Theorem~\ref{thm:k-to-infinity}, we obtain a stronger version of Theorem~\ref{thm:largecycles} for these models, see Theorem~\ref{thm:small-equivariant-id}.

\subsection{Nesting of Small Models}

In this subsection we describe results about the nesting of phylogenetic network varieties and
models for specific substitution models. In the previous subsection we primarily focused on the equivariant models which are not group-based since distinguishing group-based models on sunlets is already well-studied \cite{grosslong, Grossetal, HolleringSullivant}. The nesting problem has not yet been studied for these models though and thus we also include 
nesting results about group-based models here.

\begin{prop}\label{prop:CFN4leaftree4sunlet} \label{cor:sunletnotdisplay}
 Let $\SS_4$ be a $4$-sunlet and let $\T$ be the $4$-leaf tree that is not displayed in $\SS_4$.
 Then under $G =$ \CFN, \GM{2}, \JC, \KP{2}, \KP{3}, and \SSM, the network models $\M^G_{\T}$ and $\M^G_{\SS_4}$ are algebraically distinguishable. In particular, they are not algebraically nested.
 \end{prop}

\begin{proof}
 Note that $\dim V^G_{\T }< \dim V^G_{\SS_4}$, so we just need to show that
 $V^G_{\T} \not\subseteq V^G_{\SS_4}$.
 For the case of the \CFN model, the fact that $V^{\CFN}_{\T} \not\subseteq V^{\CFN}_{\SS_4}$
 appears in \cite{grosslong}. 
 According to Corollary \ref{cor:CFNtoBigger}, this also implies
 Proposition \ref{prop:CFN4leaftree4sunlet} for  $G$ = \JC, \KP{2}, \KP{3}, and \SSM. 
 For the case of the \GM{2} model, $V^{\GM{2}}_{\T} \not\subseteq V^{\GM{2}}_{\SS_4}$
 follows from a computation in Macaulay2. The code for verifying this result can be found in our supplementary file \texttt{GMM\_n4\_k2\_sunlet\_vs\_tree.m2}. 
\end{proof}

Note that of the 7 standard equivariant models, Proposition \ref{prop:CFN4leaftree4sunlet} deals with all cases except the \GM{4} substitution model. For nesting between a $5$-leaf tree and a $5$-sunlet, the situation is similar
to Proposition \ref{prop:CFN4leaftree4sunlet}, except for the \CFN model.

\begin{figure}
 \centering
  \includegraphics[scale=0.6]{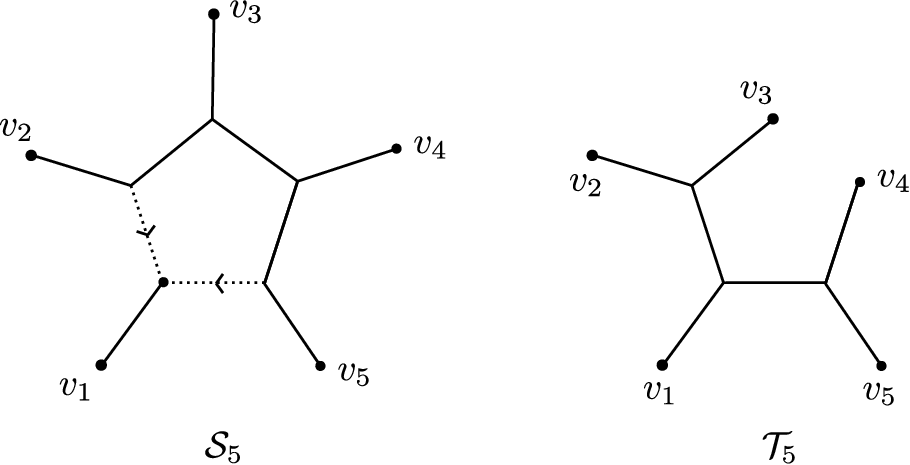}
 \caption{ \label{fig:5sunlet} The $5$-sunlet $\SS^1_5$ and the $5$-leaf tree $\T_5$ with split edges $23|145$ and $123|45$ of Proposition \ref{prop:badquintet}. Among the equivariant models listed in Corollary \ref{cor:treenesting}, and up to symmetry, this tree is the only trivalent $n$-leaf tree whose algebraic model is contained in the algebraic model of an $n$-sunlet, apart from the displayed trees of the sunlet.}
\end{figure}

\begin{prop}\label{prop:badquintet}
 Let $\SS_5^1$ be the 5-sunlet of Notation \ref{sunlet_notation} 
 and let $\T_5$ be the 5-leaf tree with splits $23|145$ and $123|45$ (see Figure \ref{fig:5sunlet}). 
 Then, 
 \begin{enumerate}
 \item[(a)] 
 $V^{\CFN}_{\T_5} \subseteq V^{\CFN}_{\SS_5^1}$.
 \item[(b)] if $G$ is \GM{2}, \JC, \KP{2}, \KP{3}, or \SSM, then  $V^G_{\T_5} \not \subseteq V^G_{\SS_5^1}$.
 \end{enumerate}
\end{prop}
\begin{proof}
 In all cases, this is verified by a direct computation in Macaulay2. In the case of the \CFN model we can quickly check that $\mathcal{I}(V_{\SS_5^1}) \subseteq \mathcal{I}(V_{\T_5})$ since both are known to be quadratically generated \cite{cummings2024invariants, cummings2023pfaffian}. The code to do this can be found in \texttt{CFN\_n5\_sunlet\_vs\_tree.m2}. 
 
 For each remaining model we provide a polynomial $f \in \mathcal{I}(V_{\SS_5^1}) \setminus \mathcal{I}(V_{\T_5})$ which shows that $\mathcal{I}(V_{\SS_5^1}) \not\subseteq \mathcal{I}(V_{\T_5})$ which implies the required non-containment of varieties. Code to quickly compute these polynomials can be found in the supplementary files \texttt{JC\_n5.m2}, \texttt{K2P\_n5.m2}, \texttt{K3P\_n5.m2}, and \texttt{GMM\_n5\_k2.m2}. The statement for \SSM follows from the fact that the non-containment holds for \GM{2} by Proposition \ref{prop:projGM2}. 
\end{proof}

Combined with results from Section~\ref{sec:nesting}, we can give a complete characterization of when the network model of 
a sunlet algebraically nests with a tree for the standard equivariant models, except possibly for \GM{4}.

\begin{corollary} \label{cor:treenesting}
Let $\SS_n$ be an $n$-sunlet and let $\T$ be a trivalent tree with $n$ leaves. Let $G$ be \CFN, \GM{2}, \JC, \KP{2}, \KP{3}, or
\SSM. 
Suppose that $V^G_{\T} \subseteq V^G_{\SS_n}$.
Then either
\begin{enumerate}
 \item $\T$ is a displayed tree of $\SS_n$, or
 \item $G = \CFN$, $n = 5$ and, up to symmetry, $\SS_5$ is $\SS_5^1$ and $\T$ is the tree $\T_5$ with splits $23|145$ and $123|45$ (see Figure \ref{fig:5sunlet}).
\end{enumerate}
\end{corollary}

\begin{proof}
Proposition \ref{prop:6sunlettreenest} shows that this result is true for any $G$-equivariant model
when $n \geq 6$. So for the specific models, we just need to prove the result for
$n \leq 5.$ Proposition \ref{cor:sunletnotdisplay} proves the result for $n = 4$,
and there is nothing to show for $n < 4$, so this just leaves the case of $n = 5$. 

From Proposition \ref{cor:sunletnotdisplay}, we immediately see that if 
$V^G_{\T} \subseteq V^G_{\SS_5}$, then for every set $K \subseteq [5]$ of size $4$,
$\T|_K$ must be a quartet in one of the displayed trees in $\SS_5$. Furthermore,
since the restriction of $V^G_{\SS_5}$ to the leaf set $\{2,3, 4, 5\}$ produces
the variety associated to the quartet with split $23|45$, 
$\T$ restricted to that set of leaves must also
be the same tree. This is because different trivalent trees do not nest algebraically.

So let $K = \{2, 3,4, 5 \}$ and suppose that $\T|_K$ is the quartet $23|45$. We consider
where the leaf $1$ could be attached to form the tree $\T$. If $1$ is attached to form a
cherry with either $2$ or $5$, we get a displayed tree of $\SS_5$. If $1$ is attached to
leaf $j = 3$ or $4$, then the restriction to the leaves $K = \{1,2, j, 5\}$ gives a quartet
tree that does not come from a displayed tree of $\SS_n$. The last option is that $1$ is attached
to the central edge of the quartet $23|45$. This forms a tree on $5$ leaves whose two
nontrivial splits are $23|145$ and $123|45$. Thus the result follows from Proposition \ref{prop:badquintet}.
\end{proof}

\begin{figure}
 \centering
  \includegraphics[scale=0.7]{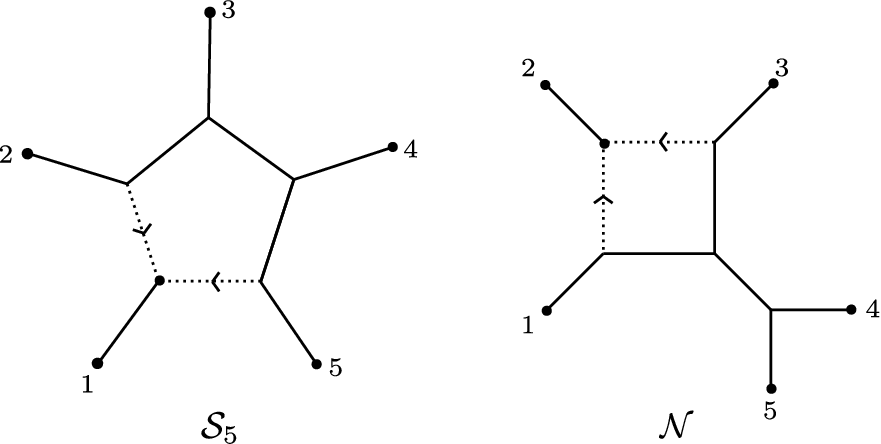}
 \caption{ \label{fig:5sunlet2} An example of a 5-sunlet $\SS_5$ and a 5-leaf network $\N$ with one cycle of length 4, which satisfy  conditions (1) and (2) in Proposition \ref{prop:weird5sunlet}(b). Note that these two networks have different reticulation leaves, and yet Proposition \ref{prop:weird5sunlet} shows that $V^{\CFN}_{\N} \subseteq V^{\CFN}_{\SS_5}$.}

\end{figure}

\begin{prop}\label{prop:weird5sunlet}
 Let $\SS_5$ be a $5$-sunlet. Let $\N$ be a $5$-leaf level-1 network with one reticulation
 node and a $4$-cycle. Then 
 \begin{enumerate}
 \item[(a)] If $G =$ \GM{2}, \JC, \KP{2}, \KP{3}, \SSM, or \GM{4}, then $V^G_{\N} \not\subseteq V^G_{\SS_5}$.
 \item[(b)] If $G = $ \CFN, then $V^{\CFN}_{\N} \subseteq V^{\CFN}_{\SS_5}$ if and only if
 \begin{itemize}
 \item[(1)] the cherry in $\N$ is a cherry in one of the displayed trees of $\SS_5$, and
 \item[(2)] $\N$ can be drawn in the plane so its circular ordering matches the circular ordering
 in $\SS_5$ (see Figure \ref{fig:5sunlet2}).
 \end{itemize}
 \end{enumerate}
\end{prop}

\begin{proof}
 Let $\SS_5$ be a $5$-sunlet, suppose that $1$ is the reticulation leaf and the other
 leaves are ordered cyclically. Suppose that $\N$ is 
 a $5$-leaf level-1 network with one reticulation
 node and a $4$-cycle. 

 Suppose that $V^{G}_\N \subseteq V^{G}_{\SS_5}$. Since $V^{G}_{\T} \subseteq V^G_\N $
 for any displayed tree $\T$ of $\N$, it must be the case that any displayed tree $\T$ of $\N$
 has $V^{G}_{\T} \subseteq V^{G}_{\SS_5}$.
 By Propositions \ref{prop:badtree5} and \ref{prop:CFN4leaftree4sunlet}, and Corollary
 \ref{cor:treenesting}, if $G =$ \GM{2}, \JC, \KP{2}, \KP{3}, or \SSM, this implies that the only possible
 displayed trees of $\N$ are the two displayed trees of $\SS_5$. However, all the displayed trees of $\N$
 share a cherry, which is not true of the displayed trees of $\SS_5$. This shows that 
 $V^G_{\N} \not\subseteq V^G_{\SS_5}$.
 
 {In the case of $G =$ \GM{4}, by Theorem~\ref{conj:dimensions}, $V^{\GM{4}}_\N$ and $V^{\GM{4}}_{\SS_5}$ have the same dimension. But $\N$ has a nontrivial split, and hence there
 are determinants that belong to $\mathcal{I}(V^{\GM{4}}_\N)$ and not $\mathcal{I}(V^{\GM{4}}_{\SS_5})$.
 Since they have the same dimension, we deduce that $V^{\GM{4}}_{\N} \not\subseteq V^{\GM{4}}_{\SS_5}$.}
 
 Suppose that $V^{\CFN}_\N \subseteq V^{\CFN}_{\SS_5}$. Since $V^{\CFN}_{\T} \subseteq V^{\CFN}_\N $
 for any displayed tree $\T$ of $\N$, it must be the case that any displayed tree $\T$ of $\N$
 has $V^{\CFN}_{\T} \subseteq V^{\CFN}_{\SS_5}$. From Corollary \ref{cor:treenesting},
 this means that each displayed tree of $\N$ must be one of the three trees given by their splits:
\begin{itemize}
 \item $\T_1: 12|345, 123|45$
 \item $\T_2: 23|145, 234|15$
 \item $\T_3: 23|145, 123|45$
\end{itemize} 
 Since $\N$ has a $4$-cycle and a cherry, it will have two different displayed trees that involve
 the same cherry. So, up to symmetry, that cherry will be the pair $4,5$, and then the two
 displayed trees are $\T_1$ and $\T_3$. Now, for the \CFN model, any $4$-sunlet with the same undirected
 graph structure has the same ideal \cite{cummings2023pfaffian, cummings2024invariants}. Hence, up to relabeling and choosing the reticulation
 vertex (which does not change the ideal), we can suppose that $\N$ has the $4$-cycle with leaves
 $1,2,3$ in that order, followed by an edge to the cherry.

 With this particular $\N$ a direct computation, which can be found in our supplementary file \texttt{CFN\_n5\_sunlet\_vs\_4cycle.m2}, shows that $V^{\CFN}_\N \subseteq V^{\CFN}_{\SS_5}$.
\end{proof}

For the standard $4$-state equivariant models, nesting of 
varieties occurs between 4-sunlets and 4-leaf networks with 1 reticulation, but only for the Jukes--Cantor model.

\begin{figure}
 \centering
  \includegraphics[scale=0.7]{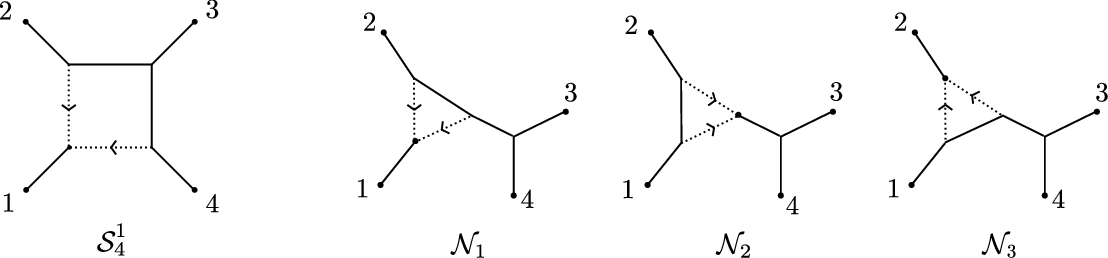}
 \caption{ \label{fig:sunlet_4network} On the left, the 4-sunlet $\SS^1_4$. On the right, three possible 4-leaf networks with one 3-cycle, and having the leaf 1 as one of the leaves adjacent to the cycle. 
 According to Proposition \ref{prop:K2PK3Ptriangle4sunlet}, under the \JC model, the variety of each of these networks is contained in the variety of $\SS^1_4$. This containment, however, does not hold under the \KP{2}, \KP{3}, $\SSM^*$, or \GM{4} models.}
\end{figure}

\begin{prop}\label{prop:K2PK3Ptriangle4sunlet}
Let $\SS_4$ be a 4-sunlet and let $\N\neq \SS_4$ be a level-1 $4$-leaf network with
one reticulation vertex (see Figure \ref{fig:sunlet_4network}). 
Then we have the following:
\begin{enumerate}
 \item[(a)] For the \JC model, $V^{\JC}_\N \subseteq V^{\JC}_{\SS_4}$ if and only if
 $\N$ has a 3-cycle, and the reticulation leaf of $\SS_4$ is one of the  leaves adjacent to the cycle.
 \item[(b)] For $G =  \KP{2}$, \KP{3}, $\SSM^*$, or \GM{4},  $V^{G}_\N \not\subseteq V^{G}_{\SS_4}$. 
\end{enumerate}
\end{prop}

\begin{proof}
 For the case of \JC, we also prove this by direct computation in Macaulay2. We computed the vanishing ideal $\mathcal{I}(V^{\JC}_{\SS_4})$ and checked that every polynomial in the ideal vanishes on $V_\mathcal{N}$ if and only if the leaf 1 is adjacent to the 3-cycle in $\mathcal{N}$. These polynomials can be found in the supplementary file \texttt{JC\_n4.m2}. This result is also shown in \cite{grosslong}.

 For the case of \KP{2} and \KP{3}, we again prove this by direct computation in Macaulay2. 
 For both models we provide a polynomial $f \in \mathcal{I}(V_{\SS_4}) \setminus \mathcal{I}(V_{\mathcal{N}})$ which guarantees the needed non-containment of varieties. These polynomials can be found in the supplementary files \texttt{K2P\_n4.m2} and \texttt{K3P\_n4.m2}. 

 In the case of the \SSM model, we prove this by constructing subsets which satisfy Proposition \ref{prop:matroid-id} and thus distinguish the two models. These can be found in our supplementary file \texttt{SSM\_n4.m2}. This result is probabilistic, similar to the results discussed earlier for the \GM{4} model and is certified to hold with probability at least $1-10^{-30}$. 

 {For the case of \GM{4}, note that by Theorem~\ref{conj:dimensions}, $V^{\GM{4}}_\N$ and
 $V^{\GM{4}}_{\SS_4}$ have the same dimension. But the network $\N$ necessarily has a split,
 while $\SS_4$ does not have any splits. So there are determinants of an appropriate
 flattening that belong to $\mathcal{I}(V^{\GM{4}}_\N)$ that are not in $\mathcal{I}(V^{\GM{4}}_{\SS_4})$. Since the varieties have the same dimension, this shows that 
 $V^{\GM{4}}_\N \not\subseteq V^{\GM{4}}_{\SS_4}$.}
\end{proof}

The only remaining case of nesting for our primary models of interest is that of 5-leaf networks under the \JC model. We end this section with a proposition that handles this remaining case. 

\begin{prop}
Let {$\SS^1_5$} be a 5-sunlet of Notation~\ref{sunlet_notation}. Let $\mathcal{N}$ be a 5-leaf level-1 network with one reticulation node and a 3-cycle. Then, under the \JC model, we have $V^{\JC}_{\mathcal{N}} \not\subseteq V^{\JC}_{\SS_5^1}$. 
\end{prop}
\begin{proof}
 If the unique displayed tree of $\mathcal{N}$ is not a displayed tree of $\SS_5^1$ then the claim follows immediately from Corollary \ref{cor:treenesting}. Thus we may assume that the displayed tree of $\mathcal{N}$ either has splits $\{12|345, 123|45\}$ or $\{15|234, 145|23\}$. 
 
 Now suppose that the leaf $1$ is not adjacent to the 3-cycle in $\mathcal{N}$. Then there exists a subset of the leaves $A \subset \{2,3,4,5\}$ such that $\mathcal{N}|_A$ contains a 3-cycle but $\SS_5^1|_A$ is obviously a tree and thus we see that $V^{\JC}_{\mathcal{N}} \not\subseteq V^{\JC}_{\SS_5^1}$. Thus there are only 3 remaining networks to check for each displayed tree. For these remaining cases we prove the desired result via direct computation. This can be found in our supplementary file \texttt{JC\_n5.m2}. 
\end{proof}

\section{Summary and Discussion}\label{sec:summary}
In this section, we provide a summary of the main results as they apply
to the widely used equivariant models (\CFN, \GM{2}, \JC, \KP{2}, \KP{3}, \SSM, \GM{4}).
We first summarize our results on weak distinguishability that can be obtained from the results of Sections~\ref{sec:id-via-flatt} and~\ref{sec:smallcycles} and previous results in the literature. This refines Theorem~\ref{thm:intro} stated in the introduction. Note that the star over \GM{4} in the statement below denotes that in this case we only have a probabilistic result.
Then we provide a general result about the containment of phylogenetic
varieties for networks that only have long cycles.  The subsequent
subsections give a more detailed treatment about containment of the
phylogenetic varieties under the seven widely used equivariant models.

\begin{thm}
\label{thm:small-equivariant-id}
 Consider the class $C^G_{n,k}$ of binary level-1 phylogenetic networks evolving under one of the standard equivariant models on 2 or 4 states. 
 We have:
 \begin{itemize}
 \item[(a)] For \CFN, the network parameter is weakly generically identifiable within  $\mathcal{C}^{\CFN}_{n,k}$ if $ k\geq 5 $.
 \item[(b)] For \GM{2}, the network parameter is weakly generically identifiable within $\mathcal{C}^{\GM{2}}_{n,k}$ if $k \geq 4$.
 \item[(c)]  For
 $G$ equal to \JC, \KP{2}, \KP{3}, or $\GM{4}^*$, the network parameter is weakly generically identifiable within $\mathcal{C}^{G}_{n,k}$  up to triangles, for any $k\geq 3$. 
 \item[(d)] For \SSM, the network parameter is weakly generically identifiable within $\mathcal{C}^{\SSM}_{n,k}$, for any $k\geq 3$. 
 \end{itemize}
 \end{thm}

 \begin{proof} We need to check hypotheses (H1) and (H2) in Theorem~\ref{thm:k-to-infinity} in the case of models with 4 states, and the hypotheses of Theorem~\ref{thm:kappa2} for models with 2 states.
 
 The result 
 follows by Lemma* \ref{lemma:distinguish-gmm-4-sunlets} for \GM{4}, Corollary \ref{cor:2-state-gmm-id} for \GM{2}, and  Corollary \ref{cor:distinguish-ssm-4-sunlets} and Proposition \ref{prop:SS3sunlet} for \SSM.
 
 For the \JC, \KP{2}, and \KP{3} models the claimed result was proven in \cite{Grossetal} by combining existing results for level-1 phylogenetic networks with a single cycle for \JC \cite{grosslong} as well as \KP{2} and \KP{3} \cite{HolleringSullivant} respectively. 

 For the \CFN model, it was shown in \cite{cummings2023pfaffian} that sunlet networks are pairwise distinguishable for $n \geq 6$; however, this result only uses a small subset of all invariants to distinguish the models. Using the description of the quadratic invariants in \cite{cummings2024invariants} instead yields that all 5-sunlets are pairwise distinguishable. Thus the result follows by another application of Theorem~\ref{thm:kappa2}. The code for verifying this can be found in the supplementary file \texttt{CFN\_n5.m2}. 
 \end{proof}

\begin{rmk}
 For all models stated in Theorem~\ref{thm:small-equivariant-id}, the listed $k$ is known to be the minimal valid $k$ for which the result holds except in the case of the \GM{4} model. 

 For the \GM{2}, \KP{2}, and \JC models, the phylogenetic variety for any 3-sunlet is the entire space and thus the 3-sunlet networks cannot be distinguished. For the \KP{3} model, the vanishing ideal of the model is generated by a single polynomial; however, all 3 distinct 3-sunlets yield the same ideal and thus they are not distinguishable. 

 For the \CFN model, not only does the variety of any 3-sunlet fill the ambient space, but there exist pairs of 4-sunlet networks which are not distinguishable from each other, see Remark \ref{rmk:CFN4sunlet}. In particular, the ideal of any 4-sunlet under the \CFN model is completely determined by the 2 underlying trees obtained by deleting the reticulation edges and thus there are only 3 distinct ideals, despite the fact that there are 12 distinct networks. 

 Lastly, for the \GM{4} model, the matroid-based technique we used to distinguish 4-sunlet networks fails to distinguish 3-sunlets. This is because in the case of 3-sunlets, the matroid given by the Jacobian is the uniform matroid of rank 61 on 64 elements, and thus it will be the same for all 3-sunlets so no certificates of the form required in Proposition \ref{prop:matroid-id} can exist. Note that the rank of the Jacobian is the dimension of the affine cone of the model. 
 It is still possible that 3-sunlets are identifiable under the \GM{4} model but to determine this would require (partially) computing the vanishing ideal $\mathcal{I}\left(V_\mathcal{N}^\mathrm{\GM{4}}\right)$ which is out of reach of our present techniques. 
 \end{rmk}

Under the assumption that all cycles have length at least 6, the following result provides a complete characterization of algebraic nesting among network models. In particular, algebraic nesting can be understood in terms of removing reticulation edges in the network corresponding to the larger model, subject to certain structural conditions.
Remarkably,  
this characterization does not depend on the choice of the group $G$ defining the equivariant model, nor on the number of states.

\begin{thm}\label{thm:nesting6orlarger}
Consider the class of $n$-leaf binary level-1 networks with cycles of length $\geq 6$. 
Let $\N$ and $\N'$ be two networks in this class.  
Then, for any $G$-equivariant model with any number of states, $V^G_{\N'}  \subseteq  V^G_{\N}$ if and only if
\begin{enumerate}
    \item[(1) \, ] The tree of blobs of $\N'$ is a refinement of the tree of blobs of $\N$, and
    \item[(2.a)] For each blob  of $\N$ that is a $k$-sunlet,
    the corresponding subnetwork of $\N'$ is either the same $k$-sunlet, or a displayed tree of the $k$-sunlet. 
    \item[(2.b)]  For each blob of $\N$ that is a tripod, the corresponding subnetwork of $\N'$ is
    a tripod.

\end{enumerate}
Furthermore, $V^G_\N  = V^G_{\N'}$ if and only if $\N = \N'$.
\end{thm}

\begin{proof}
By Proposition \ref{prop:treeofblobsrefine}, the tree of blobs of $\N'$ is a refinement of the tree of blobs of $\N$. 
Let $\cB_1, \ldots,
 \cB_m$ be the blobs of $\N$ and $\cB'_1, \ldots, \cB'_m$ the associated subnetworks of $\N'$. Our assumptions imply that, for each $i$, $\cB_i$ is either a tripod or a $k$-sunlet with $k\geq 6$. 
By Proposition \ref{prop:nestingreducetoblobs}, we have
\[
V^G_{\B'_i} \subseteq V^G_{\B_i}, \quad \mbox{for each }i=1,\ldots,m.
\]
If $\T$ is a displayed tree of $\B'_i$, this also implies that $V^G_\T \subseteq V^G_{\B_i}$.
By Proposition \ref{prop:6sunlettreenest}, since $\B_i$ is a $k$-sunlet with $k \geq 6$,   the only trees $\T$ such that 
$V^G_\T \subseteq V^G_{\B_i}$ are the displayed trees of $\B_i$.  However, 
Proposition \ref{prop:Nhasdisplayedtree} shows that if $\B'_i$ is not $\cB_i$ or a displayed
tree of $\cB_i$, then $\B'_i$ has a displayed tree that is not one of the 
displayed trees of $\cB_i$. {In this case we get a contradiction because there would be a tree not displayed in $\cB_i$ whose phylogenetic variety would be included in $V^G_{\cB_i}$.}

The last claim follows immediately.
\end{proof}

The previous theorem is equivalent to Theorem~\ref{thm:6cyclesdisplayedtreeversion} of the introduction.

\begin{proof}[Proof of Theorem~\ref{thm:6cyclesdisplayedtreeversion}]
We will prove Theorem~\ref{thm:6cyclesdisplayedtreeversion} as a corollary of
Theorem~\ref{thm:nesting6orlarger}.  To do this, it suffices to show that
if $\N', \N \in \cC_{n, 6}$ then conditions (1) and (2) of Theorem~\ref{thm:nesting6orlarger}
hold if and only if every displayed tree of $\N'$ is a displayed tree of $\N$.

First of all, if conditions (1) and (2) of Theorem~\ref{thm:nesting6orlarger} hold,
we can look at the sunlet networks $\B_i$ and the associated subnetwork $\B'_i$ of $\N'$.
Each $\B'_i$ is either a displayed tree of $\B_i$ or $\B_i$ itself, and the displayed
trees of $\N$ and $\N'$ are obtained by patching together the displayed trees of the $\B_i$'s
and $\B'_i$'s respectively. Thus we get that every displayed tree of $\N'$ is a displayed tree of $\N$.

On the other hand, suppose that every displayed tree of $\N'$ is a displayed tree
of $\N$.  For level-1 networks where all cycles have length $\geq 4$
the displayed trees uniquely determine the network. Indeed, level-1 networks without 3-cycles are \emph{regular} networks, which are uniquely identified by their displayed trees, see \cite{Willson2011}.  
In particular, this shows that every split in $\N$ is also a split of $\N'$ and we obtain (1) in Theorem~\ref{thm:nesting6orlarger}.
Now, we take a blob $\B_i$ of $\N$, and consider the associated {subnetwork} $\B'_i$.
Similar to above, the restrictions of the displayed trees of the network to the blobs determine the blobs.  Since the blob $\B_i$
must be a sunlet {(or a tree vertex)}, the {subnetwork} $\B_i'$ must be either equal to one of its
displayed trees or to  $\B_i$ (since there are only two displayed trees of $\B_i$). This proves condition (2) of Theorem~\ref{thm:nesting6orlarger}.
\end{proof}

In what follows we summarize our results about nesting of the phylogenetic varieties on level-1 networks
under the various equivariant substitution models. In some cases, these results
are the best possible. In others, there are open problems and it may be possible to get
stronger results in the future. The main open questions tend to involve identification of the 
placement of a reticulation in small cycles, and distinguishing a tripod from a 3-cycle.

\subsection{CFN Model}

 The \CFN model presents the most complicated classification of nesting of the associated
varieties.
This is because of some strange nesting phenomena that can happen when a blob is a $5$-sunlet. 

\begin{thm}\label{thm:CFNnesting}
 Let $\N$ and $\N'$ be two binary level-1 phylogenetic networks in $\cC_{n,4}$. Then $V^{\CFN}_{\N'} \subseteq V^{\CFN}_{\N}$ if and only if the following properties are satisfied: 
 
 \begin{enumerate}
 \item The tree of blobs of $\N'$ is a refinement of the tree of blobs of $\N$
 \item Let $\cB_1, \ldots,
 \cB_m$ be the blobs of $\N$ and $\cB'_1, \ldots, \cB'_m$ the associated subnetworks of $\N'$:
 \begin{enumerate}
 \item[(2.a)] For each blob $\cB_i$ that is a $k$-sunlet with $k \geq 6$, either $\cB'_i$ is the same $k$-sunlet
 or one of the displayed trees of $\cB_i$,
 \item[(2.b)] For each blob $\cB_i$ that is a $5$-sunlet, either:
 \begin{itemize}
 \item $\cB'_i$ is the same $5$-sunlet,
 \item $\cB_i'$ is 
 one of the displayed trees of $\cB_i$, 
 \item $\cB_i'$ is a 5-leaf tree that has a cherry in common with each of the two displayed trees of $\cB_i$
 \item $\cB_i'$ has one reticulation in a $4$-cycle, arranged according to Proposition \ref{prop:weird5sunlet}.
 \end{itemize}
 \item[(2.c)] For each blob $\cB_i$ that is a $4$-sunlet, either $\cB'_i$ is a $4$-sunlet with the same
 underlying undirected network as $\cB_i$, or one of the displayed trees of $\cB_i$. 
 \item[(2.d)] For each blob $\cB_i$ that is a tripod, $\cB_i'$ is also a tripod. 
 \end{enumerate}
 \end{enumerate}
Furthermore, $V^{\CFN}_{\N} = V^{\CFN}_{\N'}$ if and only if $\N$ and $\N'$ have the same
underlying undirected network and reticulations on cycles of length $5$ or greater are in the same position. 
\end{thm}

Note that we do not include $3$-cycles because $V^{\CFN}_{\SS_3} = V^{\CFN}_{\T}$
where $\T$ is a tripod tree, so these features can never be distinguished on the level
of the variety.

\begin{proof}
The fact that the tree of blobs of $\N'$ needs to be a refinement of the tree of blobs of
$\N$ follows from Proposition \ref{prop:treeofblobsrefine}. 
Proposition \ref{prop:nestingreducetoblobs} says that we can then decide nesting by comparing the nesting properties
of the blob $\cB_i$ with the network $\cB_i'$. 

Consider the case that $\cB_i$ is a $k$-sunlet with $k \geq 6$. Proposition \ref{prop:1reticulationfornesting} (b) shows that $\cB_i'$ must have $\leq 1$ reticulation
node under the \CFN model, and Proposition \ref{prop:equaldimcases} shows under the \CFN model that
one reticulation node is impossible. Finally, Proposition \ref{prop:6sunlettreenest} shows that nesting can only occur if $\cB_i'$ is one of the displayed trees of $\cB_i$.

Now consider the case where $\cB_i$ is a $5$-sunlet. Proposition \ref{prop:1reticulationfornesting} (b) shows that $\cB_i'$ must have $\leq 1$ reticulation
node under the \CFN model.
We can rule out the case that $\cB'_i$ is a different 5-sunlet by the computations
associated to Theorem~\ref{thm:small-equivariant-id}  (\texttt{CFN\_n5.m2}).  
If $\cB'_i$ is not a $5$-sunlet but
it has one reticulation, it must contain a single $4$-cycle.   
The only possibility is
the one described in Proposition  \ref{prop:weird5sunlet}.   
Finally, if $\cB'_i$ is a tree, then $\cB'_i$ is either a displayed tree of $\cB_i$
or a 5-leaf tree that has a cherry in common with each of the two displayed trees of $\cB_i$
by Proposition \ref{prop:badquintet}.

Now consider  the case where $\cB_i$ is a $4$-sunlet. Any two $4$-sunlets with the same underlying
undirected network have the same variety by results in \cite{grosslong}, and the $4$-leaf tree that
is not displayed does not nest, by Proposition \ref{prop:CFN4leaftree4sunlet}. 

For the last statement about equality of varieties, we apply the results above and Theorem~\ref{conj:dimensions} to $\cB_i$ and $\cB_i'$ to see that the only way to have $V^{\CFN}_{\N'} \subseteq V^{\CFN}_{\N}$ and $V^{\CFN}_{\N} \subseteq V^{\CFN}_{\N'}$ is that $\cB_i$ and $\cB_i'$ have the same cycle lengths for all $i$. This observation, together with (2a)-(2.d) above, implies that $\N$ and $\N'$ have the same underlying undirected network, the reticulations on cycles of length $5$ and greater are the same, and the $4$-cycles can have any reticulation nodes.
\end{proof}

To extend Theorem~\ref{thm:CFNnesting} to a stronger result about nesting/distinguishability
of the models $\M^{\CFN}_{\N}$ would require developing inequalities to distinguish different network
structures in the case where the underlying varieties are the same. For example, a basic question to
be answered about the \CFN model is as follows: 

\begin{ques}
Let $\N'$ and $\N$ be two $4$-sunlets with the same underlying undirected
network. Are the models $\M^{\CFN}_{\N'}$ and $\M^{\CFN}_{\N}$ distinguishable? 
\end{ques}

\subsection{GM(2) Model}

\begin{thm}\label{thm:GM2nesting}
 Let $\N$ and $\N'$ be two binary level-1 phylogenetic networks in $\cC_{n,4}$. Then $V^{\GM{2}}_{\N'} \subseteq V^{\GM{2}}_{\N}$ if and only if the following properties are satisfied: 
 
 \begin{enumerate}
 \item The tree of blobs of $\N'$ is a refinement of the tree of blobs of $\N$
 \item Let $\cB_1, \ldots,
 \cB_m$ be the blobs of $\N$ and $\cB'_1, \ldots, \cB'_m$ the associated subnetworks of $\N'$:
 \begin{enumerate}
 \item[(2.a)] For each blob $\cB_i$ that is a $k$-sunlet with $k \geq 4$, either $\cB'_i$ is the same $k$-sunlet
 or one of the displayed trees of $\cB_i$, and
 \item[(2.b)] For each blob $\cB_i$ that is a tripod, $\cB_i'$ is also a tripod. 
 \end{enumerate}
 \end{enumerate}
 {Furthermore, $V^{\GM{2}}_{\N} = V^{\GM{2}}_{\N'}$ if and only if $\N= \N'$.}
\end{thm}

Note that we do not include $3$-cycles because $V^{\GM{2}}_{\SS_3} = V^{\GM{2}}_{\T}$
where $\T$ is a tripod tree, so these features can never be distinguished on the level
of the variety.

\begin{proof}
 The fact that the tree of blobs of $\N'$ needs to be a refinement of the tree of blobs of
 $\N$ follows from Proposition \ref{prop:treeofblobsrefine}. 
 Proposition \ref{prop:nestingreducetoblobs} says that we can then decide nesting by comparing the nesting properties
 of the blob $\cB_i$ with the network $\cB_i'$.

 Consider the case that $\cB_i$ is a $k$-sunlet with $k \geq 4$. 
 Since the $\GM{2}$ model satisfies the conditions of Proposition \ref{prop:onlydisplayedtrees},
  the only possibilities for $\cB'_i$ are $\cB_i$ itself or one of the displayed trees of $\cB_i$.

For the last statement about equality of varieties, we apply the results above and Theorem~\ref{conj:dimensions} to $\cB_i$ and $\cB_i'$ to see that the only way to have $V^{\GM{2}}_{\N'} \subseteq V^{\GM{2}}_{\N}$ and $V^{\GM{2}}_{\N} \subseteq V^{\GM{2}}_{\N'}$ is that $\cB_i$ and $\cB_i'$ have the same cycle lengths for all $i$. This observation, together with (a) and (b) above, implies that $\N = \N'$.
\end{proof}

One simple open question that
would lead to stronger identifiability results for \GM{2} is as follows:

\begin{ques}\label{ques:GM2treenesting}
 Is there an inequality that will distinguish $\M^{\GM{2}}_{\SS_4}$ from
 $\M^{\GM{2}}_{\T}$ where $\T$ is one of the displayed trees of a $4$-sunlet $\SS_4$?
\end{ques}

For Question \ref{ques:GM2treenesting}, one would likely need to focus on the cases of biologically relevant transition matrices (rather than completely general transition matrices). For example,
one could restrict to transition matrices with positive determinant that are not the identity
matrix (to handle the cases of finite branch length and non-zero branch length respectively).

\subsection{JC Model}

\begin{thm}\label{thm:JCnesting}
 Let $\N$ and $\N'$ be two binary level-1 phylogenetic networks in $\cC_{n,4}$. Then $V^{\JC}_{\N'} \subseteq V^{\JC}_{\N}$ if and only if the following properties are satisfied: 
 \begin{enumerate}
 \item The tree of blobs of $\N'$ is a refinement of the tree of blobs of $\N$
 \item Let $\cB_1, \ldots,
 \cB_m$ be the blobs of $\N$ and $\cB'_1, \ldots, \cB'_m$ the associated subnetworks of $\N'$:
 \begin{enumerate}
 \item[(2.a)] For each blob $\cB_i$ that is a $k$-sunlet with $k \geq 4$, either $\cB'_i$ is the same $k$-sunlet
 or one of the displayed trees of $\cB_i$, and
 \item[(2.b)] For each blob $\cB_i$ that is a tripod, $\cB_i'$ is also a tripod. 
 \end{enumerate}
 \end{enumerate}

 {Furthermore, $V^{\JC}_{\N} = V^{\JC}_{\N'}$ if and only if $\N = \N'$.}
\end{thm}

The proof of Theorem~\ref{thm:JCnesting} is identical to that of Theorem~\ref{thm:GM2nesting},  and is omitted.

In principle, it may be possible to give a strengthened version of Theorem~\ref{thm:JCnesting}
to include level-1 networks in $\cC_{n,3}$. However, to establish this case, one needs to understand
all cases of nesting that might involve comparing a $k$-sunlet with a $k$-leaf network that has a single $3$-cycle,
generalizing Proposition \ref{prop:K2PK3Ptriangle4sunlet}.

On the other hand, the following theorem from \cite{Englander2025} gives a characterization
of distinguishability of phylogenetic networks under the \JC model, assuming that
all transition matrices are embeddable with positive branch lengths. 

\begin{thm}[\cite{Englander2025}]\label{thm:JCfromEnglander}
 Let $\cC_{n,3}$ be the set of binary level-1 networks with $n$ leaves and all
 cycles with length $\geq 3$. Let $\N'$ and $\N \in \cC_{n,3}$ be two networks.
 Then $\M^{\JC}_{\N'}$ and $\M^{\JC}_{\N}$ are \emph{distinguishable} 
 unless $\N'$ and $\N$ have the same underlying
 undirected network and differ only in the locations of the reticulation nodes in 3-cycles. 
\end{thm}

\subsection{KP(2) and KP(3) Models}
For the \KP{2} and \KP{3} models, we can give a more complete description of nesting 
of the phylogenetic varieties, including for networks that have 3-cycles. 

\begin{thm}\label{thm:nestingK2PK3P}
 Let $\N$ and $\N'$ be two binary level-1 phylogenetic networks in $\cC_{n,3}$. 
 Let $G =$ \KP{2} or \KP{3}. 
 Then $V^{G}_{\N'} \subseteq V^{G}_{\N}$ if and only if the following properties are satisfied: 
 \begin{enumerate}
 \item The tree of blobs of $\N'$ is a refinement of the tree of blobs of $\N$;
 \item Let $\cB_1, \ldots,
 \cB_m$ be the blobs of $\N$ and $\cB'_1, \ldots, \cB'_m$ the associated subnetworks of $\N'$:
 \begin{enumerate}
 \item[(2.a)] For each blob $\cB_i$ that is a $k$-sunlet with $k \geq 4$, either $\cB'_i$ is the same $k$-sunlet
 or one of the displayed trees of $\cB_i$;
 \item[(2.b)] For each blob $\cB_i$ that is a $3$-sunlet, $\cB_i'$ is either a $3$-sunlet (with any reticulation) or a tripod; 
 \item[(2.c)] For each blob $\cB_i$ that is a tripod, $\cB_i'$ is also a tripod.
 \end{enumerate}
 \end{enumerate}
 Furthermore, $V^G_{\N} = V^G_{\N'}$ if and only if $\N$ and $\N'$ are equal up to triangles.
\end{thm}
\begin{proof}

 The fact that the tree of blobs of $\N'$ needs to be a refinement of the tree of blobs of
 $\N$ follows from Proposition \ref{prop:treeofblobsrefine}. 
 Proposition \ref{prop:nestingreducetoblobs} says that we can then decide nesting by comparing the nesting properties
 of the blob $\cB_i$ with the network $\cB_i'$.

For the case where $\cB_i$ is a $k$-sunlet with $k \geq 4$, the \KP{2} and \KP{3} models satisfy the conditions
of Proposition \ref{prop:onlydisplayedtrees}.
Indeed, this follows by Corollary \ref{cor:treenesting}. 
So the only possibilities for $\cB_i'$ are $\cB_i$, one of the displayed
trees of $\cB_i$ or a network that has a single cycle that is a 
$3$-cycle and its only displayed tree is one of the displayed trees of $\cB_i$. However, this
last case is explicitly ruled out by
Proposition~\ref{prop:distinguish_sunlets_trees}, whose hypotheses hold by
Corollary~\ref{cor:treenesting} and
Proposition~\ref{prop:K2PK3Ptriangle4sunlet}

So the cases that remain are when $\cB_i$ is a $3$-sunlet or a tripod. All the varieties $V^{G}_{\SS_3}$ 
are equal for $G= \KP{2}$ or $G = \KP{3}$ and all orientations of the sunlets, by \cite[ Proposition 4.4 ]{grosslong}. 
Finally, if $\cB_i$ is a tripod, then the only possibility is that $\cB_i'$ is a tripod by Propositions \ref{prop:nestingreducetoblobs} and \ref{prop:dim3sunlet}. 

For the last statement about equality of varieties, we apply the results above and Theorem~\ref{conj:dimensions} to $\cB_i$ and $\cB_i'$ to see that the only way to have $V^{G}_{\N'} \subseteq V^{G}_{\N}$ and $V^{G}_{\N} \subseteq V^{G}_{\N'}$ is that $\cB_i$ and $\cB_i'$ have the same cycle lengths for all $i$. This observation, together with (a), (b) and (c) above, implies that $\N$ and $\N'$ have the same underlying undirected network and the same location of reticulation nodes in cycles of length $\geq 4$ (the location of reticulation in 3-cycles can be different).
\end{proof}

We can use Theorem~\ref{thm:nestingK2PK3P} to get a statement about weak distinguishability
for the \KP{2} and \KP{3} models.

\begin{corollary}\label{thm:K2Pdistinguishing}
 Let $\N', \N \in \cC_{n,3}$ be two networks.
 Let $G =$ \KP{2} or \KP{3}. 
 Then, the network models $\M^{G}_{\N'}$ and $\M^{G}_{\N}$ are \emph{weakly distinguishable} 
 unless $\N'$ and $\N$ have the same underlying
 undirected network and different locations of the reticulation nodes in the $3$-cycles.
\end{corollary}

\begin{proof}
 This result follows from Theorem~\ref{thm:nestingK2PK3P} and the dimension results in Section~\ref{sec:dim}.
 Indeed, the only situation where there is an inclusion 
 $V^{G}_{\N'} \subseteq V^{G}_{\N}$ (with $G =$ \KP{2} or \KP{3}) and where the varieties have the same dimension
 is when the two networks have exactly the same underlying undirected network and the $3$-sunlets have different
 reticulations since it is not possible to distinguish the location of the reticulation in a $3$-sunlet
 variety under \KP{2} or \KP{3}. 
\end{proof}

Corollary \ref{thm:K2Pdistinguishing} could be improved if there were a result that would distinguish
a $3$-sunlet from the tripod tree under the \KP{2} or \KP{3} model, or results that would distinguish
a sunlet from one of its displayed trees.

\begin{ques}
 Is there an inequality that will distinguish a $3$-sunlet from a tripod in the
 case of the \KP{2} or \KP{3} model? Are there inequalities that will distinguish a $4$-sunlet from
 one of its displayed trees under the \KP{2} or \KP{3} models?
\end{ques}

\subsection{SS Model}
For the strand symmetric model we get the strongest
results about nesting and identifiability. Note, however, that at this point this result holds only with high probability, because one part of the proof uses Proposition \ref{prop:K2PK3Ptriangle4sunlet}
for the \SSM model, which is a probabilistic computation.  This is the reason for the 
\emph{Theorem$^{\ast}$}.

\begin{thm*}
 Let $\N$ and $\N'$ be two binary level-1 phylogenetic networks in $\cC_{n,3}$. 
 Then $V^{\SSM}_{\N'} \subseteq V^{\SSM}_{\N}$ if and only if the following properties are satisfied: 
 \begin{enumerate}
 \item The tree of blobs of $\N'$ is a refinement of the tree of blobs of $\N$
 \item Let $\cB_1, \ldots,
 \cB_m$ be the blobs of $\N$ and $\cB'_1, \ldots, \cB'_m$ the associated subnetworks of $\N'$:
 \begin{enumerate}
 \item[(2.a)] For each blob $\cB_i$ that is a $k$-sunlet with $k \geq 3$, 
 either $\cB'_i$ is the same $k$-sunlet
 or one of the displayed trees of $\cB_i$;
 \item[(2.b)] For each blob $\cB_i$ that is a tripod, $\cB_i'$ is also a tripod.
 \end{enumerate}
 \end{enumerate}
 Furthermore, $V^{\SSM}_{\N} = V^{\SSM}_{\N'}$ if and only if $\N=\N'$.
\end{thm*}
\begin{proof}
The fact that the tree of blobs of $\N'$ needs to be a refinement of the tree of blobs of
 $\N$ follows from Proposition \ref{prop:treeofblobsrefine}. 
 Proposition \ref{prop:nestingreducetoblobs} says that we can then decide nesting by comparing the nesting properties
 of the blob $\cB_i$ with the network $\cB_i'$.
 
 For the case where $\cB_i$ is a $k$-sunlet with $k \geq 4$, the \SSM model satisfies  Corollary \ref{cor:treenesting} and Proposition \ref{prop:K2PK3Ptriangle4sunlet},
 and therefore Proposition \ref{prop:onlydisplayedtrees} 
and the conditions
of Proposition \ref{prop:distinguish_sunlets_trees}. 
So the only possibilities for $\cB_i'$ are one of the displayed
trees of $\cB_i$ or a network that has a single cycle that is a 
$3$-cycle and its only displayed tree is one of the displayed trees of $\cB_i$. However, this
last case is explicitly ruled out by Proposition \ref{prop:K2PK3Ptriangle4sunlet}.
Note that the application of Proposition \ref{prop:K2PK3Ptriangle4sunlet}
is the place where we use a probabilistic argument, since the proof of Proposition \ref{prop:K2PK3Ptriangle4sunlet} for the strand symmetric model is probabilistic. 

For the case where $\cB_i$ is a $3$-sunlet, Proposition \ref{prop:SS3sunlet} shows that
two different $3$-sunlets have different ideals. The variety of a $3$-sunlet contains the
variety of a tripod tree for any equivariant model. 

If $\cB_i$ is a tripod, then $\cB_i'$ must also be a tripod by Propositions \ref{prop:nestingreducetoblobs} and \ref{prop:dim3sunlet}.

For the last statement about equality of varieties, we apply the results above and Theorem~\ref{conj:dimensions} to $\cB_i$ and $\cB_i'$ to see that the only way to have $V^{\SSM}_{\N'} \subseteq V^{\SSM}_{\N}$ and $V^{\SSM}_{\N} \subseteq V^{\SSM}_{\N'}$ is that $\cB_i$ and $\cB_i'$ have the same cycle lengths for all $i$. This observation, together with (a) and (b) above, implies that $\N = \N'$.
 \end{proof}

\subsection{GM(4) Model}

The \GM{4} model is the largest model that is typically studied, and it presents
the most computational challenges. Because of issues that remain open for this model,
we are not able to present as detailed a result on nesting as we can for the other models.
We highlight some specific issues that need to be solved that would allow for 
good identifiability results for \GM{4}. The biggest stumbling block is the lack of an analogue of 
Proposition \ref{prop:CFN4leaftree4sunlet} for the \GM{4} model. A second issue is that Lemma* \ref{lemma:distinguish-gmm-4-sunlets} is only a probabilistic statement, so trying to 
remove that condition is key for having a classification of nesting conditions for the \GM{4}
model. Hence, at this point for the \GM{4} model, the best result we can state is the analogue of Theorem~\ref{thm:nesting6orlarger}. 
We state this version for the \GM{4} 
model for clarity and completeness.

\begin{thm}
 Let $\N$ and $\N'$ be binary level-1 phylogenetic networks in $\cC_{n,6}$. 
 Then $V^{\GM{4}}_{\N'} \subseteq V^{\GM{4}}_{\N}$ if and only if the following 
 properties are satisfied:
 \begin{enumerate}
 \item The tree of blobs of $\N'$ is a refinement of the tree of blobs of $\N$.
 \item Let $\cB_1, \ldots, \cB_m$ be the blobs of $\N$ and $\cB'_1, \ldots, \cB'_m$
 the associated subnetworks of $\N'$:
 \begin{enumerate}
 \item[(2.a)] For each blob $\cB_i$ that is a $k$-sunlet with $k \geq 6$, either $\cB'_i$
 is the same $k$-sunlet or one of the displayed trees of $\cB_i$;
 \item[(2.b)] For each blob $\cB_i$ that is a tripod, $\cB'_i$ is also a tripod. 
 \end{enumerate}
 \end{enumerate}
 Furthermore, $V^{\GM{4}}_{\N} = V^{\GM{4}}_{\N'}$ if and only if $\N=\N'$.
\end{thm}

\section*{Acknowledgments}
This project was started at the \emph{Computations and Data in Algebraic Statistics} workshop at Casa Matem\'atica Oaxaca. 
Part of this work was done while Marta Casanellas, Elizabeth Gross, and Seth Sullivant
were visitors at the Institute for Computational and Experimental Research in Mathematics in Providence, RI, during the \emph{Theory, Methods, and Applications of Quantitative Phylogenomics} semester program supported by the National Science Foundation under Grant No. DMS-1929284. 
Elizabeth Gross was supported by the National Science Foundation under Grant No.~DMS-1945584 and DMS-2527518.
  Marta Casanellas and Jes\'us Fern\'andez-S\'anchez were partially supported by the project PID2023-146936NB-I00, financed by  MCIN/AEI/10.13039/501100011033/FEDER, UE, and by AGAUR project 2021 SGR 00603 Geometry of Manifolds and
Applications, GEOMVAP by Generalitat de Catalunya. 
Benjamin Hollering was partially supported by the Alexander von Humboldt Foundation.
Seth Sullivant was partially supported by a Travel Support for Mathematicians Grant 
from the Simons Foundation.

\section*{AI Disclosure}
The authors used Claude Opus 5.5 and Fable 5.2 to assist with final proofreading of this manuscript. The authors evaluated all suggestions and assume full responsibility for the final manuscript.

\bibliographystyle{alpha}
\bibliography{biblio}
\end{document}